\documentclass[11pt]{article}
\usepackage[a4paper,margin=2.4cm]{geometry}
\usepackage{amsmath,amssymb,amsthm,booktabs,enumitem,graphicx}
\usepackage[table]{xcolor}
\usepackage{tikz}
\usetikzlibrary{arrows.meta,patterns}
\numberwithin{equation}{section}
\newtheorem{theorem}{Theorem}[section]
\newtheorem{lemma}[theorem]{Lemma}
\newtheorem{proposition}[theorem]{Proposition}
\newtheorem{corollary}[theorem]{Corollary}
\theoremstyle{remark}
\newtheorem{remark}[theorem]{Remark}

\newcommand{\E}{\mathbb E}
\renewcommand{\P}{\mathbb P}

\newcommand{\dd}{\mathrm d}
\newcommand{\ind}{\mathbf 1}
\newcommand{\boldx}{\boldsymbol x}
\newcommand{\boldz}{{\boldsymbol z}}
\newcommand{\Wc}[1]{W_2(#1;\boldx,\infty)}

\DeclareTextSymbolDefault{\textasteriskcentered}{OMS}
\DeclareTextSymbolDefault{\textdagger}{OMS}
\DeclareTextSymbolDefault{\textdaggerdbl}{OMS}
\title{Robbins' Minimum Rank Problem}
\author{Alexander Gnedin\thanks{Queen Mary, University of London} \and Marcos Costa Santos Carreira\thanks{A5X}}
\date{12 December 2026}

\begin{document}
\maketitle

\begin{abstract}
\noindent
Robbins' problem of optimal stopping concerns minimisation of the expected rank of a
score chosen from a sequence of $n$ i.i.d.\ scores with a given continuous distribution.
We embed the problem in the planar Poisson process to explore various classes of stopping rules, to reveal structural features and to
tighten previously known bounds on the asymptotic value $V$. We bound the gap with the
 discrete  value as
$c/n\le V-v_n\le C\sqrt{\log n/n}$,  explore the 
beta strategies (hyperbolic thresholds), and the wider class  of memoryless rules whose value we compute as $W=2.32659$.
We further introduce sliding window strategies, with value below $2.313633$. For the lower bounds we use relaxations in which only a few lowest past scores are remembered, with an exponential charge for the rejected scores.
Adopting the score-minimising beta strategy as a reference rule,
we  apply a  comparison approach to obtain another lower bound, giving $V>2.2202$.
\end{abstract}

\vspace{2\baselineskip}

\section{Introduction}\label{S1}
Let $X_1,\ldots,X_n$ be independent random scores sampled from a continuous distribution
and observed successively one at a time; lower scores are preferred.
The rank of $X_k$ among all $n$ scores is defined as
\begin{equation}\label{eq:rank}
R_{k}:=1+\#\{j\in[n]:X_j<X_k\},\qquad k\in[n].
\end{equation}
At a 1990 conference H. Robbins introduced the problem of minimising $\E[R_{\tau}]$ over stopping rules $\tau$ that take values in $[n]$ and are adapted to the natural filtration of $X_1,\ldots,X_n$.
The problem was proposed as an informed version of Lindley's minimum rank problem \cite{CMRS, GnedinUniform, Lindley}, where the decision on each $X_k$
uses only the initial rank of the score among $X_1,\ldots,X_{k}$.

Since the first papers on the problem \cite{ASC, BF}, the quantities of central interest have been  the stopping value and its limit,
\begin{equation*}
v_n:=\inf\E[R_{\tau}]\quad\text{and}\quad V:=\lim_{n\to\infty}v_n .
\end{equation*}
The optimal rule $\tau_n$ attaining $v_n$ can be determined, in principle, by backward induction. However, to make a decision at stage $k$ the strategy must account for the past observations, since the conditional distribution of the future ranks depends on the set of all $k$ observed scores and no simpler statistic is sufficient. Thus the state of the recursion has growing dimension, which makes the evaluation of $v_n$ quickly infeasible. A second major obstacle comes from the rank (\ref{eq:rank}) being a step function of the scores, which splits
the acceptance range along cumbersome boundaries.
The detailed analysis of the case $n=4$ \cite{DS} is a good illustration of the complexity of $\tau_n$.

Much simpler low-dimensional stopping problems with observable scores and rank-dependent objectives do not admit a closed-form asymptotic solution; e.g., the problem 
${\mathbb P}[R_\tau\leq 2]\to\sup$
of maximising the probability of choosing one of the two smallest scores \cite{GC}. This leaves little hope to determine $V$ explicitly
and raises the question of how to approach the value when direct dynamic programming fails because of the curse of dimensionality. One may explore strategies which remember only a little of the past, and optimise within such a class to obtain an upper bound. Conversely, relaxing constraints produces lower bounds. In either case the effort goes into finding embedded tractable decision processes in which the optimisation can actually be carried out. A closely related question concerns the trade-off between the complexity of a stopping rule and its efficiency: various simple strategies are known to perform well under the rank-dependent objectives \cite{CMRS,GnedinUniform}.

The tightest previously known bounds on the limit value are \cite{ASC}
\begin{equation}\label{eq:b1}
1.8502<V<2.3268
\end{equation}
(throughout, the numerical values are truncated to the decimal places shown).
The lower bound was derived by an asymptotic first-arrival decomposition, and the upper bound by evaluation of a particular {\it memoryless} rule of the form
\[
\tau=\min\{k\in[n]:X_k\le a_{k,n}\},
\]
with constant acceptance thresholds $a_{1,n}\le\cdots\le a_{n,n}$. The minimal expected rank $w_n$
achievable by memoryless rules provides an upper bound $v_n\le w_n$,
where both sequences are known to be increasing \cite{ASC}.
The limit value $W:=\lim_{n\to\infty} w_n$
was estimated as
\begin{equation}\label{eq:b2}
2.307768< W<2.3268,
\end{equation}
where the lower bound is $w_{800}$ from \cite{BF}. Bruss and Ferguson \cite{BF} extrapolated the values $w_n$ to $W\approx2.32659$, in agreement with our direct computation in Section~\ref{S6}.
Strategies intended to improve upon the memoryless rules by accounting for both the observed scores and initial ranks were proposed \cite{BF, GolMal, MS,  Tamaki}.
On the basis of small-sample computations for a truncated loss it
was suggested \cite{BF, Bruss05} that $V$ could be less than $2$: this
benchmark is important as the limit value in Moser's problem $\inf_\tau n\E[X_\tau]\to2$ under the uniform distribution of scores \cite{GnedinUniform, Moser}.

In \cite{GJap, GBestCh, GC} a class of stopping problems with rank-dependent objectives
was treated
in the framework of a planar Poisson process (PPP) on $[0,1]\times[0,\infty)$
with infinitely many observable data points over the time interval $[0,1]$. For Robbins' problem, the embedding in the PPP model makes the strict inequality $V<W$ transparent,
and provides the ground for asymptotic analysis. In this paper we use this tool to assess various stopping rules that tighten
the bounds on $V$.  More importantly in our view, we reveal  structural features of the problem, including unexpected relations connecting ranks, scores and stopping times.

In the continuous-time problem of \cite{BS}, the uniform scores arrive at the times of a Poisson process with finite horizon $T$, so the number of available observations is random. Reaching the horizon without a choice incurs a penalty that is increasing and has bounded derivative as a function of $T$. The $T\to\infty$ limit value in this model is shown to coincide with $V$. 
This version of the problem can be seen as a truncation of the PPP with observable points scattered in $[0,1]\times[0,T]$.

Two recent preprints  \cite{Mazzella, Meng} study the  problem by simulation, using methods from the duality theory of optimal stopping \cite{AB, Rogers}. 
Mazzella \cite{Mazzella} writes the loss of continuing with a memoryless rule as a function of  time plus a sum of one kernel over the rejected scores (this is the form of the continuation value in our Section~\ref{S44}); one-step  policy iteration from a memoryless rule yields a rule with loss $2.3070$. For $n$ scores an 
arbitrary rule is compared with a martingale
to obtain $v_{500}>2.2731$.
Meng \cite{Meng} works with the PPP:  the rank is subtracted from a martingale of the continuation value for a beta strategy until  a late time, 
 and the remaining part is evaluated with a time-dependent  lower bound. The mean of the resulting expression gives a lower bound $2.3010$ on $V$. Three steps of policy iteration from the beta strategy sharpen the bound to $2.3068$. However, all these estimates are obtained by simulation with confidence statements, so none of them is a certified bound.

The certified bounds obtained in this paper are
\[
2.2202<V<2.313633 ,
\]
see Table~\ref{T:bounds} for these and other bounds discussed below.

\paragraph{Summary of the content  of  this paper.}
\begin{itemize}[nosep]
\item[\rm(o)] Sections~\ref{S2}, \ref{S3}: monotonicity of the discrete values and their embedding in the PPP problem; in Section~\ref{S32} the value is compared with that for a shifted and for an extended PPP range.
\item[\rm(i)] Section~\ref{S5}: the gap with the finite-$n$ value is bounded as
 $c/n\le V-v_n\le C\sqrt{\log n/n},~~ n\geq 2$. 
\item[\rm(ii)] Sections~\ref{S4}, \ref{S6}: explicit calculations with beta strategies.
The best memoryless rule attaining $W=2.32659$ is found by a Ritz approximation, and
verified through a balance equation and a family of identities. 
\item[\rm(iii)] Section~\ref{S7}:  memoryless rules are outperformed by explicit low-memory 
strategies. A sliding window strategy which makes one decision and then continues with a beta rule gives the expected rank below $2.313633$ (certified by Prellberg \cite{GPC}); allowing further decisions brings the loss down to about $2.311$. Bellman's backup of the  $b=2$ 
beta strategy with penalisation for  rejected scores
gives about $2.307$, and $2.3065$ with the threshold lowered.
\item[\rm(iv)] Section~\ref{S8}: lower bounds. Relaxation by remembering only  $m$ lowest past scores and charging an exponential penalty for rejected scores yields $V>1.915$ for $m=1$ and $V>1.960$ for $m=2$. Prellberg's \cite{Thomas} discretisation gives $V>2.041$.
A comparison method, with the beta strategy with $b=2$ taken as the reference rule,
 gives $V>2.2202$, and with a cap on the margins improves the bound to about  $2.27$;
the evaluation is done both for the fixed-$n$ problem and in the PPP framework.
\item[\rm(v)]
Appendix~\ref{AP} contains proofs omitted in Section~\ref{S8}.  Appendix~\ref{ap-comp} describes the numerical results of Section~\ref{S8} (the grids and the checks).
\end{itemize}

\begin{table}[h]\centering\small
\begin{tabular}{llp{7.6cm}l}\toprule
 & bound & method & Section\\\midrule
lower & $1.8502$ & first-arrival decomposition \cite{ASC}; the case $m=0$ of the penalised relaxation & 8.1\\
lower & $1.915$, $1.960$ & memory $m=1,2$ with the exponential penalty & 8.1\\
lower & $2.041$ & Prellberg's cells, $n=200$, $m=20$ & 8.2\\
lower & $2.2202$ & comparison with the hyperbolic rule, five terms & 8.4, 8.5\\
lower & $\approx2.27$ & the same with a cap on the margins (floating point) & 8.6\\
lower & $2.2731$ & $v_{500}$, dual with a martingale, confidence $0.999$ \cite{Mazzella} (simulation) & 1\\
lower & $\approx2.3010$ & dual with a beta martingale, cut by a function of the time \cite{Meng} (simulation) & 1\\
upper & $2.3318$ & beta rule with $b=1.9469$ \cite{ASC} & 4\\
upper & $2.32659$ & best memoryless rule, Ritz approximation & 6\\
upper & $2.313633$ & sliding window, certified \cite{GPC} & 7.1\\
upper & $\approx2.311$ & multi-step sliding window with beta termination (simulation) & 7.2\\
upper & $2.3071$ & full-memory one-step rule $\pi$ (simulation) & 7.3\\
upper & $2.3070$ & one step of policy iteration from the best memoryless rule \cite{Mazzella} (simulation) & 1\\
upper & $2.3068$ & three steps of policy iteration from the beta rule $b=1.9469$ \cite{Meng} (simulation) & 1\\
upper & $2.3065$ & $\pi$ with the threshold lowered by $0.06$ (simulation) & 7.3\\\bottomrule
\end{tabular}
\caption{Bounds on $V$ discussed in the paper. Entries marked ``simulation'' are simulated losses of explicit rules (upper bounds) or simulated means of quantities which are lower bounds (lower bounds); they are not certified bounds. The last column gives the section where the bound is derived.}\label{T:bounds}
\end{table}

\paragraph{Notation.} For $x\geq 0$ and a multiset of nonnegative reals $\boldx$ with no concentration points, we
denote by $r(x,{\boldsymbol x})$ the number of entries $x_i\in {\boldsymbol x}$ (counted with multiplicities)
{\it strictly} less than $x$, and define the {\it rank} of $x$ relative to $\boldx$ as $1+r(x,{\boldsymbol x})$.

For expected values we may use shorthand, e.g. ${\mathbb E}[X;Y>y]={\mathbb E}[X {\bf 1}\{Y>y\}]$. The indicators are written as ${\bf 1}\{\cdots\}$ for events, and as ${\bf 1}(\cdots)$
for $0$-$1$ truth operators, e.g. ${\bf 1}(x>y)$.

\section{The discrete-time problem}\label{S2}

\subsection{Backward induction}\label{S21}

The distribution of scores will be assumed uniform ${\rm U}[0,1]$, unless stated otherwise.
A particular decision state in Robbins' problem with $n$ observations involves a current score $x$, a
multiset $\boldx$ of past observed scores $x_i$ (represented by a nondecreasing sequence), and a number $0\leq \bar{n} <n$ of yet unseen future scores.
The observable initial rank of score $x$ is 
$1+r(x,\boldx)$. 
The expected overall rank of $x$ relative to past and future scores is $1+r(x,\boldx)+\bar{n}  x$,
which is the cost for accepting $x$. If the score $x$ is rejected, the history is updated as
$\boldx\cup x$ ($x$ inserted in $\boldx$) and a new random score is observed provided $\bar{n}> 0$.

The same notation will be used
for stopping rules as selection strategies
and as stopping times adapted to a random
data flow, whenever this causes no confusion.
By a selection strategy we understand a decision function which to every admissible triple
$x,\boldx,\bar{n}$
assigns an action `accept' or `reject' the score $x$ (which is `accept' if $\bar{n}=0$).
Applied to the random sequence $X_1,\ldots,X_n$
(thus with $\bar{n}$ running backwards from $n-1$ to $0$), the rule selects $X_\tau$, where
$\tau$ is the minimal index of an acceptable score.

Admitting histories of arbitrary length allows us to unify the rank minimisation problem
across various sample sizes $n$. Let $v_n(\boldx)$ be the infimum expected loss after history $\boldx$ has been observed and $n$ scores remain to be seen; thus $v_n=v_n(\varnothing)$ is the value in Robbins' problem with $n$ observations.
The forced stop at the last available score implies $v_1(\boldx)=1+\sum_{x_i\in\boldx}(1-x_i)$. For $n\geq 2$ the backward induction paradigm leads to the functional recursion
\begin{equation}\label{back-in}
v_n(\boldx)=\E\bigl[\min\bigl(1+r(X,\boldx)+(n-1)X,\;v_{n-1}(\boldx\cup X)\bigr)\bigr],
\end{equation}
where $X\overset d=\mathrm U[0,1]$. Direct computation using \eqref{back-in} gives the values in Table~\ref{T1}. By a familiar monotonicity argument (see \cite{ ASC, BF, GM}) recalled in the next proposition,
 the sequence $v_n$ is strictly 
increasing; the same is true for the minimal expected rank $w_n$ over memoryless rules \cite{ASC}.

\begin{proposition}\label{P:mono}
$v_n<v_{n+1}$ for every $n\ge1$.
\end{proposition}
\begin{proof}
Let $\iota$ be the index of the largest of the $n+1$ scores and $w=X_\iota$ its value. Given $(\iota,w)$ the other $n$ scores are i.i.d.\ uniform on $(0,w)$, and the largest score is below none of them.

Consider an observer of the $n+1$ scores who knows $(\iota,w)$ in advance, and let $\sigma$ be a rule of this observer. Let $Y_1,\dots,Y_n$ be the scores other than $X_\iota$ in their order of arrival, and let $\sigma'$ be the rule for $Y_1,\dots,Y_n$ which stops at $Y_j$ if $\sigma$ stops at $Y_j$, if $\sigma$ has stopped at $X_\iota$ before $Y_j$, or if $j=n$. The rank among all $n+1$ scores of a score $Y_j$ is its rank among $Y_1,\dots,Y_n$, and the rank of $X_\iota$ is $n+1$, which exceeds every rank among $n$ scores. Hence $R_\sigma$ is at least the rank among $Y_1,\dots,Y_n$ of the score selected by $\sigma'$. Given $(\iota,w)$ the variables $Y_1/w,\dots,Y_n/w$ are i.i.d.\ uniform on $(0,1)$, so they are independent of $(\iota,w)$, and $\sigma'$ is a rule for them which uses in addition the independent information $(\iota,w)$; it is a mixture of rules for $n$ i.i.d.\ uniform scores. Therefore $\E[R_\sigma]\ge v_n$.

The optimal rule $\tau_{n+1}$ ignores $(\iota,w)$, so $v_n\le v_{n+1}$. For the strict inequality let $\tau_{n+1}$ stop at a step $k\le n$ exactly when the cost of stopping does not exceed the continuation value in \eqref{back-in}, and let $\sigma$ follow $\tau_{n+1}$, except that on the event $A=\{\tau_{n+1}>n,\ \iota=n+1\}$ it stops at $X_n$. On $A$ the rule $\tau_{n+1}$ selects $X_{n+1}$, of rank $n+1$, and $\sigma$ selects $X_n$, of rank at most $n$; elsewhere the two rules select the same score. So $v_n\le\E[R_\sigma]\le v_{n+1}-\P[A]$, and it remains to show that $\P[A]>0$.

Let $\varepsilon=1/(2n+2)$ and let $B$ be the event that $X_1,\dots,X_n\in(1-\varepsilon,1-\frac12\varepsilon)$ and $X_{n+1}>1-\frac12\varepsilon$. Then $\P[B]>0$, and $\iota=n+1$ on $B$. Consider a step $k\le n$ with the scores $x_1,\dots,x_k$ so far, all in $(1-\varepsilon,1)$, the current score being $x_k$. Stopping costs $1+r(x_k,\{x_1,\dots,x_{k-1}\})+(n+1-k)x_k\ge1+(n+1-k)(1-\varepsilon)$. Rejecting $x_k$ and stopping at the next score gives the expected rank $1+\sum_{i\le k}(1-x_i)+\frac12(n-k)<1+k\varepsilon+\frac12(n-k)$, and the continuation value is not larger. The first bound exceeds the second by $(n+1-k)-(n+1)\varepsilon-\frac12(n-k)=\frac12(n-k)+\frac12>0$. So on $B$ the rule $\tau_{n+1}$ rejects $X_1,\dots,X_n$, that is $B\subset A$, and $\P[A]>0$.
\end{proof}

\begin{table}[h]\centering\small
\begin{tabular}{rllll}\toprule
$n$ & $v_n$ & $(n-1)h_n(\varnothing)$ & accuracy &   source\\\midrule
2 & $1.25$ & $0.5000$ & exact & \cite{ASC, DS}\\
3 & $1.391552$ & $0.6972$ & exact & \cite{ASC, DS}\\
4 & $1.493298$ & $0.8251$ & exact  & \cite{DS}\\
5 & $1.5707$ & $0.918$ & estimate, $\pm2\cdot10^{-4}$ & \\
6 & $1.6320$ & $0.989$ & estimate, $\pm3\cdot10^{-4}$ & \\
7 & $1.6825$ & $1.046$ & estimate, $\pm5\cdot10^{-4}$ & \\
8 & $1.7245$ & $1.09$ & estimate, $\pm10^{-3}$ & \\
9 & $1.760$ & $1.13$ & estimate, $\pm2\cdot10^{-3}$ & \\
10 & $1.790$ & $1.16$ & estimate, $\pm5\cdot10^{-3}$ & \\
11 & $1.817$ & $1.19$ & estimate, $\pm6\cdot10^{-3}$ & \\
12 & $1.842$ & $1.23$ & estimate, $\pm8\cdot10^{-3}$ & \\
13 & $1.863$ & -- & estimate & \\
14 & $1.883$ & -- & estimate & \\\bottomrule
\end{tabular}
\caption{Values $v_n$ and  $(n-1)h_n(\varnothing)$
(the expected number of the later scores below the initial threshold $h_n(\varnothing)$).
For $n\ge5$ the values come from a grid dynamic programme whose rule is admissible (so each grid value is an upper bound on $v_n$) followed by extrapolation in the grid size. Certified intervals exist for $n\le6$ only.
For $5\le n\le10$ our values agree with calculations in \cite{GolMal}.}\label{T1}
\end{table}

By a coupling argument $v_n(\boldx\cup x)$ is strictly decreasing
in $x$ and Lipschitz with constant $n$, hence these properties hold in $\boldx$ entry-wise. With probability $(1-x)^n$ none of $n$ random scores falls below $x$,
in which case $x$ certainly contributes $1$ to the selected rank;
therefore
\begin{equation}\label{in-1}
v_n(\boldx\cup x)\geq v_n(\boldx)+(1-x)^n,
\end{equation}
with equality for $x\in\{0,1\}$.

For the decision state $x, \boldx,n-1$ the stopping cost $1+r(x,\boldx)+(n-1)x$ and the continuation cost $v_{n-1}(\boldx\cup x)$
have the opposite directions of monotonicity in $x$, which implies that the minimum in \eqref{back-in} is resolved in favour of stopping for $x\le h_n(\boldx)$, where
\begin{equation}\label{eq:thr}
h_n(\boldx):=\sup\{x\in[0,1]:1+r(x,\boldx)+(n-1)x\le v_{n-1}(\boldx\cup x)\}
\end{equation}
is a history-dependent threshold for accepting observation $x$ when $n-1$ further random scores remain unseen. The initial threshold $b_n:=h_n(\varnothing)$
for accepting the first observation satisfies the
balance equation
\begin{equation}\label{bal-eq}
1+(n-1)b_n=v_{n-1}(b_n),
\end{equation}
where $v_{n-1}(b_n)$ stands for the value after the history $\{b_n\}$. For nontrivial history, when the threshold
$h_n(\boldx)$
coincides with one of the past scores $x_i\in\boldx$,
accepting $x=x_i$ is typically more favourable than continuation and the balance does not hold.

\begin{remark}\label{R1}
(i)
Threshold functions have peculiar monotonicity properties that stem
from the discontinuity of the count $r(x,\boldx)$. Let $z=h_n(\boldx)$ for shorthand. If $z\notin\boldx$ then
there is an exact balance of the risks at the threshold,
$1+r(z,\boldx)+(n-1)z=v_{n-1}(\boldx\cup z)$, hence the threshold is locally decreasing (entry-wise) in $\boldx$.
If $z\in\boldx$ then this relation remains intact for some small variations of the entries, which leaves the threshold constant when an entry $x_i\ne z$ is varied, or keeps
$z=x_i$ at the varied entry.

(ii) A plausible property is the {\it pathwise} monotonicity $h_n(\boldx)\le h_{n-1}(\boldx\cup x)$ for $x>h_n(\boldx)$.
However, the risk monotonicity
$v_n(\boldx)\le v_{n-1}(\boldx\cup x)$ for $x>h_n(\boldx)$ (which would imply that the threshold is 
 pathwise nondecreasing)
cannot hold everywhere, since $v_n>v_{n-1}$ implies $v_n(\boldx)> v_{n-1}(\boldx\cup x)$ provided all the entries involved are close to $1$.
\end{remark}

We sketch the derivation of the lower bound $1.8502$ in (\ref{eq:b1}) from \cite{ASC}.
The first-step decomposition of the value gives, with the use of (\ref{in-1}) for $\boldx=\varnothing$ and $n-1$ in place of $n$,
$$
v_n=b_n+\frac{(n-1)b_n^2}{2}+\int_{b_n}^1 v_{n-1}(x)\,{\rm d}x\geq  b_n + \frac{(n-1)b_n^2}{2}+(1-b_n)v_{n-1}+\frac{(1-b_n)^{n}}{n}.
$$
Since the convergence $v_n\to V$ implies $n(v_n-v_{n-1})\to 0$ at least along a subsequence, passing to the limit with $(n-1)b_n\to b$ yields $b(1-V)+\frac12b^2+e^{-b}\le0$, that is
\begin{equation}\label{eq:asc}
V\geq \Upsilon(b):=1+\frac{b}{2}+\frac{e^{-b}}{b},\qquad\text{hence}\qquad V\ge\min_{b>0}\Upsilon(b)=1.8502 ,
\end{equation}
the minimum being attained at $b=1.1628$. 
The same bound follows in the PPP setting from \eqref{eq:extb}, and appears as the value of the simplest $m=0$ case of the penalised relaxation in Section~\ref{S81}, where no past score is remembered.

\subsection{The Bruss--Ferguson finite memory problem}\label{S22}

To obtain lower bounds on $V$,
Bruss and Ferguson \cite{BF} considered a reduced acceptance cost
\begin{equation}\label{eq:trunc}
1+r(x ,\boldx)\wedge m+\bar{n}x.
\end{equation}

In this relaxed stopping problem a score with initial rank $1+r(x,\boldx)\geq m+1$ is never chosen unless $\bar{n}=0$, and the value function
$\hat v_n^{(m)}({\boldsymbol x})$ depends only on the $m$ lowest entries of $\boldx$ (on all of them if $\boldx$ has fewer).
The largest of the values $\hat v_n^{(m)}:=\hat v_n^{(m)}(\varnothing)$
computed in Table 3 of \cite{BF} by backward induction gives the lower bound $1.8090=\hat v^{(5)}_{17}<v_{17}<V$. By extrapolation from the table they suggested $V>1.908$, 
cited in subsequent literature \cite{Bruss05,BFhp} as a proven bound.

The limits $\hat V^{(m)}:=\lim_{n\to\infty} \hat v^{(m)}_{n}$ evaluated in \cite{GC} by a combination of analytic and
numerical methods are
$$\hat V^{(1)}=1.462488, \qquad \hat V^{(2)}=1.65434,\qquad \hat V^{(3)}=1.7677.$$
For $m=2$ and $m=3$ these numbers are somewhat smaller
than the values obtained by extrapolation from $n\leq 17$ in \cite{BF}.

\subsection{Prellberg's discretisation}\label{S23}

Prellberg \cite{Thomas} obtained the bound $V>2.021$ by a discretisation method which we slightly modify.
Divide $[0,1)$ by points $0=a_0<a_1<\dots<a_M=1$ into cells $[a_{j-1},a_j)$, $j=1,\dots,M$, and replace each
past score by the label of its cell. Of the past scores only the $m$ smallest are remembered, and each of them only by the label of its cell, $j_1\le\dots\le j_m$.
With $\bar n$ scores to come, accepting a score $x$ costs
$$1+c(x,\boldx)+\bar n\,\underline{x},$$
where $c(x,\boldx)$ is the number of the $j_\ell$ below the cell of $x$,
and $\underline x\le x$ is the score rounded down to
a fixed small step, which keeps the arithmetic in integers.
Compared with the truncated cost  $1+r(x,\boldx)\wedge m+\bar n\,x$ in \cite{BF}, the cost $1+c(x,\boldx)+\bar n\,\underline x$ is a further relaxation, since $c(x,\boldx)\le r(x,\boldx)\wedge m$: each remembered label below the cell of $x$ stands for a different past score below $x$, and there are at most $m$ labels. Hence the value of the discretised problem, by backward induction on the states, is a lower bound on $v_n$, hence on $V$.
For each stage in this stopping problem the value function needs to be computed in at most ${M+m-1\choose m}$ states. For a partition into $M=14$ cells, $n=200$ and
$m=20$ our computation with backward induction gives $V>2.041$.

\section{The planar Poisson process problem}\label{S3}
\subsection{The framework}\label{framework}
Let $\Pi$ be the planar Poisson process (PPP) on $[0,1)\times(0,\infty)$ with unit intensity. We view $\Pi$ as a random point scatter, interpreting an atom $(t,x)\in\Pi$ as a score $x$ arriving at time $t$. The
natural filtration of the process is induced by restrictions $\Pi_t:=\Pi\cap ( [0,t]\times(0,\infty)), t\in [0,1)$. We denote by $R_t$ the rank of arrival $(t,x)$ among all atoms, which is equal to $1$ plus the number of atoms $(t_i, x_i)\in \Pi$ with $x_i<x$.
The {\it history} $\boldsymbol X_t$ at time $t$
is the set of scores observed over the interval $[0,t]$: this is a one-dimensional
Poisson scatter of intensity $t$.

A particular decision state in the PPP framework is a triple $x,\boldx,\bar{t}$,
where $(t,x)$ represents the current observation, $\boldx$ the history
and $\bar{t}:=1-t$; here we include $x$ in $\boldx$
(note that including it or not does not affect the initial rank).
Because the atoms arriving after $t$ with a score below $x$ form a Poisson process with mean $\bar t x$, independent of the past, the cost of accepting $x$ is
\begin{equation}\label{eq:acc}
{\mathbb E}[R_t\,|\, \boldsymbol X_t=\boldx,  \boldsymbol X_{t-}=\boldx\setminus x]=
1+r(x,\boldx)+\bar{t}x .
\end{equation}
Throughout we also write
\begin{equation}\label{eq:q}
q_t(x)=1+N_t(x)+ \bar{t} x,~~~~t\in[0,1],
\end{equation}
where $N_t(x)=r(x, {\boldsymbol X}_t)$
is evaluated along the path.

We identify a stopping rule with an adapted decision function, which to each state assigns an action `accept' or `reject'. The rule stops at the earliest acceptable atom
$(\tau,\xi_\tau)$. To guarantee ${\mathbb E}R_\tau<\infty$ the rule
must satisfy the condition ${\mathbb E}\xi_\tau<\infty$  \cite{GIks} which entails
${\mathbb P}[\tau<1]=1$.

The PPP analogue of Robbins' problem asks to minimise ${\mathbb E}R_\tau$. We denote by $V(\boldx)$ the infimum of the expected rank over the stopping rules $\tau>0$, for the history $\boldx$ at time $0$. The scores of $\boldx$  cannot be selected but
count in the rank $R_\tau$ of the chosen score.
Thus $V(\varnothing)$ is the value of the PPP problem. We use the notation $V:=V(\varnothing)$, confirming in Section~\ref{S5} that $V(\varnothing)=\lim_{n\to\infty} v_n$.

By (\ref{eq:acc}), for any stopping rule
\begin{equation}\label{eq:ER}
\E[R_\tau]=\E[q_\tau(\xi_\tau)].
\end{equation}
The analogue of (\ref{in-1}) is
\begin{equation}\label{jump-in}
V(\boldx\cup x)\ge V(\boldx)+e^{-x}.
\end{equation}
Indeed,  the extra past score $x$ adds to the rank of the selected atom whenever the overall minimal score is above $x$, which has probability $e^{-x}$.

Self-similarity is a distinguished feature of the PPP model.
For $t\in[0,1)$ fixed, the scaling transform $(s,y)\mapsto (1-\bar{s}/\bar{t},\bar{t}y)$, with $\bar s=1-s$, maps $\Pi\cap ([t,1)\times(0,\infty))$ to a copy of $\Pi$, and sends the history $\boldx$ at time $t$ to
$\bar{t}{\boldx}$ at time $0$. This allows us to represent the continuation value
by a single function $V(\bar{t}{\boldx})$ of the scaled history. Hence the pathwise value $V(\bar{t}\boldsymbol X_t)$ is strictly increasing with $t$ (compare with Remark \ref{R1}), drifts continuously due to the time factor and, by (\ref{jump-in}), has a jump of size at least
$e^{-\bar{t}x}$ for each arrival $(t,x)$. The scaled score $(1-t)x$ is the expected number of the later atoms below $x$, and we shall use it as an abbreviation where convenient, but without ever leaving the coordinates $(t,x)$ of the atoms.

The optimal rule stops at the earliest atom below an adaptive threshold,
which can be constructed as a nondecreasing random process $(H_t, t\in[0,1))$ compensating for the risk coming from only {\it rejected} arrivals
(and ignoring acceptable ones).
The path of the process  has flat stretches upon reaching
past score levels. Within the time range complementary to these constancy intervals, the threshold has continuous upward drift and a dense 
set of jump times that are caused by arrivals above the threshold. The threshold never crosses a past score level by a jump without sticking to the level.
See \cite{GJap} for details, and  \cite{GC} for threshold behaviour in a relaxed problem.

The threshold is defined as in the discrete case \eqref{eq:thr}. The stopping cost $q_t(x)=1+r(x,\boldx)+(1-t)x$ is nondecreasing in $x$ and, by the same coupling argument, the continuation value $V((1-t)(\boldx\cup x))$ is nonincreasing in $x$, so the two cross once and the atoms stopped at are those with $x\le H_t$. For the empty history this gives the initial threshold $b=H_0$ with the balance $1+b=V(\{b\})$, the analogue of \eqref{bal-eq}.

\subsection{Comparison with a shifted and an extended PPP range}\label{S32}
The value $V$ does not change if all scores are shifted, because a rank depends only on the order of scores. It does not change if the time range is extended and the plane is rescaled. Comparing an optimal rule with the same rule on a modified plane gives three first-order relations: Corollary~\ref{C:shift}, Proposition~\ref{P:ext} and Proposition~\ref{P:ASCV}. In this section $\tau$ is a stopping rule for $\Pi$ with $\E\xi_\tau<\infty$; we write $\xi=\xi_\tau$ and $R=R_\tau$. In Proposition~\ref{P:ext} we use also that the optimal rule given a history $\{x\}$ selects a score of finite mean, locally uniformly in $x$.

\paragraph{Shift.} For $c\in\mathbb R$ let $\Pi^c$ be a PPP with unit intensity on $[0,1)\times(c,\infty)$, so that $\Pi^0=\Pi$. The rule $\tau$ is applied to $\Pi^c$ by feeding its decision function with the atoms of positive score and accepting at once any atom of score $\le0$ (this matters only for $c<0$). Let $\tau^c$ be the selection time and $R^c$ the rank of the selected atom in $\Pi^c$. The translation $x\mapsto x-c$ maps $\Pi^c$ onto a copy of $\Pi$, keeps the order of scores, and turns the rule into a stopping rule for this copy. Hence
\begin{equation}\label{eq:transl}
\E R^c\ge V\qquad\text{for every } c \text{ and every rule }\tau .
\end{equation}

\begin{lemma}\label{L:strip}
Let $\Lambda$ be a PPP of unit intensity on $[0,1)\times(c,\infty)$ and $S$ an independent PPP on $[0,1)\times(c-\epsilon,c]$, $0<\epsilon<1$. Suppose that on $\Lambda\cup S$ the rule stops at the first arrival $\sigma$ in $S$ if $\sigma<\tau_\Lambda$, and otherwise selects the atom $\tau_\Lambda$ which it selects in $\Lambda$. Let $R_\Lambda$ and $R_{\Lambda\cup S}$ be the ranks of the selected atom in $\Lambda$ and in $\Lambda\cup S$. Then
\begin{equation}\label{eq:strip}
\E R_{\Lambda\cup S}=\E R_\Lambda+\epsilon\bigl(1-\E[\tau_\Lambda R_\Lambda]\bigr)+O(\epsilon^2)\bigl(1+\E R_\Lambda\bigr),
\end{equation}
with an absolute constant in $O(\cdot)$.
\end{lemma}
\begin{proof}
The pair $(\tau_\Lambda,R_\Lambda)$ is a function of $\Lambda$, hence independent of $S$. Let $N$ be the number of atoms of $S$, a Poisson variable with mean $\epsilon$. On $\{N=0\}$ the two ranks coincide. On $\{N=1\}$ let $\sigma$ be the arrival time of the atom of $S$, uniform on $[0,1)$ and independent of $\Lambda$. If $\sigma<\tau_\Lambda$ this atom is selected and has rank $1$, since all atoms of $\Lambda$ have larger scores. If $\sigma>\tau_\Lambda$ the selected atom of $\Lambda$ has rank $R_\Lambda+1$. Therefore
\[
\E[R_{\Lambda\cup S};N=1]=\epsilon e^{-\epsilon}\,\E\bigl[\tau_\Lambda+(1-\tau_\Lambda)(R_\Lambda+1)\bigr]=\epsilon e^{-\epsilon}\bigl(1+\E R_\Lambda-\E[\tau_\Lambda R_\Lambda]\bigr).
\]
On $\{N\ge2\}$ we have $1\le R_{\Lambda\cup S}\le R_\Lambda+N$, so $\E[R_{\Lambda\cup S};N\ge2]\le\E R_\Lambda\,\P[N\ge2]+\E[N;N\ge2]=O(\epsilon^2)(1+\E R_\Lambda)$. Since $\E[R_\Lambda;N=0]+\epsilon e^{-\epsilon}\E R_\Lambda=\E R_\Lambda-\E R_\Lambda\,\P[N\ge2]$, adding the three parts gives \eqref{eq:strip}.
\end{proof}

\begin{corollary}\label{C:shift}
Let $\tau^*$ be an optimal rule for $\Pi$, with the rank $R^*$ of the selected atom. Then $\E[\tau^*R^*]=1$.
\end{corollary}
\begin{proof}
We write $\tau=\tau^*$ and $R=R^*$. By Section~\ref{framework} the threshold $(H_t)$ is nondecreasing: with no arrival in $[0,t]$ it equals $b/(1-t)$ by self-similarity, and each arrival raises it or leaves it stuck at a past score. Thus $H_t\ge H_0=b$ and $\tau$ accepts every atom of score at most $b$, whatever the history. Fix $0<\epsilon<b$.

First, $\Pi^{-\epsilon}=\Pi\cup S$ with $S$ the atoms of score in $(-\epsilon,0]$, and the hypothesis of Lemma~\ref{L:strip} holds by the convention on atoms of score $\le0$. Since $\E R=V$, \eqref{eq:strip} and \eqref{eq:transl} give
\[
V\le\E R^{-\epsilon}=V+\epsilon\bigl(1-\E[\tau R]\bigr)+O(\epsilon^2),\qquad\text{so}\quad \E[\tau R]\le1 .
\]
Second, $\Pi=\Pi^\epsilon\cup S'$ with $S'$ the atoms of score in $(0,\epsilon]$, independent of $\Pi^\epsilon$, and the hypothesis of Lemma~\ref{L:strip} holds because $\tau$ accepts atoms of score at most $\epsilon<b$. By \eqref{eq:strip} with $\Lambda=\Pi^\epsilon$,
\[
V=\E R^{\epsilon}+\epsilon\bigl(1-\E[\tau^\epsilon R^\epsilon]\bigr)+O(\epsilon^2)\bigl(1+\E R^\epsilon\bigr).
\]
Because $\E[\tau^\epsilon R^\epsilon]\ge0$ this gives $\E R^\epsilon\le V+\epsilon+O(\epsilon^2)(1+\E R^\epsilon)$, so $\E R^\epsilon$ is bounded for small $\epsilon$. By \eqref{eq:transl} $\E R^\epsilon\ge V$, hence $\E[\tau^\epsilon R^\epsilon]\ge1-O(\epsilon)$. On $\{S'=\varnothing\}$ we have $\Pi^\epsilon=\Pi$ and $\tau^\epsilon R^\epsilon=\tau R$; on its complement, which has probability $O(\epsilon)$ and is independent of $\Pi^\epsilon$, we bound $\tau^\epsilon R^\epsilon\le R^\epsilon$. Therefore $\E[\tau^\epsilon R^\epsilon]\le\E[\tau R]+O(\epsilon)$ and $\E[\tau R]\ge1-O(\epsilon)$.
\end{proof}

\begin{remark}\label{R:shiftclass}
The same argument applies in a class of rules which is closed under shifts. If $\tau=\tau_f$ takes the first atom below a nondecreasing curve $f$ with $f(0)=b>0$, then $\E R^{-\epsilon}=J(f+\epsilon)$ for $0<\epsilon<b$, where $J(f)$ denotes the expected rank of $\tau_f$, and \eqref{eq:strip} with $\Lambda=\Pi$ gives $J(f+\epsilon)=J(f)+\epsilon\bigl(1-\E[\tau R]\bigr)+O(\epsilon^2)$. Hence $\E[\tau R]=1$ if $f$ is stationary in the direction $h\equiv1$, in particular if $f$ minimises $J$. This is the identity (shift) of Theorem~\ref{T:ident}.
\end{remark}

\paragraph{Extension of the PPP range.} We compare with a PPP on a longer time interval. Let $\delta\in(0,1)$ and let $S$ be a PPP on $[-\delta,0)\times(0,\infty)$, independent of $\Pi$. Atoms of $\Pi\cup S$ are ranked together. The map $(t,x)\mapsto\bigl((t+\delta)/(1+\delta),(1+\delta)x\bigr)$ preserves the intensity and the order of scores, and sends $[-\delta,1)\times(0,\infty)$ onto $[0,1)\times(0,\infty)$. Hence the optimal expected rank on $\Pi\cup S$ is $V$ again. We use the notation $V(\boldx)$ for the value at time $0$ with the history $\boldx$, and
\[
\Omega(x)=V(\{x\})-V,\qquad x>0 ,
\]
and we denote by $\xi(x)$ the selected score of the optimal rule given the history $\{x\}$. Recall that $b=H_0$ solves $1+b=V(\{b\})$, and that an atom $x$ at time $0$ is accepted if and only if $x\le b$.

\begin{proposition}\label{P:ext}
Let $(\tau^*,\xi^*)$ be the selection of an optimal rule for $\Pi$. Then
\begin{equation}\label{eq:ext}
b\,(V-1)-\tfrac12b^2=\int_b^\infty\Omega(x)\dd x,\qquad \P[\xi(x)>x]\le\Omega(x)\le\P[\xi^*>x]\quad(x>0),
\end{equation}
and $\P[\xi(x)>x]\ge e^{-x}$.
\end{proposition}
\begin{proof}
We write $\tau=\tau^*$ and $\xi=\xi^*$. \emph{Bounds on $\Omega$.} With the history $\{x\}$ the rank of the selected atom exceeds its rank in $\Pi$ by $\ind\{\xi(x)>x\}$. The optimal rule given $\{x\}$ is a rule for $\Pi$ with the same selected atom, so $V(\{x\})\ge V+\P[\xi(x)>x]$. The optimal rule $\tau$ for $\Pi$, applied ignoring the history, gives $V(\{x\})\le V+\P[\xi>x]$. If no atom of $\Pi$ has score below $x$ then the selected score exceeds $x$, whence $\P[\xi(x)>x]\ge e^{-x}$, which is \eqref{jump-in} again.

\emph{Equality.} Fix $M>b$ and let $S$ be as above. Let $N$ be the number of atoms of $S$ with score at most $M$; it is Poisson with mean $\delta M$. Since $V(\{x\})$ is nonincreasing in $x$ and $1+x$ is increasing, $\min\{1+x,V(\{x\})\}=1+x$ for $x\le b$ and $=V+\Omega(x)$ for $x>b$.

\emph{Inequality $\int_b^M\Omega\le b(V-1)-\frac12b^2$.} The value $V$ of $\Pi\cup S$ does not increase if we drop the atoms of $S$ above $M$ and tell the observer in advance the set $S_M$ of the atoms of $S$ with score at most $M$. Given $S_M$, the observer either stops at the atom of $S_M$ with the smallest score $x_{(1)}$, at the expected rank $1+x_{(1)}$ (the atoms of $\Pi$ below $x_{(1)}$ have mean $x_{(1)}$ and no atom of $S_M$ is below it), or waits until time $0$ with the history $S_M$ and gets $V(S_M)\ge V$. Therefore, on $\{N\ge2\}$ the conditional expected rank is at least $1$, and
\[
V\ge e^{-\delta M}V+\delta e^{-\delta M}\int_0^M\min\{1+x,V(\{x\})\}\dd x+\P[N\ge2] .
\]
Since $1-e^{-\delta M}=\delta M+O(\delta^2)$ and $\P[N\ge2]=O(\delta^2)$, dividing by $\delta$ and letting $\delta\to0$ gives $\int_0^M\bigl(\min\{1+x,V(\{x\})\}-V\bigr)\dd x\le0$, that is
\[
\int_0^b(1+x-V)\dd x+\int_b^M\Omega(x)\dd x\le0 .
\]

\emph{Inequality $b(V-1)-\frac12b^2\le\int_b^M\Omega+\E(\xi-M)^+$.} Let $N_b$ and $N'$ be the numbers of atoms of $S$ with scores in $(0,b]$ and in $(b,M]$. Consider the rule $\rho$ on $\Pi\cup S$ which stops at the first atom of $S$ of score at most $b$; if there is none and $N'\le1$, it follows at time $0$ the optimal rule given the history $S'$ of the atoms of $S$ in $(b,M]$, ignoring the atoms of $S$ above $M$; if $N'\ge2$, it follows $\tau$ ignoring $S$. On $\{N_b=1\}$ the selected atom of $S$ has rank $1+\#\{\text{atoms of }\Pi\text{ below it}\}$, of mean $1+x$. On $\{N_b=0,N'=0\}$ the expected rank is $V$ plus the mean number of atoms of $S$ above $M$ and below $\xi$, which is $\delta\E(\xi-M)^+$. On $\{N_b=0,N'=1\}$ with the atom $x$ it is $V(\{x\})$ plus $\delta\E(\xi(x)-M)^+$. The events $\{N_b\ge2\}$ and $\{N_b=0,N'\ge2\}$ have probability $O(\delta^2)$ and contribute $O(\delta^2)$, and so does the extra term on $\{N'=1\}$, since $\int_b^M\E\,\xi(x)\dd x<\infty$ by the standing assumption on finite means. Hence
\[
V\le e^{-\delta M}V+\delta e^{-\delta M}\Bigl(\int_0^b(1+x)\dd x+\int_b^M\bigl(V+\Omega(x)\bigr)\dd x\Bigr)+\delta\E(\xi-M)^++O(\delta^2),
\]
and the same division by $\delta$ gives $\int_0^b(1+x-V)\dd x+\int_b^M\Omega\ge-\E(\xi-M)^+$.

Letting $M\to\infty$ in the two inequalities, and using $\E\xi<\infty$, gives the equality in \eqref{eq:ext}, since $\int_0^b(V-1-x)\dd x=b(V-1)-\frac12b^2$.
\end{proof}

Since $\Omega\ge e^{-x}$ and $1+b=V+\Omega(b)$, the identity \eqref{eq:ext} gives two bounds in terms of $b$ only:
\begin{equation}\label{eq:extb}
V\ge\Upsilon(b)\ \ge\ \min_{b>0}\Upsilon(b)=1.8502,\qquad V\le1+b-e^{-b}.
\end{equation}
The first is the bound \eqref{eq:asc} of Section~\ref{S21}, now in the PPP form. In terms of the difference $\Omega(x)-e^{-x}$ the identity is $V=\Upsilon(b)+\frac1b\int_b^\infty\bigl(\Omega(x)-e^{-x}\bigr)\dd x$, and the lower bound $\Omega(x)\ge\P[\xi(x)>x]$ gives the sharper bound $V\ge\Upsilon(b)+\frac1b\int_b^\infty\bigl(\P[\xi(x)>x]-e^{-x}\bigr)\dd x$.

\begin{remark}\label{R:extmemless}
In the class of memoryless rules the history is not used, so $\Omega(x)$ is replaced by $\P[\xi>x]$ and $V$ by $J$, and the identity reads $b(J-1)-\frac12b^2=\E(\xi-b)^+$. Since every atom of score $x\le b$ is accepted, $\P[\xi\le x]=x\,\E[\tau]$ for $x\le b$, and $\E(\xi-b)^+=\E\xi-b+\frac12b^2\E[\tau]$. Then the identity is $bJ=\E[\xi]+\frac12b^2(1+\E[\tau])$, which follows from \eqref{eq:bal0} and \eqref{eq:ss}.
\end{remark}

\begin{proposition}[{\cite[Theorem~3.2]{ASC}}]\label{P:ASCV}
Let $(\tau^*,\xi^*)$ be the selection of an optimal rule for $\Pi$. Then
\begin{equation}\label{eq:ASCV}
V\le\sqrt{2\,\E[\xi^*]\,\bigl(1+\E[\tau^*]\bigr)} .
\end{equation}
\end{proposition}
\begin{proof}
We write $\tau=\tau^*$ and $\xi=\xi^*$. Fix $a>0$. On $\Pi\cup S$ use the rule $\rho$: stop at the first atom of $S$ with score at most $a$; if there is none, apply $\tau$ to $\Pi$, which ignores the atoms of $S$. The number $M$ of atoms of $S$ with score at most $a$ is Poisson with mean $\delta a$. On $\{M=1\}$ the score $U$ of this atom is uniform on $(0,a)$, and the atoms of $\Pi$ below $U$ form a Poisson set of mean $U$; the rank of the selected atom is $1+\#\{\text{atoms of }\Pi\text{ below }U\}$ with mean $1+a/2$. On $\{M=0\}$ the atoms of $S$ are a Poisson process on $(a,\infty)$ independent of $\Pi$, and those below $\xi$ add to the rank of the atom selected by $\tau$; their number has conditional mean $\delta(\xi-a)^+$. On $\{M\ge2\}$, an event of probability $O(\delta^2)$, the rank has a finite mean. Hence
\[
\E\,\mathrm{rank}(\rho)=\delta a\Bigl(1+\frac a2\Bigr)+(1-\delta a)V+\delta\,\E(\xi-a)^++O(\delta^2)\ \ge\ V ,
\]
the inequality because $V$ is the optimal value on $\Pi\cup S$. Dividing by $\delta$ and letting $\delta\to0$,
\[
a\Bigl(1+\frac a2\Bigr)-aV+\E(\xi-a)^+\ge0\qquad(a>0).
\]
Now $\E(\xi-a)^+=\E\xi-a+\int_0^a\P[\xi\le x]\dd x$, and $\P[\xi\le x]\le x\,\E\tau$: the selected atom with score at most $x$ is one of the atoms of score at most $x$ arriving before $\tau$, whose number has mean $x\,\E\tau$ since $N_t(x)-tx$ is a martingale and $\tau<1$. Therefore
\[
\E\xi-aV+\tfrac12a^2\bigl(1+\E\tau\bigr)\ge0\qquad\text{for all }a>0 ,
\]
and the discriminant of this quadratic polynomial in $a$ is nonpositive, which is $V^2\le2\E\xi(1+\E\tau)$.
\end{proof}

\begin{remark}\label{R:bestchoice}
For the best-choice payoff ${\mathbb P}[R_\tau=1]$ the same shift argument gives 
$\E[\tau]=\P[R_\tau=1]$ at the optimum. For the optimal memoryless rule this identity is proved in \cite{GCML}.
\end{remark}

\subsection{Embedding the discrete-time problem}\label{Embedding}

Split $[0,1]$ by points $k/n$ in
$n$ equal time slots and let
$X_{k,n}$ be the minimal score over the $k$th slot, that is the minimal score of the atoms with the times in $[(k-1)/n,k/n)$. For fixed $n$ this is an independent sequence of exponential random variables with the mean $n$. Hence the rank minimisation for $X_{1,n},\ldots,X_{n,n}$ is Robbins' problem with $n$ steps. Indeed,
the distribution of scores  is not important, provided it is
known and the scores are observable. 

Now suppose at time $(k-1)/n$ the observer learns $X_{k,n}$. With this advantage one of the slot minima will be chosen. With further relaxation that only the minima count to the rank, the task becomes equivalent to Robbins' problem. This yields $v_n\le V$. 

\begin{proposition}\label{P:emb}
For every $n$, $v_n< V$.
\end{proposition}
\begin{proof}
By  Proposition \ref{P:mono},  $v_n$ is strictly increasing, hence $v_n<v_{n+1}\le V$.
\end{proof}

The convergence with a rate estimate is the subject of Section~\ref{S5}.
\section{Beta strategies}\label{S4}

The simplest memoryless rules, and those for which everything can be computed, have hyperbolic thresholds. For $b>1$ the \emph{beta strategy} $\chi$ accepts the first atom $(t,x)$ which falls below the curve
\begin{equation}\label{eq:fb}
f(t)=\frac{b}{1-t}.
\end{equation}
The case $b=2$ is notable as the optimal threshold in the score minimisation problem
${\mathbb E}\xi_{\tau}\to \inf$, which is the PPP limit for Moser's classic problem 
\cite{GnedinUniform, Moser}.

Recall that the scaled score $(1-t)x$ is the expected number of later atoms below $x$; so $\chi$ accepts an atom as soon as it expects fewer than $b$ later atoms below it. The scaling map of Section~\ref{framework} sends the curve $f$ to itself; therefore the strategy looks the same from any time point on. The condition $b>1$ ensures that the accepted score has a finite mean. We write $\chi$ both for the strategy and for its stopping time, and $(\chi,\xi)$ for the selected atom. The parameter $b$ will be suppressed from the notation unless it is needed.

The atoms below the curve arrive at the rate $f(t)$, hence the stopping time has the survival function
\[
\P[\chi>t]=\exp\Bigl(-\int_0^tf(s)\,\dd s\Bigr)=(1-t)^b,\qquad t\in[0,1).
\]

\begin{lemma}\label{L:stoppedatom}
\begin{enumerate}[label=\textup{(\roman*)},nosep]
\item[\rm(i)] The selected atom $(\chi,\xi)$ has  density $(1-t)^b{\bf 1}(0<x<f(t))$.
\item[\rm(ii)]  The scaled score $\zeta=(1-\chi)\xi$ is uniform on $(0,b)$ and independent of $\chi$.
\item[\rm(iii)]  The score $\xi$ has the tail
\begin{equation}\label{eq:Gbar}
\P[\xi>x]=\begin{cases}1-\dfrac{x}{b+1},&0\leq x\le b,\\[2mm]\dfrac1{b+1}\Bigl(\dfrac bx\Bigr)^b,&x>b.\end{cases}
\end{equation}
\end{enumerate}
\end{lemma}
\begin{proof}
(i) Let $B$ be a Borel subset of the subgraph $\{(t,x):0<x<f(t)\}$. The selected atom lies in $B$ if and only if some atom $(t,x)\in B$ of $\Pi$ is such that no other atom of $\Pi$ lies below the curve before time $t$; almost surely at most one atom of $B$ has this property. By the Mecke formula (Lemma~\ref{ap-L:mecke}), applied to the function which is $\ind_B(t,x)$ times the indicator that the configuration has no atom $(s,y)$ with $s<t$ and $y<f(s)$, and since adding the atom $(t,x)$ does not change the atoms before $t$,
\[
\P[(\chi,\xi)\in B]=\int_B\P[\Pi\text{ has no atom below the curve before }t]\,\dd t\,\dd x=\int_B(1-t)^b\,\dd t\,\dd x .
\]
(ii) In the variables $(t,z)$ with $z=(1-t)x$ we have $\dd x=\dd z/(1-t)$, and the joint density becomes $(1-t)^{b-1}\,\dd t\,\dd z$ on $(0,1)\times(0,b)$, whence (ii). For (iii), the density of $\xi$ at $x$ is 
$$\int_{(1-b/x)^+}^1(1-t)^b\dd t,$$
 integrating gives \eqref{eq:Gbar}.
\end{proof}
Thus $\xi$ is a mixture of the uniform distribution on $(0,b)$ with weight $b/(b+1)$ and a Pareto law on $(b,\infty)$ with weight $1/(b+1)$. The moments are easily computed:
\[
\E[\chi]=\frac{1}{b+1},\qquad \E[\xi]=\int_0^\infty\P[\xi>x]\,\dd x=\frac{b^2}{2(b-1)},\qquad \E[(1-\chi)\xi]=\frac b2 .
\]

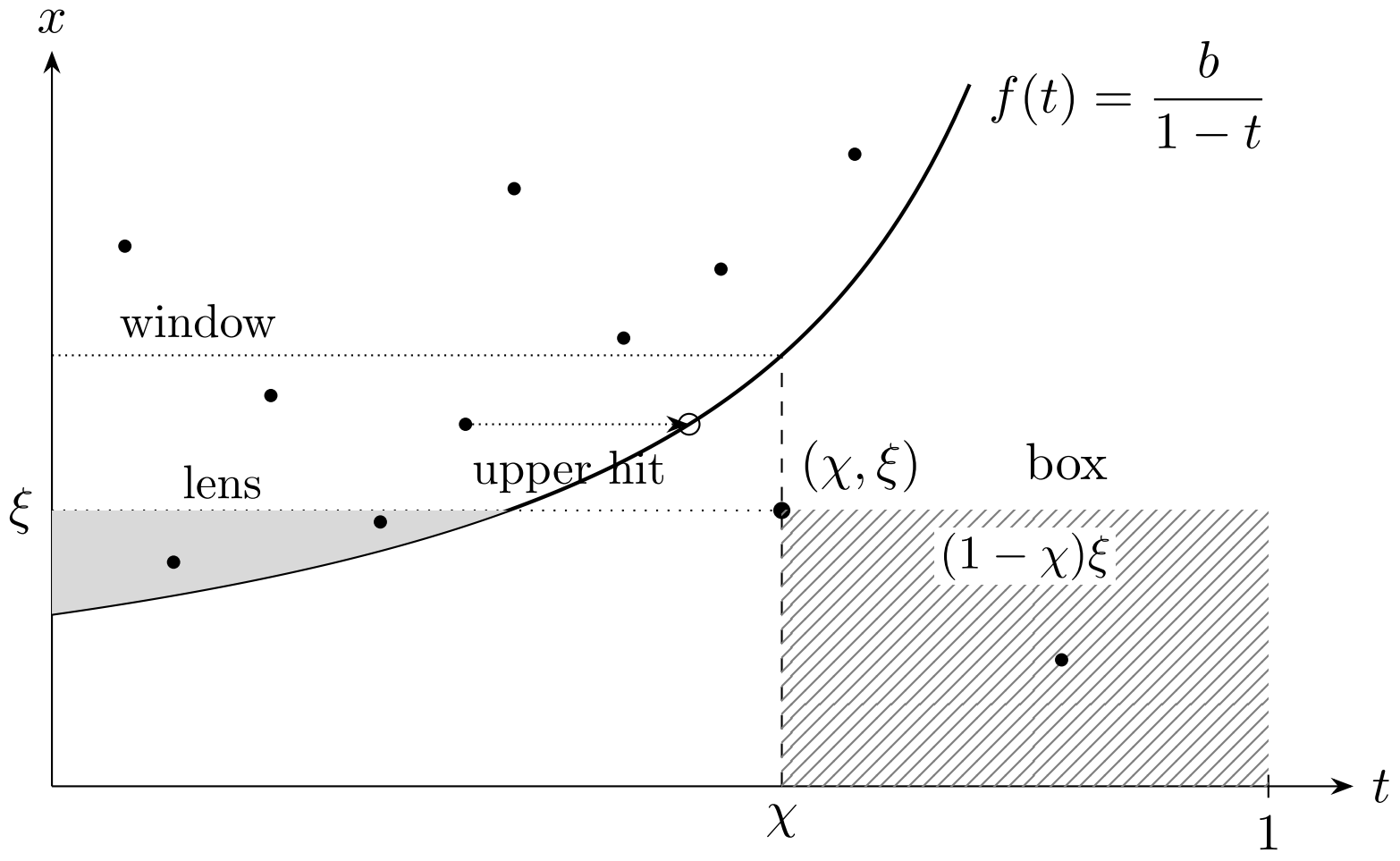
\begin{figure}[t]\centering
\begin{tikzpicture}[>=Stealth,x=9cm,y=0.85cm]
\draw[->] (0,0)--(1.07,0) node[right]{$t$};
\draw[->] (0,0)--(0,6.4) node[above]{$x$};
\draw (1,0.1)--(1,-0.1) node[below]{$1$};
\draw[thick,domain=0:0.755,samples=60,smooth] plot (\x,{1.5/(1-\x)});
\node[right] at (0.755,6.0) {$f(t)=\dfrac{b}{1-t}$};
\draw[dashed] (0.6,0)--(0.6,3.75);
\fill (0.6,2.4) circle (1.8pt) node[above right] {$(\chi,\xi)\qquad{\rm box}$};
\draw[dotted] (0,2.4)--(0.6,2.4);
\node[left] at (0,2.4) {$\xi$};
\node[below] at (0.6,0) {$\chi$};
\fill[gray!30] (0,1.5) -- plot[domain=0:0.375,samples=40,smooth] (\x,{1.5/(1-\x)}) -- (0.375,2.4) -- (0,2.4) -- cycle;
\node[font=\small] at (0.14,2.65) {lens};
\fill (0.10,1.95) circle (1.4pt); \fill (0.27,2.30) circle (1.4pt);
\foreach \p in {(0.06,4.7),(0.18,3.4),(0.38,5.2),(0.47,3.9),(0.34,3.15),(0.66,5.5),(0.55,4.5)}{\fill \p circle (1.4pt);}
\draw[densely dotted] (0,3.75)--(0.6,3.75);
\node[font=\small,above] at (0.12,3.75) {window};
\draw[densely dotted,->] (0.34,3.15)--(0.5238,3.15);
\draw (0.5238,3.15) circle (2.2pt);
\node[font=\small,below left] at (0.52,3.08) {upper hit};
\fill[pattern=north east lines,pattern color=gray] (0.6,0) rectangle (1,2.4);
\fill (0.83,1.1) circle (1.4pt);
\node[font=\small,fill=white,inner sep=1pt] at (0.8,2.0) {$(1-\chi)\xi$};
\end{tikzpicture}
\caption{The beta strategy with  parameter $b=1.5$. The first atom below the curve is selected, and given $\chi=t$ the score $\xi$ is uniform on $[0,f(t)]$. The rejected atoms which count for the rank lie in the shaded {\it lens} between the curve and level $\xi$; the later atoms below $\xi$ lie in the hatched {\it box}, of the area $(1-\chi)\xi$. The {\it window} at time $\chi$ is the rectangle south-west of the vertex $(\chi,f(\chi))$. A rejected atom enters the window by an upper hit, when the curve rises through its score.}\label{F1}
\end{figure}

\subsection{The expected rank}

For the beta strategy there is a simple formula for the expected rank due to \cite{ASC}.
Given $(\chi,\xi)=(t,x)$, the atoms before $t$ and the atoms after $t$ are independent Poisson processes. The later atoms below $x$ lie in the {\it box} $(t,1)\times(0,x)$ of the area $\bar{t}x$. Before $t$ the atoms are above the curve, so those below level $x$ lie in the \emph{lens} between the curve and the level, see Figure~\ref{F1}. The lens is empty if $x\le b$. Denote by $g(x):=(1-b/x)^+$ the inverse of $f$ (it vanishes for $x\le b$), and let $G$ be the primitive of $g$,
\[
G(x)=\int_0^xg(y)\,\dd y=\Bigl(x-b-b\log\frac xb\Bigr)\ind\{x>b\} .
\]
The lens extends over the times $t<g(x)$, and it has the area
\[
\int_0^{g(x)}\bigl(x-f(t)\bigr)\,\dd t=G(x).
\]
This is Young's identity: the area $F(t)=\int_0^tf(s){\rm d}s$ under the curve and the area $G(f(t))$ to the left of the curve add up to $tf(t)$; for $t=g(x)$ it says that the lens, which is the rectangle $(0,g(x))\times(0,x)$ without the area under the curve, has the area $G(x)$. 

\begin{proposition}\label{P:beta}
Given $(\chi,\xi)=(t,x)$, the number of rejected atoms below $\xi$ is Poisson with the mean 
$G(x)+\bar{t}x$.
Hence $R_\chi-1$ has a mixed Poisson distribution,
and the expected rank is
\begin{equation}\label{eq:Wb}
J_b:=\E[R_\chi]=1+\frac b2+\frac1{b^2-1}.
\end{equation}
\end{proposition}
\begin{proof}
We have $\E[R_\chi]=1+\E[(1-\chi)\xi]+\E[G(\xi)]$ and $\E[(1-\chi)\xi]=b/2$. Since $G(\xi)=\int_0^\xi g(y)\dd y$, Fubini's theorem gives
\[
\E[G(\xi)]=\int_0^\infty g(y)\,\P[\xi>y]\,\dd y=\frac1{b+1}\int_b^\infty\Bigl(1-\frac by\Bigr)\Bigl(\frac by\Bigr)^b\dd y=\frac1{b+1}\Bigl(\frac b{b-1}-1\Bigr)=\frac1{b^2-1}.\qedhere
\]
\end{proof}
The formula \eqref{eq:Wb} appeared in \cite{ASC}, and $J_2=7/3$  in \cite{BF},
as asymptotic evaluation of discrete-time rules.
We shall often take $b=2$, because this makes the formulas most  simple.

The minimiser within the beta class has parameter
\begin{equation}\label{eq:bstar}
b^*=1.9469,\qquad{\rm with~~} J_{b^*}=2.3318,
\end{equation}
where $b^*$ is  a root of  $b^4-2b^2-4b+1=0$.
The optimum is very flat: $J_2-J_{b^*}=0.0015$. 

\subsection{Sliding window}\label{S42}
The beta strategy has a convenient description by the \emph{sliding window}, the rectangle
$[0,t]\times [0,f(t)]$,  south-west of the point $(t,f(t))$ of the graph, which is the upper-right vertex of the window.
 As $t$ grows, the vertex slides up along the graph of $f$.   The window remains empty until one of two events occurs:
a \emph{right hit} occurs when a new atom arrives with the score below $f(t)$, so that it is acceptable by the  beta strategy; and
an \emph{upper hit} occurs when the vertex rises through the score of a past atom, which was rejected at its arrival and enters the window from above.
The two kinds of hits are independent Poisson processes with intensities $f(t)$ and $t\,f'(t)$, and the total intensity is $\frac{\dd}{\dd t}\bigl(tf(t)\bigr)=b/(1-t)^2$. Therefore the time $T$ of the first hit of any kind satisfies
\begin{equation}\label{eq:hit}
\P[T>t]=\exp\Bigl(-\frac{bt}{1-t}\Bigr),\qquad \P[\text{first hit is a right hit}]=\int_0^1\frac b{1-t}\,e^{-bt/(1-t)}\dd t=b\,e^bE_1(b)=:P_R,
\end{equation}
with the exponential integral function
$$E_1(b)=\int_b^\infty u^{-1}e^{-u}\,\dd u,$$ 
for $b=b^*$ the probability is $0.7181$. At the time of the right hit which selects $(\chi,\xi)$, the atoms of the window falling in the lens below $\xi$ are the rejected atoms counted in the rank of $\xi$: they entered the window by upper hits at  times $t<g(\xi)$. Since the curve reaches level $\xi$ at time $g(\xi)$, the mean number of such hits given $\xi=x$ is $\int_0^{g(x)}sf'(s)\,\dd s=G(x)$, in agreement with Proposition~\ref{P:beta}.

\subsection{Initial rank and overall rank}
 For the selected atom $(\chi, \xi)$ the {initial rank} $I_{\xi}:=1+r(\xi,\boldsymbol X_\chi)$ is the rank among the scores observed up to time $\chi$, and the {overall rank} $R_\chi=I+\#\{\text{later atoms below }\xi\}$ is the rank relative to all atoms. By Proposition~\ref{P:beta}, $I-1$ is Poisson
 with the mean $G(x)$ given $\xi=x$, which vanishes for $x\le b$. Using the Pareto part of the law of $\xi$, with the substitution $y=x/b$,
\begin{equation}\label{eq:PI}
\P[I_{\chi}=i]=\frac b{b+1}\biggl\{\mathbf 1\{i=1\}+\int_1^\infty\frac{e^{-b(y-1)}}y\,\frac{\bigl[b(y-1-\log y)\bigr]^{i-1}}{(i-1)!}\,\dd y\biggr\},
\end{equation}
in particular, since $\int_1^\infty y^{-1}e^{-b(y-1)}\dd y=e^bE_1(b)$,
\begin{equation}\label{eq:PI1}
\P[I_{\chi}=1]=\frac{b\,(1+e^bE_1(b))}{b+1},\qquad \E[I_{\chi}]=1+\frac1{b^2-1}.
\end{equation}

For the overall rank recall that by Lemma~\ref{L:stoppedatom} $\zeta=(1-\chi)\xi$ is uniform on $(0,b)$, and independent of $1-\chi$ with Beta$(b,1)$ distribution. The total area of the box 
and the lens of $\xi$ is
$$
\Sigma:=\zeta+G\Bigl(\frac\zeta{1-\chi}\Bigr),
$$
therefore

$$
{\mathbb P}[R_{\chi}=r]={\mathbb E}\Bigr[
e^{-\Sigma}\,\frac{\Sigma^{r-1}}{(r-1)!}\Bigr],
$$
the expectation being over $\zeta$ and $\chi$. The distribution of  $R_\chi$ is heavy tailed: 
$\P[R_\chi>r]$ decays like $r^{-b}$, because $\xi$ itself  has the Pareto tail of index $b$. See Table~\ref{T:ranks} for the numerical values.
\begin{table}[h]\centering\small
\begin{tabular}{r|ccc|ccc}\toprule
 & \multicolumn{3}{c|}{initial rank $\P[I=i]$} & \multicolumn{3}{c}{overall rank $\P[R_\chi=r]$}\\
$i,r$ & $b^*$ & $1.9947$ & $2$ & $b^*$ & $1.9947$ & $2$\\\midrule
1 & 0.9043 & 0.9072 & 0.9076 & 0.4161 & 0.4105 & 0.4099\\
2 & 0.0453 & 0.0444 & 0.0443 & 0.2779 & 0.2780 & 0.2780\\
3 & 0.0181 & 0.0176 & 0.0175 & 0.1557 & 0.1580 & 0.1582\\
4 & 0.0094 & 0.0091 & 0.0090 & 0.0760 & 0.0780 & 0.0783\\
5 & 0.0056 & 0.0054 & 0.0054 & 0.0342 & 0.0353 & 0.0355\\
6 & 0.0036 & 0.0035 & 0.0035 & 0.0153 & 0.0158 & 0.0158\\
7 & 0.0025 & 0.0024 & 0.0024 & 0.0074 & 0.0075 & 0.0076\\
8 & 0.0018 & 0.0017 & 0.0017 & 0.0041 & 0.0041 & 0.0041\\
9 & 0.0014 & 0.0013 & 0.0013 & 0.0026 & 0.0025 & 0.0025\\
10 & 0.0010 & 0.0010 & 0.0010 & 0.0018 & 0.0017 & 0.0017\\
$\ge11$ & 0.0065 & 0.0060 & 0.0059 & 0.0085 & 0.0080 & 0.0080\\\midrule
mean & 1.3583 & 1.3357 & 1.3333 & 2.3318 & 2.3330 & 2.3333\\\bottomrule
\end{tabular}
\caption{Rank probabilities of the beta strategy. The entry for $i=1$ agrees with \eqref{eq:PI1}, and the means are $1+1/(b^2-1)$ and $J_b$ (a quadrature of the formula for $\P[R_\chi=r]$ reproduces $J_b$ to $10^{-5}$). A direct simulation of the Poisson process ($4\cdot10^5$ paths, the strategy applied to the atoms and not to the representation above) gives for $b^*$: $\P[I=1]=0.9046$, $\P[R_\chi=r]=0.4170,\,0.2784,\,0.1546,\,0.0758,\,0.0343$ for $r=1,\dots,5$ (standard errors $\le0.001$), and $\E[\chi]=0.3394$ against $1/(b+1)=0.3393$.}\label{T:ranks}
\end{table}

\subsection{Continuation from a  reduced state}\label{S44}
 Suppose that at time $t$ the observer only knows  the content of rectangle $[0,t]\times[0,B]$, and let 
\begin{equation}\label{state-B}
0\leq x_1\leq \dots\leq x_k\leq B
\end{equation}
be the scores on the observed atoms. The configuration in $[0,t]\times (B,\infty)$ 
above the bound $B$ stays unexplored, the unknown scores there being a Poisson scatter of intensity 
$t$ on $(B,\infty)$. This partial state (\ref{state-B}) becomes an instance of the full  history
 ${\boldsymbol X}_t$ in the extreme case $B=\infty, k=\infty$. 
If a new atom $(t,x)$ is added  to the configuration, accepting it at time $t$ costs the expected rank
\begin{equation}\label{eq:stopY}
1+r(x,\boldx)+t\,(x-B)^++(1-t)\,x ,   ~~{\rm where}~~~{\boldsymbol x}=\{x_1,\ldots,x_k\},
\end{equation}
which extends \eqref{eq:acc}: the third term is the mean number of the unknown past atoms below $x$.

Now consider a beta strategy with parameter $b$ and let $(\chi, \xi)$ be the accepted atom.
If the strategy starts acting at time $t$, that is, if it is applied to the arrivals over $[t,1]$, 
by self-similarity  it selects an atom identical in distribution with 
$$\left(t+\bar{t}\chi,\, {\xi}/{\bar{t}}\right).$$

\begin{proposition}\label{P:Kb}
In the state {\rm (\ref{state-B})} with unknown scores above $B$
 let the beta strategy  be applied to the atoms arriving after time $t$.
 Then the expected overall rank of the selected atom is
\begin{equation}\label{eq:Kb}
W_b(t;\boldx,B):=J_b+\sum_{i=1}^k\P\bigl[\xi>(1-t)x_i\bigr]+\frac t{1-t}\,\E[(\xi-(1-t)B)^+] ,
\end{equation}
where for $a\ge0$
\begin{equation}\label{eq:Tb}
\E[(\xi-a)^+]=\int_a^\infty\P[\xi>x]\,\dd x=\begin{cases}(b-a)-\dfrac{b^2-a^2}{2(b+1)}+\dfrac b{b^2-1},&a\le b,\\[2mm]\dfrac{b^b\,a^{1-b}}{b^2-1},&a>b.\end{cases}
\end{equation}
\end{proposition}
\begin{proof} By self-similarity of the beta strategy the selected score $\xi/\bar{t}$ has rank $J_b$ 
among the arrivals on $[t,1]$. 
The distribution of  $\xi$ determined in
  Lemma~\ref{L:stoppedatom} allows us to evaluate the contributions of the known scores
$x_i$ to the rank (the sum) and the mean overshoot  ${\mathbb E}[\xi/\bar{t}-B]^+$ that accounts for the unseen atoms.
\end{proof}
Special cases. (i)
If all past atoms are known, then with $B=\infty$ equation
(\ref{eq:Kb}) becomes the {\it continuation value} of the beta strategy:
\begin{equation}\label{eq:Cb}
W_b(t;\boldx,\infty):=J_b+\sum_{i}\P\bigl[\xi>(1-t)x_i\bigr].
\end{equation}

(ii) If the history was not observed, then with $B=0$ we have
 $$W_b(t;\varnothing,0)=J_b+\frac t{1-t}\,\E \xi.$$ 

(iii) If the content of the window of the beta strategy was observed, then with 
$B=f(t)=b/(1-t)$ we have from $\E[(\xi-b)^+]=b/(b^2-1)$,
\begin{equation}\label{eq:Kwin}
W_b(t;{\boldsymbol x}, f(t))=J_b+\sum_{i}\P\bigl[\xi>(1-t)x_i\bigr]+\frac{t}{1-t}\,\frac b{b^2-1},
\end{equation}
the sum being over the atoms in the window. 

\subsection{A first-hit decomposition of the expected rank}\label{S45}

The sliding window approach  gives a second derivation of \eqref{eq:Wb}. Condition on the time 
$T=t$ of the first hit, 
with distribution \eqref{eq:hit}. If it is a right hit, the strategy stops at an atom 
whose scaled score is uniform on $(0,b)$ and the initial rank is one: thus 
 the expected rank is $1+b/2$. If an upper hit is the first, 
the upper side of the window contains one atom, with score $f(t)$, and by \eqref{eq:Kwin} (with $\P[\xi>b]=\frac1{b+1}$) the expected rank is
\[
W_b(t; \{f(t)\}, f(t))=J_b+\frac1{b+1}+\frac t{1-t}\,\frac b{b^2-1}.
\]
By \eqref{eq:hit}, $P_R$ is the probability that the first hit is right. An upper hit at time $T=t$ occurs with  intensity $bt/(1-t)^2$, and with  substitution $u=t/(1-t)$,
\[
\E\Bigl[\frac T{1-T};\ \text{first hit is upper}\Bigr]=b\int_0^\infty\frac{u^2}{1+u}\,e^{-bu}\,\dd u=\frac1b-1+P_R ,
\]
because $\frac{u^2}{1+u}=u-1+\frac1{1+u}$ and $\int_0^\infty\frac{e^{-bu}}{1+u}\dd u=e^bE_1(b)$. Averaging over the first hit,
\[
J_b=P_R\Bigl(1+\frac b2\Bigr)+(1-P_R)\Bigl(J_b+\frac1{b+1}\Bigr)+\frac b{b^2-1}\Bigl(\frac1b-1+P_R\Bigr),
\]
and after the terms with $J_b$ are collected on the left,
\[
P_R\,J_b=P_R\Bigl(1+\frac b2\Bigr)+\frac{1-P_R}{b+1}+\frac{1-b}{b^2-1}+\frac{b\,P_R}{b^2-1}=P_R\Bigl(1+\frac b2\Bigr)+\frac{P_R}{b^2-1}.
\]
The exponential integral cancels, and we recover $J_b=1+\frac b2+\frac1{b^2-1}$.

\begin{remark}
Proposition~\ref{P:Kb} gives upper bounds for the thresholds of the overall optimal rule. Consider the state at time $0$ in which an atom with  score $x$ has arrived and some $k-1\ge0$  earlier atoms have the same score. Accepting costs $1+x$; rejecting and continuing with a beta strategy costs $J_b+k\,\P[\xi>x]$ by \eqref{eq:Cb}. If the second is smaller for some $b$, the optimal rule rejects. For $k=1$, which is the first atom with the empty history, and $b\ge x$ the inequality becomes $x>(b+1)J_b/(b+2)$; the minimum of the right side over $b$ is $1.7289$, attained at $b=1.798$. Hence the initial threshold of the optimal rule does not exceed $1.7289$. For $k=2,3,4$ (states with one, two, three earlier scores near $x$, in which the optimal threshold sticks to the past score) the same computation gives the bounds $1.9575$, $2.1320$, $2.2772$. These are only upper bounds, because the true continuation value is below that of the beta strategy.
\end{remark}

\section{The gap between $v_n$ and $V$}\label{S5}

Methods of Poisson approximation can be used to assess the convergence of the set of slot-wise minimal atoms to the PPP (see Section~\ref{Embedding}).
This, however, does not allow us  to estimate the convergence gap $V-v_n$,
 as one also needs to match the information flows.
To bound the gap from above we employ another embedding of an i.i.d.\ sequence of random length in the PPP, and adopt the optimal rule on $n$ scores to  choose an atom.
The scores observed in a window $[0,T]\times(0,n)$ form a sequence of random length, to which we can apply a discrete-time stopping rule for $n'<n$ scores,
extending the rule if necessary with a beta strategy acting after  time $T$.

We begin with a rank-score relation in the spirit of \cite{GIks}.

\begin{lemma}\label{L:moment}
Let $U_1<\dots<U_m$ be the order statistics of $m$ independent ${\rm U}[0,1]$ random variables, and let $\sigma\in\{1,\dots,m\}$ be a random index.
Then
\[
m\,\E[U_{\sigma}]\le 4\,\E[\sigma]+5\,.
\]
\end{lemma}
\begin{proof}
We represent the vector $(U_1,\dots,U_m)$ as $(S_1,\dots,S_m)/S_{m+1}$, where $S_1<S_2<\cdots$ are the points of a unit rate Poisson process, $S_0=0$; this is no loss of generality, since the random index $\sigma$ may be taken to be a randomised function of the vector. Let $M:=\max_{0\le k\le m+1}(S_k-2k)\ge0$. Since $\E\bigl[\exp\{\frac12(S_1-2)\}\bigr]=2/\mathrm e<1$, the process $\exp\{\frac12(S_k-2k)\}$ is a non-negative supermartingale started at $1$. By Doob's maximal inequality $\P[M\ge y]\le e^{-y/2}$, hence $\E[M]\le2$. Next,
\[
\P[S_{m+1}<m/2]\le e^{m/2}\,\E[e^{-S_{m+1}}]=\tfrac12\bigl(\sqrt{\mathrm e}/2\bigr)^m,\qquad\text{and}\qquad m\cdot\tfrac12(\sqrt{\mathrm e}/2)^m\le1 .
\]
If $S_{m+1}\ge m/2$ then $mU_{\sigma}=mS_{\sigma}/S_{m+1}\le2S_{\sigma}\le2(M+2{\sigma})$, and always $mU_{\sigma}\le m$. Hence
\[
m\,\E[U_{\sigma}]\le 2\E[M]+4\E[\sigma]+m\,\P[S_{m+1}<m/2]\le4+4\E[\sigma]+1.\qedhere
\]
\end{proof}

\begin{theorem}\label{T:gap}
There are constants $0<c\le C<\infty$ such that for every $n\ge2$
\[
\frac cn\ \le\ V-v_n\ \le\ C\sqrt{\frac{\log n}{n}}\,.
\]
\end{theorem}

\begin{proof}[Proof of the upper estimate in {\rm Theorem~\ref{T:gap}}]
We may assume that $n$ is large enough for our purposes: for each of the finitely many remaining $n$ we have $0<V-v_n\le V$ by Proposition~\ref{P:mono}, so the two estimates hold for them after taking larger $C$ and smaller $c$.

For the upper bound,
put
\[
\theta=n^{-1/2},\qquad T=1-\theta,\qquad d=2\sqrt{n\log n},\qquad n'=\lfloor nT-d\rfloor ,
\]
and take $n$ so large that $n'\ge n/2$. We construct a rule $\rho$ for the Poisson process and show that
\begin{equation}\label{eq:gapmain}
V\le\E[R_\rho]\le v_{n'}+C'\sqrt{\log n/n}\,.
\end{equation}
Since $v_{n'}\leq  v_n$  this will prove the bound. 

\emph{The rule.} Let $N\stackrel{d}{=}{\rm Poisson}(nT)$, independent of i.i.d. $\xi_1,\xi_2,\dots$ with uniform distribution on $(0,n)$. 
We identify $N$ with 
 the number of atoms in the rectangle $[0,T]\times(0,n)$, and   $\xi_1,\xi_2,\dots,\xi_N$ with their consecutive scores. 
 Let $\sigma\le n'$ be an optimal stopping time for $n'$ such scores,  so that $\xi_\sigma$ has the expected rank $v_{n'}$ among $\xi_1,\dots,\xi_{n'}$. The rule $\rho$ acts as  $\sigma$ on the first
$n'$ atoms of the rectangle as they arrive, 
but  if $N<n'$ then on the interval $[T,1]$   the rule $\rho$  proceeds as the beta strategy with $b=4$, 
hence stops at an atom  below the hyperbola $4/(1-t)$.

\emph{The event $N\ge n'$.} The selected score is below $n$, so an atom below it is either in the rectangle or arrives after $T$. Therefore
\[
R_\rho=\rho_0+\rho_1+\rho_2,
\]
where $\rho_0$ is the rank of $\xi_\sigma$ among $\xi_1,\dots,\xi_{n'}$, where $\rho_1=\#\{n'<k\le N:\ \xi_k<\xi_\sigma\}$, and where $\rho_2$ is the number of atoms after $T$ with the score below $\xi_\sigma$. The event $\{N\ge n'\}$ is independent of the sequence $\xi_1,\xi_2,\dots$, hence $\E[\rho_0\,\mathbf 1\{N\ge n'\}]\le v_{n'}$. Given $N$ and $\xi_1,\dots,\xi_{n'}$, the scores $\xi_k$, $k>n'$, are independent uniform on $(0,n)$, so 
$$\E[\rho_1\mathbf 1\{N\ge n'\}]\le\E[(N-n')^+]\,\E[\xi_\sigma]/n.$$ The atoms after $T$ are independent of the configuration in the rectangle, thus
$$\E[\rho_2\mathbf 1\{N\ge n'\}]\le(1-T)\,\E[\xi_\sigma].$$ By Lemma~\ref{L:moment} applied to $\xi_k/n$, $k\le n'$, and since $n\le 2n'$ and $v_{n'}\le V\le J_{b^*}<2.34$,
\[
\E[\xi_\sigma]=\frac n{n'}\;n'\,\E\bigl[\frac{\xi_\sigma}n\bigr]\le2\,(4v_{n'}+5)\le C_1:=8\cdot2.34+10 .
\]
Finally $\E[(N-n')^+]\le(nT-n')+\E[|N-nT|]\le d+1+\sqrt n$, and $n(1-T)=\sqrt n$. Altogether
\[
\E\bigl[R_\rho\mathbf 1\{N\ge n'\}\bigr]\le v_{n'}+C_1\Bigl(\frac{2\sqrt{n\log n}+\sqrt n+1}n+\frac1{\sqrt n}\Bigr)\le v_{n'}+C_2\sqrt{\frac{\log n}n}.
\]

\emph{The event $N<n'$.} By the Chernoff bound for the lower tail of a Poisson variable with the mean $nT\le n$, and since $nT-n'\ge d$,
\[
\P[N<n']\le\exp\Bigl(-\frac{d^2}{2nT}\Bigr)\le\exp(-2\log n)=1/n^{2}.
\]
Let $Z$ be the number of atoms after $T$ below level $n$; it is Poisson with the mean $n\theta=\sqrt n$. Let $\hat\xi$ be the score selected by the beta strategy after $T$, let $A$ be the number of atoms after $T$, other than the selected one, below $\hat\xi$, and let $B$ be the number of atoms before $T$ with the score in $[n,\hat\xi)$. The variables $Z,A,B$ are determined by the atoms outside the rectangle, hence independent of $N$. If $\rho$ selects an atom of the rectangle, then $R_\rho\le N+Z$; otherwise $R_\rho\le1+N+A+B$. In both cases, on $\{N<n'\}$,
\[
R_\rho\le n'+Z+A+B.
\]
By Proposition~\ref{P:beta} on the interval $[T,1)$, $\E[A]=\frac b2+\frac1{b^2-1}=2+\frac1{15}$ for $b=4$. Given the atoms after $T$, $B$ is Poisson with the mean $T(\hat\xi-n)^+$, and $\hat\xi=\hat\zeta/\theta$, where $\hat\zeta$ has the law of $\xi$ in Lemma~\ref{L:stoppedatom} with $b=4$. By \eqref{eq:Tb}, since $n\theta=\sqrt n\ge4$,
\[
\E[B]\le\frac1\theta\,\E[(\hat\zeta-n\theta)^+]=\frac1\theta\cdot\frac{4^4}{15\,(n\theta)^3}=\frac{256}{15\,n}.
\]
Hence
\[
\E[R_\rho\mathbf 1\{N<n'\}]\le n^{-2}\bigl(n'+\sqrt n+3+\frac{256}{15n}\bigr)\le2/n .
\]
Adding the two parts gives \eqref{eq:gapmain}.
\end{proof}

\begin{remark}
The parameters are chosen so that the second event has probability $1/n^{2}$: then the rank is at most of the order $n$, which allows a deficit $nT-n'$ of the order $\sqrt{n\log n}$. With a deficit of the order $\sqrt n$ the probability of the event would stay bounded away from $0$. 
\end{remark}

\begin{proof}[Proof of the lower estimate in {\rm Theorem~\ref{T:gap}}]
The proof of Proposition~\ref{P:emb} shows that each rule in the PPP problem gives a rule for the $n$ slot minima. We now compare the two ranks more carefully. Let $\tau^*$ be an optimal rule of the PPP problem, and suppose it selects the atom $(t,x)$ in the slot with index $k=\lceil nt\rceil$. The rule for the slot minima selects the minimum of slot $k$, with score $X_k\le x$. For a slot $j\ne k$ let $N_j(x)$ be the number of atoms in the slot below $x$. In the PPP problem the slot $j$ contributes $N_j(x)$ to the rank of the selected atom if $j\neq k$, whereas in the slot problem it contributes $\mathbf 1\{X_j<X_k\}\le\mathbf 1\{N_j(x)\ge1\}$. Slot $k$ contributes $1$ or more in each. Therefore, pathwise, the rank in the PPP problem exceeds the rank in the slot problem by at least
\[
D=\sum_{j>k}\bigl(N_j(x)-1\bigr)^+ .
\]
Given $(t,x)$ the later slots are independent and $N_j(x)$ is Poisson with the mean $\mu=x/n$, and $\E[(N_j-1)^+]=\mu-1+e^{-\mu}\ge\mu^2/2-\mu^3/6$. Hence
\[
v_n\le V-\E[D],\qquad \E[D]\ge\E\Bigl[(n-k)\Bigl(\frac{x^2}{2n^2}-\frac{x^3}{6n^3}\Bigr)\Bigr],
\]
where $D\ge0$ and the lower bound is nonnegative. By Fatou's lemma $\liminf_n n(V-v_n)\ge\frac12\E[(1-\tau^*)(\xi^*)^2]>0$ for the atom $(\tau^*,\xi^*)$ selected by $\tau^*$. Together with $v_n<V$ this gives the constant $c$ for all $n$.
\end{proof}
The reason for the order $1/n$ is that in the PPP problem all atoms below the selected score count for the rank, whereas in the slot-wise minima problem only one atom per slot counts. 
\section{Memoryless rules}\label{S6}

A  memoryless rule stops at
the atom $(\tau,\xi)$, which is the first  below a given  increasing threshold curve $f$.
Thus  the acceptance condition for atom $(t,x)$ is $x\leq f(t)$ regardless of the past.

Write $F(t):=\int_0^tf(s)\,\dd s$ and $b:=f(0)$. We call $f$ \emph{admissible} if it is nonnegative, nondecreasing and differentiable, with
$$F(1)=\infty\qquad\text{and}\qquad\int_0^1f^2(t)e^{-F(t)}\dd t<\infty .$$
The first condition makes the rule stop almost surely, since
$$\P[\tau>t]=e^{-F(t)}.$$
The second condition ensures that the selected score $\xi$ has a finite mean. Thus $f$ is the hazard rate for the stopping time $\tau$, and $e^{-F}$ the survival function.
Let $$m(t):=\int_t^1e^{-F(u)}\dd u,$$ 
so that $m(0)=\E[\tau]$, and  let $g$ be the generalised inverse of $f$ with $g=0$ on $[0,b]$ and 
$$G(x):=\int_0^xg(y)\,\dd y.$$ 
Young's identity connects the functions as  $F(t)+G(f(t))=tf(t)$, so that
\[
A(t):=tf(t)-F(t)=G(f(t))
\]
is the area of the lens within the subgraph below level $f(t)$ (Figure~\ref{F1}). Let $J(f)$ be the expected overall rank of the rule, and
\[
W=\inf_fJ(f)
\]
the value of the best memoryless rule. The sequence $w_n$ is strictly increasing \cite[Theorem~2.4]{ASC}, and its limit is $W$ \cite[Section~5]{GJap}; in \cite{BF, ASC} the value $W$ is defined as this limit.
For the beta strategies $f(t)=b/(1-t)$, $J=J_b$, and $A$, $G$ are those of Section~\ref{S4}.

\subsection{The selected  atom}

Similarly to  Lemma \ref{L:stoppedatom} we have:

\begin{proposition}\label{P:stopped}
The selected atom $(\tau,\xi)$ has  density $e^{-F(t)}{\bf 1}(0\leq x\leq f(t))$. Hence $\tau$ has  density $f(t)e^{-F(t)}$. Given $\tau=t$ the score is uniform on $(0,f(t))$, and $\xi$ has  density $\varphi(x)=m(g(x))$, which equals $\E[\tau]$ for $x\le b$. Moreover, 
$$\E[f(\tau)]=\int_0^1 f^2e^{-F}\dd t=2\E[\xi].$$
\end{proposition}
\begin{proof}
The rule selects the atom $(t,x)$ with $x\le f(t)$ when no atom lies below the graph of $f$ before $t$, which has the probability $e^{-F(t)}$; this is the joint density. Integrating over $x\le f(t)$ gives the density of $\tau$, and over the times $t\ge g(x)$ at which $x\le f(t)$ gives $\varphi(x)=\int_{g(x)}^1e^{-F}=m(g(x))$, with $g(x)=0$ for $x\le f(0)$. Finally $\E[f(\tau)]=\int_0^1f\cdot fe^{-F}\,\dd t$ and $\E[\xi]=\int_0^1\frac{f}{2}\,fe^{-F}\,\dd t$.
\end{proof}

The density $\varphi$ is non-increasing, with the modal value $\varphi(0)=\E[\tau]$. This gives two simple inequalities which do not depend on the shape of $f$ \cite{ASC}.
\begin{lemma}\label{L:Ester}
\begin{align}
\P[\xi\le x]&\le x\,\E[\tau],\quad\text{\rm with equality iff }x\le b,\label{eq:E1}\\
\E[(\xi-a)^+]&\le\E[\xi]-a+\tfrac12a^2\,\E[\tau],\quad\text{\rm with equality iff }a\le b.\label{eq:E2}
\end{align}
Consequently $\E[\xi]\ge1/(2\E[\tau])$.
\end{lemma}
\begin{proof}
We integrate $\varphi(x)\le\E[\tau]$ to get \eqref{eq:E1}. Then $\E[(\xi-a)^+]=\E[\xi]-a+\int_0^a\P[\xi\le x]\,\dd x$, which gives \eqref{eq:E2}. For the last claim,  $\E[\xi]=\int_0^\infty\P[\xi>x]\,\dd x$ is minimised under the constraint $\P[\xi>x]\ge(1-x\E[\tau])^+$. 
\end{proof}

\subsection{Forms of the loss functional}
The loss functional expressed via $f$ and its transforms
has numerous forms obtained by manipulating integrals.
Let $$Q(t):=\int_0^tf(s)^2\,\dd s.$$
\begin{theorem}\label{T:forms}
For an increasing $f$ with  $\E[\xi]<\infty$ the expected rank of the memoryless rule is
\begin{align}
J(f)&=1+\int_0^1e^{-F(t)}\Bigl[\tfrac12(1-t)f(t)^2+\tfrac12\int_0^t\bigl(f(t)-f(r)\bigr)^2\dd r\Bigr]\dd t\label{eq:J2}\\
&=1+\int_0^1e^{-F}\bigl[\tfrac12f^2-fF+\tfrac12Q\bigr]\dd t=\tfrac12\int_0^1e^{-F(t)}\bigl(f(t)^2+Q(t)\bigr)\dd t,\label{eq:J1}\\
J(f)&=1+\E[(1-\tau)\xi]+\int_0^1\E[(\xi-f(s))^+]\dd s,\qquad \E[(1-\tau)\xi]=\tfrac12\int_0^1(1-t)f^2e^{-F}\dd t .\label{eq:J3}
\end{align}
\end{theorem}
\begin{proof}
As in Proposition~\ref{P:beta}, $J=1+\E[(1-\tau)\xi]+\E[A_\xi]$, where $A_\xi$ is the mean number of rejected atoms below $\xi$. Given $\tau=t$, $\xi$ is uniform on $(0,f(t))$, which gives the first term of \eqref{eq:J2} after averaging over $\tau$. The rejected atoms before $\tau$ lie above the graph and, given the selected atom, form a Poisson process. Those below $\xi$ have the mean $\int_0^t(\xi-f(s))^+\dd s$, and for $\xi$ uniform on $(0,f(t))$ the average is $\frac1{f(t)}\cdot\frac12\int_0^t(f(t)-f(s))^2\dd s$; with the density $f(t)e^{-F(t)}$ of $\tau$ this is the second term. Expanding 
$\int_0^t(f(t)-f(s))^2\dd s=tf^2-2fF+Q$ gives the first expression in \eqref{eq:J1}. Integration by parts gives $\int_0^1fFe^{-F}\dd t=\int_0^1fe^{-F}\dd t=1$, which absorbs the leading $1$. For \eqref{eq:J3}, exchange the expectation and the integral over the arrival times $s$ of the rejected atoms; for $s\ge\tau$ the integrand vanishes since $\xi<f(\tau)\le f(s)$, so the restriction $s<\tau$ can be dropped.
\end{proof}

Condition $\E[\xi]<\infty$ is the only condition needed: $\int_0^1e^{-F}Q\,\dd t=\int_0^1f^2m\,\dd t\le\int_0^1f e^{-F}\dd t=1$, because $m(t)\le e^{-F(t)}/f(t)$ for an increasing $f$.

\subsection{The balance equation}

The variational problem $J(f)\to\inf$ does not appear to have a simple solution within 
the class of admissible threshold functions. 
Using the connection to the PPP
we derive a closed system of equations to characterise the optimum.

Let us raise the threshold slightly near the instant $t$. The rule then encounters atoms in a thin strip next to the vertex $(t,f(t))$: such an atom is selected, at the cost of stopping, or it is rejected and the search continues. At a stationary curve the two costs must be equal at every point of the graph. We write the costs for a candidate atom at
$(t, f(t))$ and compare with what the rule achieves by continuation and stopping 
later at atom  $(u,x)$. 
 The bookkeeping is done in Proposition~\ref{P:fv} below, and it gives the \emph{balance equation}:
\begin{equation}\label{eq:bal}
\int_t^1e^{-F(u)}\Bigl\{\int_0^{f(u)}\Bigl[G(f(t))-G(x)+(1-u)\bigl(f(t)-x\bigr)\Bigr]\dd x+2f(t)-f(u)\Bigr\}\dd u=0,\qquad t\in[0,1).
\end{equation}
which is the condition that the first variation of $J$ vanishes. We call $f$ \emph{stationary} if the derivative below vanishes for every admissible variation $h$.
\begin{proposition}\label{P:fv}
Let $f$ be continuously differentiable with $f'>0$, and $\E[\xi]<\infty$, and let $h$ be a continuously differentiable function with compact support in $[0,1)$. Then $f+\epsilon h$ is increasing for small $|\epsilon|$, and
\begin{equation}\label{eq:fv}
\frac{\dd}{\dd\epsilon}J(f+\epsilon h)\Big|_{\epsilon=0}=\int_0^1e^{-F(u)}\bigl[\mathrm{stop}(u)-\mathrm{cont}(u)\bigr]h(u)\,\dd u ,
\end{equation}
where $\mathrm{stop}(u)=1+f(u)-F(u)$ is the acceptance cost equal to the
expected rank of an atom at point $(u,f(u))$ of the graph, and $\mathrm{cont}(u)=\E\bigl[R_\tau+\ind\{\xi>f(u)\}\mid\tau>u\bigr]$ is the expected rank 
of the first subsequent atom acceptable by $\tau$.
Moreover,
\begin{equation}\label{eq:kern}
e^{-F(u)}\bigl[\mathrm{stop}(u)-\mathrm{cont}(u)\bigr]=f(u)\bigl(e^{-F(u)}+m(u)\bigr)-\frac12\int_u^1e^{-F}\bigl(f^2+Q\bigr)\dd t ,
\end{equation}
and the right side of \eqref{eq:kern} at $u=t$ equals the left side of \eqref{eq:bal}. Hence $f$ is stationary if and only if \eqref{eq:bal} holds for all $t\in[0,1)$, which is equivalent to
\begin{equation}\label{eq:bal2}
f(u)\bigl(e^{-F(u)}+m(u)\bigr)=e^{-F(u)}\bigl(1+F(u)\bigr)+\int_u^1e^{-F}\bigl[\tfrac12f^2-fF+\tfrac12Q\bigr]\dd t,\qquad u\in[0,1).
\end{equation}
\end{proposition}
\begin{proof}
On the support of $h$ the derivative $f'$ is bounded below by a positive number, so $f+\epsilon h$ is increasing for small $|\epsilon|$. Let $\bar h(t):=\int_0^th(r)\,\dd r$. For $f+\epsilon h$ the perturbed functions $F$ and $Q$ become $$F+\epsilon\bar h\qquad {\rm and~~~} Q+2\epsilon\int_0^tf(r)h(r)\,\dd r+\epsilon^2\int_0^th(r)^2\dd r,$$
respectively. 
We use the last expression of \eqref{eq:J1}. If the support of $h$ is in $[0,T]$, $T<1$, then for $t>T$ these changes are constants times $\epsilon$ and $\epsilon^2$, and $e^{-F}(f^2+Q)$ and $e^{-F}$ are integrable (see Proposition~\ref{P:stopped} and the remark after Theorem~\ref{T:forms}); so the derivative may be taken under the integral, and
\[
\frac{\dd}{\dd\epsilon}J(f+\epsilon h)\Big|_{\epsilon=0}=\int_0^1e^{-F(t)}\Bigl[-\tfrac12\bar h(t)\bigl(f^2+Q\bigr)(t)+f(t)h(t)+\int_0^tf(r)h(r)\,\dd r\Bigr]\dd t .
\]
Exchanging the order of integration in the first and the third terms, with $\int_u^1e^{-F(t)}\dd t=m(u)$, gives $\int_0^1h(u)\,k(u)\,\dd u$, where $k(u)$ is the right side of \eqref{eq:kern}.

Next we compute the two costs. An atom accepted at location $(u,f(u))$ has above it, on average, $(1-u)f(u)$ later atoms and $G(f(u))=uf(u)-F(u)$ rejected atoms (by Young's identity), so its expected rank is $1+f(u)-F(u)$. If the atom is rejected, the memoryless rule stops as without this  arrival at $(u,f(u))$, 
in which case the rejected atom adds $1$ to the rank when $\xi>f(u)$. By the computation in the proof of Theorem~\ref{T:forms}, restricted to $\tau>u$, and by 
$$\int_u^1fFe^{-F}\dd t=e^{-F(u)}(1+F(u))$$ 
(which uses integration by parts and $Fe^{-F}\to0$ at $t=1-$), we have
\[
\E[R_\tau;\tau>u]=e^{-F(u)}+\int_u^1e^{-F}\bigl[\tfrac12f^2-fF+\tfrac12Q\bigr]\dd t=\frac12\int_u^1e^{-F}\bigl(f^2+Q\bigr)\dd t-F(u)e^{-F(u)} .
\]
Given $\tau=t>u$ the score is uniform on $(0,f(t))$, so 
$$\P[\xi>f(u);\tau>u]=\int_u^1fe^{-F}\bigl(1-f(u)/f(t)\bigr)\dd t=e^{-F(u)}-f(u)m(u).$$ With $\P[\tau>u]=e^{-F(u)}$ this gives $e^{-F(u)}(\mathrm{stop}(u)-\mathrm{cont}(u))=k(u)$, which is \eqref{eq:kern}, and \eqref{eq:fv}. The same integration by parts turns $k(u)=0$ into \eqref{eq:bal2}.

For \eqref{eq:bal} write $e^{-F(t)}=\int_t^1fe^{-F}{\rm d}s$ and $m(t)=\int_t^1e^{-F(u)}\dd u$, so that
\[
k(t)=\int_t^1e^{-F(u)}\bigl[f(t)f(u)+f(t)-\frac12f(u)^2-\frac12Q(u)\bigr]\dd u .
\]
In \eqref{eq:bal} we again use $G(f(t))=tf(t)-F(t)$ and
\[
\int_0^{f(u)}G(x)\,\dd x=\frac12\int_0^u(f(u)-f(r))^2\dd r=\frac12\bigl(uf(u)^2-2f(u)F(u)+Q(u)\bigr) ,
\]
which is the lens count averaged over a uniform score as in the proof of Theorem~\ref{T:forms}. The integrand of \eqref{eq:bal} becomes the integrand of $k(t)$ plus $f(u)\bigl(H(u)-1\bigr)+f(t)$ with $H(u)=F(u)-F(t)-(u-t)f(t)$. Since $H(t)=0$, $H'=f-f(t)$ and $e^{-F}H\to0$ at $u=1-$, the integration by parts gives
\[
\int_t^1e^{-F(u)}\bigl[f(u)(H(u)-1)+f(t)\bigr]\dd u=-e^{-F(t)}+\int_t^1e^{-F}(f-f(t))\,\dd u+f(t)m(t)=0 .
\]
So the left side of \eqref{eq:bal} is $k(t)$. Finally $k$ is continuous on $[0,1)$, so $\int_0^1h(u)k(u)\,\dd u=0$ for all $h$ as above if and only if $k\equiv0$. 
\end{proof}

\begin{remark}
For the memoryless best-choice problem ${\mathbb P}[R_\tau=1]\to\sup$ the same first variation calculation gives the balance equation of the optimal memoryless rule \cite{GCML}; see also Remark~\ref{R:bestchoice}.
\end{remark}

\vskip0.3cm

Differentiating \eqref{eq:bal2} in $u$ (using $F'=f$, $Q'=f^2$, $m'=-e^{-F}$) removes the integral: the left side gives $f'(e^{-F}+m)-f(f+1)e^{-F}$, the right side gives $-\frac12e^{-F}(f^2+Q)$, and so
\begin{equation}\label{eq:ode}
f'(t)\bigl(e^{-F(t)}+m(t)\bigr)=e^{-F(t)}\Bigl[f(t)+\tfrac12f(t)^2-\tfrac12Q(t)\Bigr],\qquad F'=f,\ \ Q'=f^2,\ \ m'=-e^{-F}.
\end{equation}
This is a closed system of four equations with $F(0)=Q(0)=0$, $m(0)=\E[\tau]$, and the terminal conditions $m\to0$ and $(1-t)f(t)\to2$ as $t\to1$. Integrating \eqref{eq:ode} forward from a guessed value of $f(0)$ is unstable because of the singularity at $t=1$. So we minimise $J$ directly, as described below.

\paragraph{The pole at $t=1$.} The coefficient $2$ in the terminal condition is not a normalisation. It is forced by \eqref{eq:ode}. Let $f$ be an increasing solution with $F(1)=\infty$. Then $f(t)\to\infty$ as $t\to1$, since otherwise $F(1)<\infty$. Moreover
\[
\frac{F(t)}{f(t)}=\int_0^t\frac{f(u)}{f(t)}\,\dd u\to0,
\]
by dominated convergence, so $F=o(f)$. Three consequences follow.
\begin{itemize}[nosep]
\item[\rm(i)] Since $F$ is nondecreasing, $m(t)=\int_t^1e^{-F(u)}\dd u\le(1-t)e^{-F(t)}$.
\item[\rm(ii)] Since $f$ is increasing, $Q(t)=\int_0^tf^2\le f(t)F(t)=o(f(t)^2)$.
\item[\rm(iii)] Obviously $f=o(f^2)$.
\end{itemize}
Therefore the left side of \eqref{eq:ode} is $f'e^{-F}(1+o(1))$ and the right side is $\frac12f^2e^{-F}(1+o(1))$. Thus $f'=\frac12f^2(1+o(1))$, that is $(1/f)'\to-\frac12$. Since $1/f(t)\to0$ as $t\to1$, integration gives $1/f(t)=\frac12(1-t)(1+o(1))$, and so $(1-t)f(t)\to2$. The numerical solution shows the same (Table~\ref{T:thr}).

\paragraph{Where does the value $2$ come from?} It comes from the PPP version of Moser's problem \cite{GnedinUniform, Moser}: minimise the expected selected score $\E[\xi]$. Near the deadline the rank of a possible selection $(t,f(t))$ is close to its score. Indeed, $F=o(f)$ shows that the lens below the level $f(t)$ has area $tf(t)-F(t)\sim f(t)$. By the law of large numbers the number of past atoms in it is $f(t)(1+o(1))$, whatever the past. So at late times the minimisation of rank is the minimisation of score. The minimiser of $\E[\xi]$ is the hyperbola with $b=2$: for a beta strategy $\E[\xi]=b^2/(2(b-1))$, which is least at $b=2$, and $\E[\xi]\ge2$ for every rule.

The memoryless optimum is close to Moser's value: by \eqref{eq:w} $\E[\xi]=2.006142$, only $0.006142$ above the minimum. By \eqref{eq:ss}, $bJ=2\E[\xi]\ge4$, so $b\ge4/J=1.7192$, while the optimal curve has $b=1.72453$.

\begin{remark}
In the best-choice problem \cite{GCML} there is no pole: the optimal memoryless threshold has $F(1)<\infty$ and the logarithmic singularity $f(t)=-\log(1-t)+q+o(1)$.
\end{remark}

The same argument shows what a rule with memory can use: the fluctuations of order $\sqrt x$ of the number of past atoms below a large level $x$, which a memoryless rule does not see. They affect the threshold at a lower order, but they are responsible for the strict inequality $V<W$. For the overall optimal rule $\tau^*$ the analogous statement is open (Section~\ref{S9}, problem~\ref{pr:pole}).

\subsection{Numerical solution}

We minimise $J(f)$ over admissible threshold functions of the form $$(1-t)f(t)=c_0+\sum_{k=1}^{K}c_k(1-t)^{k/2},$$ 
thus obtaining  Ritz approximations. 
Every admissible function gives a stopping rule, so the minimum is an upper bound for $W$. The minima are $2.326600$ for $K=3$ and $2.326599$ for $K=5$, and the same quadrature reproduces $7/3$ for the beta strategy with $b=2$ to $10^{-7}$.

\begin{figure}[!htbp]\centering
\includegraphics[width=0.8\textwidth]{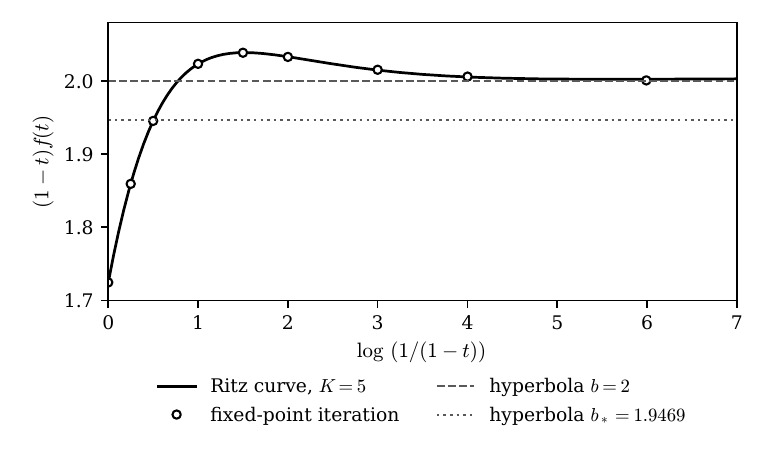}
\caption{The scaled optimal memoryless threshold $(1-t)f(t)$ against $\log(1/(1-t))$: the Ritz minimiser with $K=5$ (line) and the values of the fixed-point iteration of Table~\ref{T:thr} (circles), with the hyperbolas $b=2$ and $b^*=1.9469$.}\label{F:thr}
\end{figure}

 A second method is the fixed-point iteration of \eqref{eq:bal2} on a fine grid; with Richardson extrapolation it gives
\begin{equation}\label{eq:w}
W=2.326599,\qquad f(0)=1.72453,\quad\E[\tau]=0.349124,\quad\E[\xi]=2.006142
\end{equation}
for the optimal curve. The two curves differ near $t=0$ (the Ritz curve has $f(0)=1.7304$), the functional being flat in this direction: a change of $0.006$ in $f(0)$ changes $J$ by $10^{-6}$. The value agrees with the extrapolation $2.32659$ of Bruss and Ferguson \cite{BF}. The scaled threshold $(1-t)f(t)$ increases from $1.7245$ at $t=0$ to the maximum $2.0387$ at $t\approx0.78$ and then decreases to $2$, so near $t=1$ the optimal curve is close to the hyperbola with $b=2$ (Table~\ref{T:thr}); this is why this hyperbola is the reference rule in Section~\ref{S8}, see the comment on the pole above. Figure~\ref{F:thr} shows the scaled threshold against the logarithmic time.

\paragraph{A shifted hyperbola.} How much of the gain over the best beta strategy is obtained by changing only the initial threshold? Consider the two-parameter family $f(t)=b_w/(1-t)-c$ with $b_w>c$, for which $f(0)=b_w-c$ and
\[
F(t)=-b_w\log(1-t)-ct,\qquad Q(t)=\frac{b_w^2t}{1-t}+2b_wc\log(1-t)+c^2t ,
\]
so that \eqref{eq:J1} is a one-dimensional integral. The best beta strategy ($c=0$) has $b^*=1.9469$ and $J=2.3318$. Minimising over $(b_w,c)$ gives $J=2.32736$ at $b_w=2.1051$, $c=0.3165$, $f(0)=1.7886$, whereas the Ritz minimum is $2.32659$. Thus the single extra parameter, which lowers the initial threshold from $1.9469$ to $1.7886$, recovers $0.00445$ of the total gain $0.00522$ of the optimal memoryless rule over the best beta strategy, that is about $85\%$ of it. The same form of the curve is used for the sliding window in Section~\ref{S7}.
\begin{table}[h]\centering\small
\begin{tabular}{rrrr}\toprule
$t$ & $(1-t)f(t)$ & $f(t)$ & stop $=$ cont\\\midrule
0 & 1.724527 & 1.7245 & 2.72453\\
0.2212 & 1.859345 & 2.3874 & 2.93830\\
0.3935 & 1.945433 & 3.2075 & 3.28186\\
0.6321 & 2.023494 & 5.5004 & 4.57861\\
0.7769 & 2.038668 & 9.1367 & 7.19782\\
0.8647 & 2.032944 & 15.0215 & 12.06440\\
0.9502 & 2.015374 & 40.4799 & 35.49904\\
0.9817 & 2.006010 & 109.5244 & 102.53359\\
0.9975 & 2.000828 & 807.19 & 796.1955\\\bottomrule
\end{tabular}
\caption{The optimal memoryless threshold. The last column is the common value of the two costs; they differ by less than $5\cdot10^{-4}$.}\label{T:thr}
\end{table}

\begin{remark}[Another Ritz family]\label{R:Biel}
Minimising $J$ one parameter at a time over the admissible functions
\[
f(t)=\frac b{1-t}-c+a_1t+a_2t^2+a_3t^3
\]
gives $b=1.9991$, $c=0.2742801260$, $a_1=0.3752360920$, $a_2=0.2293292106$ and $a_3=0.0458034296$. For this curve $J=2.3265990861$, which agrees with \eqref{eq:w} in all six decimals, and
\[
f(0)=1.72482,\qquad\E[\tau]=0.349123,\qquad\E[\xi]=2.006142 .
\]
The scaled threshold $(1-t)f(t)$ increases from $1.7248$ to the maximum $2.0386$ at $t\approx0.78$ and ends at $b=1.9991$ at $t=1$. The optimal curve has the limit $2$ by the argument above. The identities of the next section hold for this curve only approximately: \eqref{eq:bal0} and \eqref{eq:ss} are off by about $4\cdot10^{-4}$ and $3\cdot10^{-4}$, because $f(0)$ differs by $3\cdot10^{-4}$ from the initial threshold of the optimal curve, and this is the direction in which $J$ is flat.
\end{remark}

\subsection{Identities at the optimum}
Each direction $h$ in \eqref{eq:fv} gives an identity at a stationary curve. We use the shift $f\to f+\epsilon$ ($h\equiv1$), the dilation $f\to\lambda f$ ($h=f$), the self-similar deformation $f_\epsilon(t)=(1-\epsilon)f(t+\epsilon(1-t))$ 
(which is the same rule applied to a PPP started at time $\epsilon$), and the balance \eqref{eq:bal2} at $u=0$. Let $R=R_\tau$ be the overall rank, and recall the notation 
$b=f(0)$.

\begin{theorem}\label{T:ident}
\begin{enumerate}[label=\textup{(\alph*)},nosep]
\item[\rm(a)] For every increasing $f$,
\begin{equation}\label{eq:Gam}
\frac{\dd}{\dd \epsilon}J(f_\epsilon)\Big|_{\epsilon=0}=bJ(f)-\tfrac12b^2\,(1+\E[\tau])-\E[\xi] .
\end{equation}
For a beta strategy $f_\epsilon=f$ and \eqref{eq:Gam} vanishes, giving

 $$J_b=\tfrac12 b (1+\E[\tau])+\E[\xi]/b=\frac{b(b+2)}{2(b+1)}+\frac b{2(b-1)}.$$
\item[\rm(b)] At a stationary $f$, with $J=J(f)$,
\begin{align}
b\,(1+\E[\tau])&=J&&\text{\rm (balance at }t=0),\label{eq:bal0}\\
\E[\tau R]&=1&&\text{\rm (shift)},\label{eq:tauR}\\
\E\bigl[F(\tau)(R-1)\bigr]&=2(J-1)&&\text{\rm (dilation)},\label{eq:dil}\\
\E[\xi]&=\tfrac12 b J&&\text{\rm (self-similarity)}.\label{eq:ss}
\end{align}
\item[\rm(c)] Consequently {\rm \cite{ASC}}
\begin{equation}\label{eq:Ester}
J^2=2\,\E[\xi]\,(1+\E[\tau]),\qquad b=\frac J{1+\E[\tau]}=\frac{2\E[\xi]}J .
\end{equation}
\end{enumerate}
\end{theorem}
\begin{proof}
We use the following facts for an increasing $f$ with $\E[\xi]<\infty$, so that $F(1)=\infty$: $\int_0^1e^{-F}f\,\dd t=1$, $\int_0^1e^{-F}f^2\,\dd t=2\E[\xi]$ and $\int_0^1e^{-F}\dd t=\E[\tau]$ (Proposition~\ref{P:stopped}); $\int_0^1e^{-F}Q\,\dd t=\int_0^1f^2m\,\dd t<\infty$ (the remark after Theorem~\ref{T:forms}); $\int_0^1fFe^{-F}\dd t=1$ and $\int_0^1fF^2e^{-F}\dd t=2$, by integration by parts, since $F^je^{-F}\to0$ as $t\to1$; and, with $a=\frac12f^2-fF+\frac12Q$, the function $a(t)/f(t)$ is $\E[R-1\mid\tau=t]$ by the proof of Theorem~\ref{T:forms}, so that $\E[\psi(\tau)(R-1)]=\int_0^1\psi\,e^{-F}a\,\dd t$ for measurable $\psi\ge0$, and $J-1=\int_0^1e^{-F}a\,\dd t$.

(a) The substitution $t=s+\epsilon(1-s)$ in \eqref{eq:J2} for $f_\epsilon$ gives $F_\epsilon(s)=F(t)-F(\epsilon)$, $(1-s)f_\epsilon(s)^2=(1-\epsilon)(1-t)f(t)^2$, $\int_0^s(f_\epsilon(s)-f_\epsilon(r))^2\dd r=(1-\epsilon)\int_\epsilon^t(f(t)-f(r))^2\dd r$ and $\dd s=\dd t/(1-\epsilon)$; hence
\[
J(f_\epsilon)=1+e^{F(\epsilon)}\int_\epsilon^1e^{-F(t)}a_\epsilon(t)\,\dd t,\qquad a_\epsilon(t)=\tfrac12(1-t)f(t)^2+\tfrac12\int_\epsilon^t(f(t)-f(r))^2\dd r .
\]
For $0\le\epsilon\le\epsilon_0<1$ we have $0\le a_\epsilon\le a_0$ and $|\partial_\epsilon a_\epsilon(t)|=\frac12(f(t)-f(\epsilon))^2\le\frac12f(t)^2$, and $e^{-F}(a_0+f^2)$ is integrable; so the derivative may be taken under the integral, and, since $a_0=a$, the derivative from the right at $\epsilon=0$ is
\[
b(J-1)-a_0(0)-\tfrac12\int_0^1e^{-F}(f-b)^2\dd t=b(J-1)-\tfrac12b^2-\tfrac12\bigl(2\E[\xi]-2b+b^2\E[\tau]\bigr),
\]
which is \eqref{eq:Gam}. For $f(t)=b/(1-t)$ the curves $f_\epsilon$ and $f$ coincide, so the derivative vanishes, and the moments of Lemma~\ref{L:stoppedatom} give the formula for $J_b$.

(b) Let $f$ be stationary in the sense of Proposition~\ref{P:fv}. Then $k\equiv0$ on $[0,1)$, where $k(u)=f(u)\bigl(e^{-F(u)}+m(u)\bigr)-I(u)$ is the right side of \eqref{eq:kern} and $I(u)=\frac12\int_u^1e^{-F}(f^2+Q)\,\dd t$; by \eqref{eq:J1}, $I(0)=J$.

\emph{Balance.} $k(0)=0$ is $b\,(1+m(0))=J$, and $m(0)=\E[\tau]$.

\emph{Shift.} The first variation in the direction $h\equiv1$ vanishes, and by Remark~\ref{R:shiftclass} it equals $1-\E[\tau R]$.

\emph{Dilation.} Since $k\equiv0$, $fI=f^2(e^{-F}+m)\ge0$, and $\int_0^1f^2(e^{-F}+m)\,\dd u=\int_0^1e^{-F}(f^2+Q)\,\dd t=2J$. By Tonelli's theorem $\int_0^1fI\,\dd u=\frac12\int_0^1Fe^{-F}(f^2+Q)\,\dd t$, which is therefore $2J$. Hence
\[
\E[F(\tau)(R-1)]=\int_0^1Fe^{-F}a\,\dd t=\tfrac12\int_0^1Fe^{-F}(f^2+Q)\,\dd t-\int_0^1fF^2e^{-F}\dd t=2J-2 .
\]

\emph{Self-similarity.} Since $k\equiv0$, also $k'\equiv0$, which is \eqref{eq:ode}. With \eqref{eq:ode},
\[
\frac{\dd}{\dd u}\bigl[f^2(e^{-F}+m)\bigr]=2ff'(e^{-F}+m)-f^2(f+1)e^{-F}=f^2e^{-F}-fQe^{-F}=\frac{\dd}{\dd u}\bigl[Qe^{-F}\bigr],
\]
so $f^2(e^{-F}+m)-Qe^{-F}$ is constant on $[0,1)$, equal to its value $b^2(1+\E[\tau])$ at $u=0$. Integrating over $[0,1)$, with $\int_0^1f^2m\,\dd u=\int_0^1Qe^{-F}\dd u$,
\[
b^2\bigl(1+\E[\tau]\bigr)=\int_0^1f^2e^{-F}\dd u+\int_0^1f^2m\,\dd u-\int_0^1Qe^{-F}\dd u=2\E[\xi] .
\]
With the balance, $\E[\xi]=\frac12b^2(1+\E[\tau])=\frac12bJ$.

(c) The balance gives $b=J/(1+\E[\tau])$ and the self-similarity gives $b=2\E[\xi]/J$; equating the two gives $J^2=2\E[\xi](1+\E[\tau])$.
\end{proof}
These identities provide  independent checks for the approximate  memoryless optima (Table~\ref{T:id}).
\begin{table}[h]\centering\small
\begin{tabular}{lll}\toprule
identity & left & right\\\midrule
\eqref{eq:bal0} $b(1+\E[\tau])$ vs $J$ & $2.3265999723$ & $2.3265999723$\\
\eqref{eq:tauR} $\E[\tau R]$ vs $1$ & $1.0000009$ & $1$\\
\eqref{eq:dil} $\E[F(\tau)(R-1)]$ vs $2(J-1)$ & $2.6531985$ & $2.6531999$\\
\eqref{eq:ss} $\E[\xi]$ vs $\frac12b J$ & $2.0061422$ & $2.0061420$\\
\eqref{eq:Ester} $J^2$ vs $2\E[\xi](1+\E[\tau])$ & $5.4130$ & $5.4130$\\\bottomrule
\end{tabular}
\caption{The identities at the computed optimum.}\label{T:id}
\end{table}
\begin{remark}
A hyperbola satisfies \eqref{eq:bal0} only for $b=\sqrt3$ ($J=2.3660$). The optimal curve is not a hyperbola: the self-similarity holds for a hyperbola for free, but \eqref{eq:tauR} fails.
\end{remark}

\subsection{The lower bound of Assaf and Samuel-Cahn}\label{S66}

The  bound $2.295$ of \cite{ASC} on the asymptotic value $W$ of memoryless rules   is rough. 
Despite this the underlying identity (\ref{eq:Ester}) for the optimal memoryless choice 
$(\tau,\xi)$ has rare elegance, so we give here a prompt derivation.

By  \eqref{eq:Ester} the minimisation of $J$ is traded for the minimisation of a simpler functional only involving  means of the score and the stopping time. With $F'=f$ put
\[
K(f)^2=2\,\E[\xi]\,(1+\E[\tau])=\Bigl(\int_0^1e^{-F}F'^2\dd t\Bigr)\Bigl(1+\int_0^1e^{-F}\dd t\Bigr).
\]
At a stationary curve $f^*$, $J(f^*)=K(f^*)$; elsewhere $K$ has no reason to be equal to $J$. Hence, 
$W=K(f^*)\ge\min_fK(f)$. 
\begin{proposition}\label{P:ASC}
The minimum of $K$ over increasing $f$ with $F(1)=\infty$ is attained at $f(t)=2\beta\coth(\beta(1-t))$, with $\sinh\beta=1$, and $\min K=2.295587$.
\end{proposition}
\begin{proof}
Write $K^2=\mathsf A\mathsf B$ with $\mathsf A=\int e^{-F}F'^2{\rm d}t$, $\mathsf B=1+\int e^{-F}{\rm d}t$. At a minimiser $\mathsf B\,\delta\mathsf A+\mathsf A\,\delta\mathsf B=0$, so $F$ is an extremal of $\int e^{-F}(F'^2+\lambda)\dd t$ with $\lambda=\mathsf A/\mathsf B$. The Euler--Lagrange equation is 
$$\frac{\dd}{\dd t}(2F'e^{-F})=-(F'^2+\lambda)e^{-F},$$ 
that is the Riccati equation $f'=\frac12f^2-\frac\lambda2$. The solutions with the pole $f\sim2/(1-t)$ at $t=1$ are $f=2\beta\coth(\beta(1-t))$, $\lambda=4\beta^2$, for which $e^{-F}=\sinh^2(\beta(1-t))/\sinh^2\beta$. Elementary integration gives, with $s=\sinh\beta$ and $X=\sinh2\beta/(4\beta)$, $\E[\tau]=\bigl(X-\frac12\bigr)/s^2$ and
 $\E[\xi]=2\beta^2\bigl(X+\frac12\bigr)/s^2$. The consistency condition $\lambda=2\E[\xi]/(1+\E[\tau])$ becomes $\frac12+X=s^2+X-\frac12$, that is $\sinh\beta=1$. Then $\E[\tau]=0.302278$, $\E[\xi]=2.023270$, $K^2=5.26972$ and $K=2.295587.$
\end{proof}
\begin{remark}
For the $K$-minimiser $J=2.3813$ and $b=2.4929$, against the memoryless optimal $W=2.3265$ and $1.7245$. 
\end{remark}

\section{Improving upon the memoryless rules}\label{S7}

The optimal rule is not memoryless: $V<W$ is shown in \cite{GJap}. The question is how large the difference is and what a good rule looks like. A memoryless rule ignores that the rejected atoms may contribute to the selected rank.
We improve on the memoryless rules in two ways: by remembering only the atoms in a sliding window (Sections~\ref{S71} and \ref{S72}), and by remembering everything but continuing with a fixed beta rule (Section~\ref{S73}). In both cases the continuation values of Section~\ref{S44} make the comparison explicit.

\subsection{The sliding window with one decision}\label{S71}
Recall the sliding window of Section~\ref{S42}: for a curve $f$ it is the rectangle south-west of the vertex $(t,f(t))$, here with $f(t)=\frac{b_w}{1-t}-c$, say. Suppose the observer knows the atoms inside the window, and nothing about the atoms outside it, except that the atoms above the window are a Poisson scatter of intensity $t$ per unit score. At a right hit the observer has the state with the window atoms $x_1<\dots<x_k$ and the new atom $(t,x)$. By Proposition~\ref{P:Kb} the two competing costs are explicitly computable: stopping costs
\begin{equation}\label{eq:stopwin}
1+\#\{i:x_i<x\}+t\,(x-f(t))^++(1-t)x,
\end{equation}
and committing to a beta strategy with some parameter $b'$ costs
\begin{equation}\label{eq:commitwin}
W_{b'}\bigl(t;\{x_i\}\cup\{x\},f(t)\bigr)=J_{b'}+\sum_i\P\bigl[\xi'>(1-t)x_i\bigr]+\P\bigl[\xi'>(1-t)x\bigr]+\frac t{1-t}\,\E[(\xi'-(1-t)f(t))^+] ,
\end{equation}
where $\xi'$ is the score selected by the beta strategy with parameter $b'$.

The \emph{one-shot rule} waits for the first right hit and then takes the cheaper of the two options; the expected rank of the best one-shot rule is $u_1$. The rule makes only one decision, uses only the first window, and its value is almost analytic; for a suitable curve it beats $W=2.3266$. A rule with two stages and the directing curve $f(t)=2.522/(1-t)-0.810$ is also easy to evaluate. In stage one it acts at the first hit as follows: at a right hit it takes the cheaper of stopping and committing, and at an upper hit at time $T$ it commits or opens stage two. Stage two follows the curve $f_2(t)=f(T)+2.522\bigl(\frac1{1-t}-\frac1{1-T}\bigr)$, $t\ge T$; at a right hit of stage two the rule takes the cheaper of stopping and committing, and at an upper hit it commits. Quadrature gives the expected rank $2.3196$ for this rule. In Table~\ref{T:windows} the one-shot rule is evaluated with a richer catalogue of beta strategies at the commitment.

\paragraph{The one-shot rule.} The rule is specified by the curve $f$ and by a finite catalogue $\mathcal B$ of continuation rules; $\mathcal B$ is a finite set of beta strategies $b'>1$, and it may also contain shifted beta strategies, with the threshold $b'/(1-s)-\delta$ in the rescaled remaining time $s$. It operates as follows.
\begin{enumerate}[label=(\roman*)]
\item Until the first right hit the observer selects nothing and records the scores of the upper hits; these are the scores $y_i=f(s_i)$ of the atoms which entered the window from above at the times $s_i$.
\item At the first right hit $(t,x)$ the observer computes the cost \eqref{eq:stopwin} of stopping and the costs \eqref{eq:commitwin} of committing to each $b'\in\mathcal B$, with the window atoms $\{y_i\}\cup\{x\}$.
\item If stopping is not more costly than the cheapest commitment, the observer stops at $(t,x)$; otherwise the observer commits to the cheapest $b'$ and from then on follows the beta strategy $b'$ in the rescaled remaining time.
\end{enumerate}
The cost of stopping increases in $x$ and the cost of the cheapest commitment decreases in $x$, so in step (iii) the atom is accepted exactly when $x$ lies below a threshold which depends on $t$ and on the scores $y_i$. The formulas \eqref{eq:stopwin}, \eqref{eq:commitwin} are the conditional expected ranks given the window: by the independence of the Poisson process on disjoint sets, given the exploration up to time $t$ the atoms above the window form a Poisson process of intensity $t$ per unit score, independent of the atoms inside it. The right hits and the upper hits are independent Poisson processes with intensities $f(t)$ and $t f'(t)$ (Section~\ref{S42}). Hence, with $F(t)=\int_0^tf(s)\,\dd s$,
\[
u_1(f,\mathcal B)=\int_0^1 e^{-F(t)}\int_0^{f(t)}\E\Bigl[\min\Bigl\{1+\#\{i:y_i<x\}+(1-t)x,\ \min_{b'\in\mathcal B}W_{b'}\bigl(t;\{y_i\}\cup\{x\},f(t)\bigr)\Bigr\}\Bigr]\,\dd x\,\dd t ,
\]
where the expectation is over the upper hits before $t$, a Poisson process on $(0,t)$ with intensity $s f'(s)$ and the scores $y_i=f(s_i)$. The time integral reaches $1$, since $F(t)\to\infty$ for the curves in use. In the variable $q=t/(1-t)$, for $f(t)=b_w/(1-t)-c$, the explored area is $tf(t)=b_wq-cq/(1+q)$, the upper hits have intensity $b_wq/(1+q)$ per unit of $q$, and the right hits, in the rescaled score $z=(1-t)x$, have intensity $\dd z\,\dd q/(1+q)$ on $0<z<b_w-c/(1+q)$; these are the coordinates in which the integrals are computed.

\paragraph{The certified rule.} Prellberg \cite{GPC} certifies the expected rank of an explicit rule of the same kind, and its value gives the upper bound
\[
V<2.313633 .
\]
His reference rule explores along $f(t)=b_w/(1-t)-c$ with the rational parameters $b_w=2.696179$, $c=1.024995$, and commits to one of $45$ fixed rational continuation rules: the beta strategies $b'=1.5,1.6,\dots,2.7$ and $32$ shifted beta strategies. The rule then departs from the reference rule on finitely many explicit rational boxes of the state: at the first right hit, with fewer than sixteen upper hits, it may reject the right hit and commit to a continuation rule whose threshold has a floor ($0$ or the score of the right hit), using only the time of the first upper hit, the number of upper hits, the score of the right hit and the number of upper hits below it; and at the sixteenth upper hit, before any right hit, it may commit to a continuation rule. Further local replacements of the stopping decision are of the same kind. Because the rule may commit at an upper hit, it is not in the class over which $u_1$ is defined.

The certificate encloses the expected rank of the reference rule and subtracts lower bounds on the gains of the departures, which occur on disjoint events. Each gain is an integral over the state of the window; the scores of the discarded upper hits are integrated out exactly by Poisson counting, the time of the first upper hit is eliminated in closed form, and the remaining integrals, in one or two variables, are enclosed on rational boxes by the midpoint and the two-point Gauss rules with bounds on the second derivatives. All enclosures are computed in exact integer interval arithmetic (denominator $2^{160}$); floating point is used only to choose the rule, which is then frozen. A box is kept only if the lower end of its gain is positive, so that no part of an integral is omitted. The final step gives $V\le 2.313632331256033$, with the policy files, the certificates and their replays in \cite{GPC}. The computation has one interval-arithmetic implementation. For an earlier rule of the same family ($V<2.3189$, $7\,777$ cells) the second author reproduced the enclosure with an independent implementation; every cell overlapped.

Next we allow the observer to slide on.

\subsection{More decisions in the window}\label{S72}
At a right hit the observer may also reject both options and \emph{slide on} to the next right hit. Let $\mathcal C_s$ be the class of rules which make this choice at each of the first $s$ right hits and are forced to stop or commit at the $s$th, and let $u_s$ be the minimal expected rank over $\mathcal C_s$. A rule in $\mathcal C_s$ is a rule in $\mathcal C_{s+1}$ which never slides on at the $s$th hit, and all of them are admissible stopping rules of the PPP problem. Hence
\[
u_1\ge u_2\ge\dots\ge V .
\]
The optimal stopping problem in the window state has no closed form. We evaluated it by regression of the continuation value on the cost of stopping, the best commitment cost and the time, and then applied the fitted rule, which is a legitimate rule of $\mathcal C_s$, to fresh simulated paths. The numbers in Table~\ref{T:windows} are therefore Monte Carlo estimates of the expected ranks of explicit rules; they are not certified, and the fitted rule varies with the training sample.
\begin{table}[h]\centering\small
\begin{tabular}{lll}\toprule
rule & curve $f(t)=b_w/(1-t)-c$, $(b_w,c)$ & expected rank\\\midrule
one-shot ($s=1$) & $(3.6,1.4)$ & $2.31636$\\
two hits ($s=2$) & $(3.6,1.4)$ & $2.31298\pm0.00033$\\
three hits ($s=3$) & $(3.6,1.4)$ & $2.31147\pm0.00040$\\
three hits, more training & $(3.6,1.4)$ & $2.31063\pm0.00006$\\
window, certified \cite{GPC} & (Prellberg) & $2.313633$\\\bottomrule
\end{tabular}
\caption{Sliding-window rules. Commitment is to a beta strategy from a catalogue; richer catalogues, or a linear or quadratic term in the curve, change the values by less than $5\cdot10^{-5}$. The fitted rule varies by about $0.001$ with the training sample.}\label{T:windows}
\end{table}
Two hits gain about $0.003$ and three hits about $0.005$ over the one-shot rule, and the improvement stops at about $2.311$. Why does termination by a beta strategy work well? The optimal memoryless threshold is close to the hyperbola with $b=2$ at late times (Table~\ref{T:thr}), and for this strategy the continuation values are explicit; a rule which commits at a late time loses little compared with the optimal continuation, so that the window phase can be short.

\subsection{One Bellman backup of the beta strategy}\label{S73}
Now suppose the observer remembers all the rejected atoms. We take $b=2$ and drop the index: $\chi$ is the beta strategy with $b=2$, $J=J_2=7/3$, and $\xi$ is its selected score, with survival function
\[
p(y):=\P[\xi>y]=\begin{cases}1-y/3,&y\le2,\\ 4/(3y^2),&y>2.\end{cases}
\]
Suppose that all atoms before  time $t$ are known, with scores $x_1,x_2,\dots$, and have been rejected, and that $\chi$ is applied afterwards. By \eqref{eq:Cb} the expected rank is the continuation value
\[
\Wc{t}=\frac73+\sum_{t_i\le t}p\bigl((1-t)x_i\bigr),
\]
so that $\Wc{t-}$ is the same sum over the atoms with $t_i<t$.
For an atom $(t,x)$ which arrives at time $t$ define its \emph{margin}
\begin{equation}\label{eq:margin}
d_t(x)=q_t(x)-\Wc{t-}-p\bigl((1-t)x\bigr),
\end{equation}
that is, the cost of accepting the atom minus the cost of rejecting it and continuing with $\chi$. The margin  depends on the atoms before $t$ and increases in $x$. The \emph{improved rule} $\pi$ stops at the first atom with a negative margin; this is one Bellman backup of $\chi$. At time $t$ the two rules disagree for the scores between the root of $d_t$ and the hyperbola $f(t)=2/(1-t)$, and we define the \emph{gain rate}
\[
\Xi_t=\int_0^{f(t)}d_t(x)^+\,\dd x+\int_{f(t)}^\infty d_t(x)^-\,\dd x,
\]
where $a_\pm$ are the positive and the negative part of $a$. 
As atoms arrive with the intensity $\dd t\,\dd x$, $\Xi_t\dd t$ is the expected size of the corrections of the decisions of $\chi$ in $\dd t$.

\begin{lemma}\label{L:cancel}
Let $h(y)=-y\,p'(y)$, that is $h(y)=y/3$ for $y\le2$ and $h(y)=\frac83y^{-2}$ for $y>2$, and $D_t=\sum_{t_i<t}h((1-t)x_i)$. Then
\begin{equation}\label{eq:cancel}
\int_0^{f(t)}d_t(x)\,\dd x=-\frac{2+D_t}{1-t},\qquad\text{hence}\qquad \frac{2+D_t}{1-t}-\int_0^\infty d_t(x)^-\,\dd x=-\Xi_t .
\end{equation}
\end{lemma}
\begin{proof}
Substitute $w=(1-t)x$ and write $z_i=(1-t)x_i$. Then 
$$(1-t)\int_0^{f(t)}d_t\,\dd x=\int_0^2\bigl[1+\#\{i:z_i<w\}+w-\tfrac73-\sum_ip(z_i)-p(w)\bigr]\dd w.$$
The terms free of the past atoms add up to $2+2-\frac{14}3-\int_0^2p(x)\,\dd x=-2$, because $\int_0^2p(x){\rm d}x=\frac43$. The term of the $i$-th atom is $(2-z_i)^+-2p(z_i)=-h(z_i)$ in both ranges of $z_i$; this is the first formula, which readily implies the second.
\end{proof}
The interpretation: $(2+D_t)/(1-t)$ is the mean rate at which $\Wc{t}$ grows when all atoms are rejected. The chance that a past atom is counted grows at the rate $h/(1-t)$, and the new atoms add $\int_0^\infty p((1-t)x)\dd x=\E[\xi]/(1-t)=2/(1-t)$. For $\chi$ itself the cost is constant in the mean, which is \eqref{eq:cancel}.

\begin{theorem}\label{T:backup}
For $T<1$ let $\pi^T$ follow $\pi$ up to time $T$ and then apply $\chi$ if $\pi$ has not stopped.
 Then
\begin{equation}\label{eq:backup}
\E[R_{\pi^T}]=\frac73-\E\Bigl[\int_0^{\pi\wedge T}\Xi_t\,\dd t\Bigr],\qquad\text{hence}\qquad V\le\frac73-\E\Bigl[\int_0^{\pi}\Xi_t\,\dd t\Bigr]<\frac73 .
\end{equation}
\end{theorem}
\begin{proof}
Let $\sigma$ be a stopping rule, $S=\sigma\wedge T$, and let $V_s$ be the conditional expected rank, given the atoms up to $s$, of the rule which follows $\sigma$ up to $s$ and then $\chi$: $V_s=q_\sigma(\xi_\sigma)$ if $\sigma\le s$, and $V_s=\Wc{s}$ otherwise. Then $V_0=7/3$ and $\E[R_{\sigma^T}]=\E[V_T]$. Between the arrivals each past atom changes $\Wc{t}$ at the rate $\frac{\dd}{\dd t}p((1-t)x_i)=h((1-t)x_i)/(1-t)$, and at an arrival $(t_i,x_i)$ the value jumps by $p((1-t_i)x_i)$. So on every path
\[
V_T-V_0=\int_0^S\frac{D_u}{1-u}\,\dd u+\sum_{t_i\le S}p\bigl((1-t_i)x_i\bigr)+\mathbf 1\{\sigma\le T\}\,d_\sigma(\xi_\sigma),
\]
since $q_\sigma(\xi_\sigma)=d_\sigma(\xi_\sigma)+\Wc{\sigma-}+p((1-\sigma)\xi_\sigma)$ by the definition of the margin. By the compensation formula for the Poisson process the mean of the sum is $\E\bigl[\int_0^S\frac{2}{1-u}\dd u\bigr]$, because $\int_0^\infty p((1-u)x)\dd x=2/(1-u)$. For $\sigma=\pi$ the only atom with a negative margin is the selected one, so $\mathbf 1\{\sigma\le T\}d_\sigma=-\sum_{t_i\le S}d_i^-$, and by compensation its mean is $-\E\bigl[\int_0^S\int_0^\infty d_u(x)^-\dd x\,\dd u\bigr]$. Adding the means and using \eqref{eq:cancel} gives the first formula in \eqref{eq:backup}; the means are finite for $T<1$. The second formula follows by letting $T\to1$ and using $V\le\E[R_{\pi^T}]$.

For the strict inequality: at $t=0$ there is no past, and $d_0(x)=x-\frac43-p(x)$; at point $x=2$ it equals $\frac13>0$. Hence $\Xi_0\ge\int_0^2d_0(x)^+\,\dd x>0$, and until the first atom arrives $\Xi_t$ is a continuous deterministic function, so the mean is positive.
\end{proof}
The identity \eqref{eq:backup} expresses the improvement as the mean of an integral of explicit functions of the history. By simulation, the full-memory rule $\pi$ has the expected rank $2.3071$ (standard error $0.0001$; the simulation follows $\pi$ until time $1-e^{-5}$ and uses the hyperbola afterwards). So one Bellman backup of the hyperbola recovers $0.026$ of the loss of $7/3$ and beats the best memoryless rule $W=2.32659$ by $0.020$. With its threshold lowered by $0.06$ the rule has the simulated loss $2.3065$. For comparison, one step of policy iteration from the best memoryless rule has the simulated loss $2.3070$ \cite{Mazzella}, and three steps from the beta rule $b=1.9469$ give $2.3068$ \cite{Meng}. These figures are simulated losses of rules, not certified bounds.

\section{Relaxations and lower bounds}\label{S8}

For an upper bound for $V$ any rule works, but for a lower bound we need a statement on all admissible strategies. We will pursue two approaches.

The first is to give the observer an easier task, so that its optimal value is below $V$ (Sections~\ref{S81} and~\ref{S82}). The second is to compare every rule with a reference rule whose continuation value is computable, and to bound the gain from deviating from the reference (Sections~\ref{S83}--\ref{S86}); this is where the memoryless optimum $W$ does not help, and the  basic beta strategy with $b=2$ does.
\subsection{Finite memory with exponential penalties}\label{S81}
Fix an integer $m\ge0$ and suppose the observer of the PPP keeps the $m$ lowest scores seen so far. An atom $(s,x)$ is \emph{discarded} at time $\delta(s,x)\ge s$, when it is not among the $m$ lowest at its arrival, or when it is pushed out of the tracked set by a later lower atom. Bruss and Ferguson \cite{BF} replace the initial  rank $I$ of the selected atom by $I\wedge(m+1)$: this lowers the loss pathwise, and the optimal value $\hat V^{(m)}$ of the truncated problem is a lower bound for $V$, increasing in $m$.

The truncation of \cite{BF} does not account for the possibility  that a discarded atom, though not tracked, may still be below the selected score. We bring it back by a penalty which bounds its contribution from below. 
A discarded atom $(s,x)$ is below the selected score $\xi$ whenever the selection is made after $\delta=\delta(s,x)$ and no later atom falls below $x$; given the history at $\delta$ the second event has probability $e^{-(1-\delta)x}$. The same effect is behind \eqref{jump-in}, which says that an extra past score $x$ increases the value by at least $e^{-x}$. We charge it once, at the time of discarding:
\begin{equation}\label{eq:Wm}
V^{(m)}=\inf_\tau\E\Bigl[I(\tau,\xi)\wedge(m+1)+(1-\tau)\xi+\sum_{(s,x):\ \delta(s,x)<\tau}e^{-(1-\delta(s,x))x}\Bigr],
\end{equation}
the infimum being over the stopping rules which are adapted to the tracked state. The selected atom and the atom which pushes another one out are not charged.

\begin{lemma}[penalty lemma]\label{L:pen}
$\hat V^{(m)}\le V^{(m)}\le V$ for every $m\ge0$.
\end{lemma}
\begin{proof}
The first inequality holds because the penalty is nonnegative. For the second take any rule $\tau$ of the untruncated
problem; it is enough to show that its loss is at least the bracket in \eqref{eq:Wm} evaluated at $\tau$, in the mean. The rank of the selected atom is $I+B$, where $B$ is the number of atoms after $\tau$ below $\xi$, with the conditional mean $(1-\tau)\xi$. Let $D$ be the number of the discarded atoms below $\xi$ at time $\tau$. If $D\ge1$ then, since a discarded atom is not among the $m$ lowest atoms before $\tau$, there are at least $m$ earlier atoms below it, hence below $\xi$, in addition to the $D$ discarded ones: $I\ge m+1+D$. Hence in all cases $I\ge I\wedge(m+1)+D$. It remains to show that $\E[D]\ge\E\bigl[\sum_{(s,x):\,\delta(s,x)<\tau}e^{-(1-\delta(s,x))x}\bigr]$. The event $\{\delta(s,x)<\tau\}$ belongs to the history at $\delta=\delta(s,x)$. On this event the selected atom arrives after $\delta$, so if no atom arrives after $\delta$ below $x$, then $\xi>x$ and the atom $(s,x)$ is counted in $D$. The conditional probability of the last event is $e^{-(1-\delta)x}$.
\end{proof}

\paragraph{Computation.} For the finite memory $m$ the problem \eqref{eq:Wm} is a stopping problem with the state ${\boldsymbol z}=\{z_1,\dots, z_m\}$, the multiset of the tracked scores in the increasing order (in the rescaled form: $z_i=(1-t)x_i$ at  time $t$); the value function $V^{(m)}({\boldsymbol z})$ satisfies a Bellman equation in $m$ variables. In the form which we use, an arrival of the rescaled score $w$ falls into one of $m+1$ intervals $(z_{j-1},z_j)$ ($z_0=0$), $j\le m$, in which it is a new $j$th lowest, and $(z_m,\infty)$, in which it is not tracked: it is then either selected, at the cost $m+1+w$, or discarded at the penalty $e^{-w}$, and for the $j$th interval the choice is between stopping at the cost $j+w$ and keeping the atom, with the penalty $e^{-z_m}$ for the pushed-out score $z_m$. With $V^{(m)}({\boldsymbol z})\to m+V^{(0)}$ as all $z_i\to0$, the value is $V^{(m)}=V^{(m)}(\{\infty,\dots,\infty\})$.

 For $m=0$ no atom is tracked and the problem is memoryless. In the rescaled variable $w=(1-t)x$ the arrivals form a Poisson process of the unit intensity on $(0,\infty)$ per unit of the logarithmic time $\log\frac1{1-t}$, and the optimal rule is a beta strategy with threshold $f=b_0/(1-t)$, that is, it stops at the first atom with $w\le b_0$. The value does not depend on the state, hence the Bellman equation reduces to
\[
\int_0^\infty\min\bigl\{1+w-V^{(0)},\ e^{-w}\bigr\}\dd w=0 .
\]
The minimum is the first term for $w\le b_0$ and the second for $w>b_0$, where $1+b_0-V^{(0)}=e^{-b_0}$, and the integral gives
\begin{equation}\label{eq:W0}
V^{(0)}=1+b_0-e^{-b_0}=\Upsilon(b_0)=\min_{b>0}\Upsilon(b)=1.8502421,\qquad \frac{b_0^2}2=(1+b_0)e^{-b_0},\quad b_0=1.1628394577 .
\end{equation}
Thus the relaxation with $m=0$ gives the bound \eqref{eq:asc} of Assaf and Samuel-Cahn \cite{ASC}, and the relaxation with $m\ge1$ is its extension by the memory of the $m$ lowest scores (Section~\ref{S6} has the analogous bound for the memoryless rules).

For $m=1$ the state is one tracked rescaled score $z>0$, which shrinks as $\dot z=-z$ in the logarithmic time. An arrival $w<z$ becomes the new tracked score: the rule stops at the cost $1+w$, or keeps the atom, pushes out the old one at the penalty $e^{-z}$ and continues from $w$. An arrival $w>z$ is not tracked: the rule stops at the cost $2+w$, or discards the atom at the penalty $e^{-w}$ and continues from $z$. The balance of the value along the flow leads to the integro-differential equation
\begin{equation}\label{eq:V1}
\begin{split}z\,\frac{\dd}{\dd z}V^{(1)}(z)={}&\int_0^z\min\bigl\{1+w-V^{(1)}(z),\ e^{-z}+V^{(1)}(w)-V^{(1)}(z)\bigr\}\dd w\\&+\int_z^\infty\min\bigl\{2+w-V^{(1)}(z),\ e^{-w}\bigr\}\dd w ,\end{split}
\end{equation}
with $V^{(1)}(0+)=1+V^{(0)}$, and $V^{(1)}=V^{(1)}(\infty)$. The second integral is explicit: if $c(z)\ge z$ is the root of $2+c-V^{(1)}(z)=e^{-c}$ (and $c(z)=z$ if $2+z-V^{(1)}(z)\ge e^{-z}$), then it equals $\int_z^{c(z)}(2+w-V^{(1)}(z))\dd w+e^{-c(z)}$. Equation \eqref{eq:V1} is a Volterra equation in one variable. Its numerical solution gives
\begin{equation}\label{eq:Wm12}
V^{(1)}=1.916008 ,
\end{equation}
and for $m=2$, where the corresponding equation has two variables, $V^{(2)}=1.96088$.
The corresponding lower bounds, evaluated by interval arithmetic in the discretisation of the equation and proved to lie below \eqref{eq:Wm12}, are
\[
V>1.915\quad(m=1),\qquad V>1.9602\quad(m=2).
\]

\begin{remark}[the values for small memory]
The values $V^{(m)}$ of the relaxation with memory $m$ (with the penalty) are $1.850242,\,1.916008,\,1.960882,\,1.995092,\,2.02242$ for $m=0,\dots,4$, and $V^{(m)}\le V$ by Lemma~\ref{L:pen}.
\end{remark}

\begin{remark}[no optimal rule in the truncated problem]
In the truncation of Bruss and Ferguson an optimal rule does not exist: the box in the future can be chosen arbitrarily small, so that the loss can be approached but not attained. In the penalised problem proceeding to $t=1$ is very costly, and this forces the rule to avoid later times.
\end{remark}

\begin{remark}[penalised and unpenalised values]
The unpenalised truncation of Bruss and Ferguson has the limits $\hat V^{(1)}=1.462488$, $\hat V^{(2)}=1.65434$, $\hat V^{(3)}=1.7677$ \cite{GC}, see Section~\ref{S22}. The penalised values are
\[
V^{(1)}=1.916008,\qquad V^{(2)}=1.960882,\qquad V^{(3)}=1.995092 ,
\]
so the penalty adds $0.45$, $0.31$ and $0.23$. For $m=0$ the penalised value $V^{(0)}=1.8502421$ is the bound of \cite{ASC}. The penalised relaxation with memory $m=1$ is already better than the unpenalised one with $m=3$.
\end{remark}

\begin{remark}[a refinement through the initial threshold]\label{R:biel}
Let $b=H_0$ be the initial threshold of the optimal rule: at time $0$ stopping at an atom of score $b$ and continuing are equally good. By \eqref{jump-in} the continuation value after this atom is at least $V+e^{-b}$, hence $V\le1+b-e^{-b}$, and $b\ge b_L$ whenever $L\le V$, where $b_L-e^{-b_L}=L-1$. The bound \eqref{eq:asc} of Assaf and Samuel-Cahn is $V\ge\Upsilon(b)$, and it is the first of the bounds \eqref{eq:extb}, which come from the identity \eqref{eq:ext}. We show
\begin{equation}\label{eq:biel}
V\ \ge\ 1+b-\tfrac12\,b^2e^{b}E_1(b),\qquad E_1(b)=\int_b^\infty \frac{e^{-u}}u\dd u .
\end{equation}
Consider the sliding window of the beta strategy with parameter $b$ (Section~\ref{S42}) and its first hit. By \eqref{eq:hit} the first hit is a right hit with probability $P_R$, and by the decomposition of Section~\ref{S45} the loss is $1+\frac b2$ if the optimal rule stops at the right hit, because then the atom has rank $1$ and the rescaled score uniform on $(0,b)$. We compare the optimal rule with this decomposition.
\begin{enumerate}[label=\textup{(\arabic*)},nosep]
\item Before the first hit every past atom has the rescaled score above $b$. An atom which arrives below the hyperbola has rank $1$ and the rescaled score $w\le b$, so stopping at it costs $1+w$ whatever the history. The history is known information, and additional past atoms can only add to the ranks, so the continuation value with the history is at least the continuation value after the same atom with the empty history. By self-similarity the latter is the value at time $0$ with atom $w$, where stopping is optimal for $w\le b$ by the single crossing of Section~\ref{S3}. Hence the optimal rule stops at a right hit, unless it has stopped before.
\item If the rule stops before the first hit, it stops at an atom above the hyperbola and its loss is at least $1+(1-s)x\ge1+b$. If the first hit is an upper hit and the rule has not stopped, the history contains an atom with the rescaled score $b$, and by the same monotonicity and self-similarity the continuation value is at least the value at time $0$ with the history $\{b\}$, which is $1+b$ by the balance at $b$.
\end{enumerate}
Therefore $V\ge(1+\frac b2)P_R+(1+b)(1-P_R)=1+b-\frac b2P_R$, which is \eqref{eq:biel}. The right side is increasing in $b$, so \eqref{eq:biel} is a bound only through a lower bound for $b=H_0$; in terms of $L\le V$ one gets (\ref{eq:biel}) with $b_L$ replacing $b$.
Numerically, $L=2$ gives $b_L=1.278$ and $V>1.867$, $L=2.041$ (Section~\ref{S82}) gives $V>1.886$, and $L=2.2202$ gives $V>1.969$, so the bound is far below the bound $V>2.2202$ of Section~\ref{S85} and is of interest as a self-contained derivation. As a function of $b$ the right side of \eqref{eq:biel} is smaller than $\Upsilon(b)$ for $b<1.257$ and larger for $b>1.257$; it exceeds $2$ for $b>1.507$. The consequences with the constraint $V\le1+b-e^{-b}$ give $b\ge1.093$.
\end{remark}

\subsection{Prellberg's cells}\label{S82}
The state space of dimension $m$ is avoided in the discretisation of Section~\ref{S23}, where the tracked scores are remembered only through the cells of $[0,1)$ in which they lie. Every simplification there lowers the loss, so the value of the discretised recursion for $n=200$, $M=14$ cells and $m=20$ is a lower bound for $v_{200}$, and hence $V>2.041$, as stated in Section~\ref{S23}. With the penalties of Section~\ref{S81} switched on, the same program gives, for $m=1,2,3,6,8,10,12$, the lower bounds $1.873,\,1.909,\,1.937,\,1.993,\,2.016,\,2.030,\,2.037$. The penalised version was not used beyond $m=12$: at $m=20$ it needs a much finer grid, and the value $2.041$ remains the best bound of this kind.

\subsection{Comparison with the beta strategy: the inequality $V\ge 7/3-\Delta(L)$}\label{S83}
\paragraph{The idea.} The basic beta strategy $\chi$ with $b=2$ is not optimal, but its continuation value after any history is explicitly computable (Section~\ref{S73}); for this reason
$\chi$ is an excellent reference rule, also connecting to the score minimisation problem.

 Let an arbitrary  stopping rule $\tau$ be given. We follow $\tau$ up to time $T<1$ which we vary and then continue with $\chi$. For $T=0$ this is $\chi$, with the loss $7/3$. As $T$ grows, the loss changes at a rate which depends only on the atoms arriving in $[T,T+\dd T)$ and on the history: if the rule stops at an atom, the loss changes by the margin of the atom \eqref{eq:margin}. By the cancellation identity \eqref{eq:cancel}, the decisions of $\chi$ are neutral on average, and any deviation from $\chi$ gains at most the amount $\Xi_t$ per unit time. Therefore, the loss of any rule $\tau$ is at least $7/3$ minus the mean of the integral of $\Xi_t$ up to the time at which the rule stops. This is a bound for $V$, and it is only as good as the estimate of this mean. A rule which has stopped cannot gain further, so the integral extends only to the stopping time. 
To say something about {\it all} rules we use a \emph{guard}: 
 the first atom at which stopping is certainly not worse than continuing, and the integral then extends to the arrival time of that atom.
Guarded is a sufficient condition for stopping: at a guarded atom stopping is no worse than any continuation, so an optimal rule may stop there if it has not stopped before. The converse fails, and typically the optimal rule stops earlier.

\paragraph{The set-up.} We use the notation of Section~\ref{S73}: $p(y)=\P[\xi>y]$ for the beta strategy with $b=2$,
the continuation value $\Wc{t}$, the margin $d_t(x)$ and the gain rate $\Xi_t\ge0$. In terms of the rescaled scores $z_i=(1-t)x_i$ of the rejected atoms, $\Xi_t=\Xi(\boldz_t)/(1-t)$, where $\boldz_t=\{z_i\}$ is the configuration at time $t$ and
\[
\Xi(\boldz)=\int_0^2d_\boldz(w)^+\,\dd w+\int_2^\infty d_\boldz(w)^-\,\dd w,\qquad d_\boldz(w)=1+N_\boldz(w)+w-\tfrac73-\sum_{z\in\boldz}p(z)-p(w),
\]
with $N_\boldz(w)$ the number of points of $\boldz$ below $w$.

\begin{proposition}[comparison with the hyperbola]\label{P:cmp}
For every stopping rule $\tau$ and every $T<1$,
\[
\E[R_{\tau^T}]\ \ge\ \frac73-\E\Bigl[\int_0^{\tau\wedge T}\Xi_t\,\dd t\Bigr],
\]
where $\tau^T$ follows $\tau$ up to $T$ and applies $\chi$ afterwards.
\end{proposition}
\begin{proof}
We repeat the proof of Theorem~\ref{T:backup} with an arbitrary $\tau$. As there, on every path
\[
V_T-V_0=\int_0^S\frac{D_u}{1-u}\,\dd u+\sum_{t_i\le S}p\bigl((1-t_i)x_i\bigr)+\mathbf 1\{\tau\le T\}\,d_\tau(\xi_\tau),\qquad S=\tau\wedge T,
\]
where the first two terms have the means $\E\bigl[\int_0^S\frac{D_u}{1-u}\dd u\bigr]$ and $\E\bigl[\int_0^S\frac2{1-u}\dd u\bigr]$. Write the margin of the selected atom as
\[
d_\tau=-\sum_{t_i\le S}d_i^-+\sum_{t_i\le S,\ \text{rejected}}d_i^-+d_\tau^+ ;
\]
the last two terms are nonnegative and are dropped here (on $\{\tau>T\}$ no atom is selected and the term $d_\tau^+$ is absent) (the middle one is used in Section~\ref{S86}). By the compensation formula the mean of $\sum_{t_i\le S}d_i^-$ is $\E\bigl[\int_0^S\int_0^\infty d_u(x)^-\dd x\,\dd u\bigr]$. Using \eqref{eq:cancel} again the three means add up to at least $-\E\bigl[\int_0^S\Xi_u\dd u\bigr]$. No property of the rule is used. The means are finite for $T<1$ by~\eqref{ap-E:xibound}.
\end{proof}

\paragraph{The guard.} The integral in Proposition~\ref{P:cmp} extends to $\tau$. Since $\tau<1$ is random, it is close to $1$ with positive probability, and the gain rate $\Xi_t$ is not controlled at late times. To bring the integral down we use a lower estimate of the loss of a rule which has not yet stopped. Let 
$$\Gamma_t:=\sum_{t_i\le t}e^{-(1-t)x_i},$$ 
where $e^{-(1-t)x_i}$ is the probability that no atom after $t$ has a score below $x_i$; and $\Gamma_{t-}$ is the same sum over the atoms before $t$.
\begin{lemma}\label{L:loss-cont}
For a stopping rule $\tau$, let $u<1$ and $A\in\mathcal F_u$ be some event on which $\tau>u$. Then $\E[R_\tau;A]\ge\E[V+\Gamma_u;A]$.
\end{lemma}
\begin{proof}
The selected atom arrives after $u$; by self-similarity its rank among the atoms after $u$ has the mean at least $V$, whatever the rule, since the atoms after $u$ form a copy of $\Pi$. A rejected  score $x_i$ is below the selected atom whenever the minimal score to be observed after $u$
exceeds $x_i$, an event of probability $e^{-(1-u)x_i}$. The details are in Appendix~\ref{ap-guard}.
\end{proof}
Let $L\ge0$. We say that an atom $(t,x)$ is \emph{$L$-guarded} if $x\le 2/(1-t)$ and
\begin{equation}\label{eq:guard}
q_t(x)<L+\Gamma_{t-}+e^{-(1-t)x},
\end{equation}
and let $\rho_L$ be the time of the first $L$-guarded atom ($\rho_L=1$ if none). Since $V>1$, the useful values are $0\le L\le V$ (a negative $L$ would only make the guard weaker). Atoms of rank $1$ with the rescaled score below $b_L$, where $b_L-e^{-b_L}=L-1$, are always guarded: for them $q_t(x)=1+(1-t)x$, and \eqref{eq:guard} holds already without $\Gamma_{t-}$. In the hyperbolic coordinates this is the statement that the optimal rule is happy to stop at a record below $b_L/(1-t)$. If $L\le V$, then by Lemma~\ref{L:loss-cont}, applied after rejecting the atom (whose own contribution is $e^{-(1-t)x}$), stopping at a guarded atom is better than any continuation. This implies:
\begin{proposition}\label{P:guard}
Let $L\le V$. For every stopping rule $\tau$ the rule $\tau\wedge\rho_L$ has $\E[R_{\tau\wedge\rho_L}]\le\E[R_\tau]$.
\end{proposition}
The proof is in Appendix~\ref{ap-guard}. Thus it is enough to consider rules which stop not later than $\rho_L$, and for them the integral of Proposition~\ref{P:cmp} ends at $\rho_L$.
\begin{theorem}[comparison with a guard]\label{T:Delta}
For $L\ge0$ let
\[
\Delta(L)=\E\Bigl[\int_0^{\rho_L}\Xi_t\,\dd t\Bigr]=\int_0^1\E\bigl[\Xi_t;\rho_L>t\bigr]\dd t .
\]
If $L\le V$, then $V\ge 7/3-\Delta(L)$. The function $\Delta$ is nonincreasing, and the value $\Delta(L)=\infty$ is allowed.
\end{theorem}
\begin{proof}
Let $\varepsilon>0$ and $\tau$ a rule with $\E[R_\tau]\le V+\varepsilon$. By Proposition~\ref{P:guard} we may assume that $\tau\le\rho_L$. By Proposition~\ref{P:cmp}, 
$$\E[R_{\tau^T}]\ge 7/3-\E\bigl[\int_0^{\tau\wedge T}\Xi_t\,\dd t\bigr]\ge7/3-\Delta(L)$$
 for every $T<1$. It remains to let $T\to1$: for every rule with $\E[R_\tau]<\infty$, $\E[R_{\tau^T}]\to\E[R_\tau]$. Indeed, put $p_T=\P[\tau>T]$, $\lambda_T=T/(1-T)$ and $\varepsilon_T=\E[R_\tau;\tau>T]$, which tends to $0$ by dominated convergence (a rule with $\E[R_\tau]<\infty$ selects an atom almost surely, since the rank of no selection is infinite). By Lemma~\ref{L:loss-cont}, $\E[\Gamma_T;\tau>T]\le\varepsilon_T$. The rescaled scores at $T$ are a Poisson process of intensity $\lambda_T$, so 
$$\E[e^{-\Gamma_T}]=\exp\left(-\lambda_T\int_0^1\frac{1-e^{-x}}x\dd x\right)\le e^{-3\lambda_T/4}$$ and 
$\P[\Gamma_T\le\lambda_T/2]\le e^{-\lambda_T/4}$; hence $p_T\le e^{-\lambda_T/4}+2\varepsilon_T/\lambda_T$ and $\lambda_Tp_T\to0$. Since $\Wc{T}-\frac73$ has the mean $2\lambda_T$ and the variance $\frac{28}{27}\lambda_T$, the Cauchy--Schwarz inequality gives
\[
\E[\Wc{T};\tau>T]\le\left(\frac73+2\lambda_T\right)p_T+\left(\frac{28}{27}\lambda_Tp_T\right)^{1/2}\to0 ,
\]
and $\E[R_{\tau^T}]=\E[R_\tau]-\varepsilon_T+\E[\Wc{T};\tau>T]$. A randomisation independent of the process does not change $V$, since a randomised rule is a mixture of rules. Finally, $\Delta$ is nonincreasing: for larger $L$ the inequality \eqref{eq:guard} holds for more atoms, so $\rho_L$ is smaller.
\end{proof}
\begin{remark}
The direction of the monotonicity is the useful one: a larger $L$ means an earlier guard and a smaller $\Delta$, hence a better bound, and the bound in turn can be used as a new $L$ for iteration.
\end{remark}
\begin{corollary}[iteration]\label{C:iter}
Let $0\le L_0\le V$ and $L_{n+1}=\max\{L_n,\,7/3-\bar\Delta_n\}$, where $\bar\Delta_n\ge\Delta(L_n)$. Then $L_n\le V$ for all $n$.
\end{corollary}
\begin{proof}
By induction on $n$. If $L_n\le V$, then $\Delta(L_n)\le\bar\Delta_n$, and Theorem~\ref{T:Delta} gives $7/3-\bar\Delta_n\le7/3-\Delta(L_n)\le V$; hence $L_{n+1}\le V$.
\end{proof}
In words: any lower bound $L$ for $V$ can be fed into the guard, and the better the bound the shorter $\rho_L$ and the smaller $\Delta$. The iteration is nondecreasing and bounded by $V$; in Section~\ref{S85} it settles at the solution of $L=7/3-\bar\Delta(L)$, with $\bar\Delta$ the sum of the five terms. The estimate of $\Delta$ is a major task, and we turn to it in Section~\ref{S84}. The simulation of the first part of $\Delta(2)$ gives about $0.060$: the target, to achieve
 the lower bound $2.27$, is to estimate $\Delta(L)$ by about $0.06$ from above.

\paragraph{The discrete-time version.} The argument does not use the Poisson process in an essential way, and it has a version for $n$ observations. 
Consider a memoryless reference rule, where  the hyperbola is replaced 
by the sequence of thresholds $a_k=c/(n-k+c), k\in[n],$ with $c=1.9469$ close to the best $b^*$. 
Let $X_1,\dots,X_n$ be i.i.d. ${\rm U}[0,1]$ and, for a rule $\sigma$, let $R_\sigma$ be 
the rank of $X_\sigma$ among all $n$ scores, so $v_n=\inf\E[R_\sigma]$.

Let $\theta$ be the memoryless rule which stops at the first $k$ with $X_k\le a_k$, $a_n=1$. After a history $X_1,\dots,X_k$ of rejected scores, the expected rank of the score selected by $\theta$ relative to $X_{k+1},\dots, X_n$    has the form (as in \eqref{eq:Cb})
\begin{equation}\label{eq:Ck}
C_k=A_k+\sum_{i\le k}G_k(X_i),\qquad G_k(x)=\P[X_{\theta}>x\mid\theta>k],
\end{equation}
where $A_k$ is the expected rank, among the observations $k+1,\dots,n$ alone, of the atom selected by $\theta$ (so $A_0=J=\E[R_\theta]$) and $G_k$ is a deterministic function. The loss of stopping at step $k$ at score $x$ is $q_k(x)=1+\#\{i<k:X_i<x\}+(n-k)x$, and the \emph{margin} is $d_k(x)=q_k(x)-A_k-\sum_{i<k}G_k(X_i)-G_k(x)$ (that is, $C_k$ with $X_k=x$). Averaging over step $k$ of the rule $\theta$ gives the recursion
\begin{equation}\label{eq:rec}
C_{k-1}=\E[C_k\mid\mathcal F_{k-1}]+\int_0^{a_k}d_k(x)\,\dd x ,
\end{equation}
since at step $k$ the rule stops with the loss $q_k(x)$ if $x\le a_k$ and otherwise continues with the loss $C_k$. Define the gain per step 
$$\Xi_k=\int_0^{a_k}d_k^+\dd x+\int_{a_k}^1d_k^-\dd x$$ and the guard in the same way as above, with $\Gamma_k=\sum_{i\le k}(1-X_i)^{n-k}$, $\Gamma_{k-}=\sum_{i<k}(1-X_i)^{n-k}$ (the exponent is $n-k$ in both, as $e^{-(1-t)x}$ is the probability that no later atom is below $x$), and $L\le v_{n-k}$ in place of $L\le V$. Writing $\theta^{(k)}$ for the rule which follows a rule $\sigma$ up to step $k$ and $\theta$ afterwards, \eqref{eq:rec} gives, as in the proof of Proposition~\ref{P:cmp},
\[
\E[R_{\sigma}]\ \ge\ J-\E\Bigl[\sum_{k<n}\Xi_k\mathbf 1\{\sigma\ge k\}\Bigr].
\]
\begin{theorem}[discrete version]\label{T:disc}
Let $L_1\le L_2\le\dots\le L_n$ be numbers with $L_j\le v_j$. At step $k$ call $X_k$ guarded if $X_k\le a_k$ and $q_k(X_k)<L_{n-k}+\Gamma_{k-}+(1-X_k)^{n-k}$, that is, $q_k(X_k)<L_{n-k}+\Gamma_k$; let $\rho$ be the first guarded step $k\le n-1$ ($\rho=n$ if none), and
\[
\Delta_n(L)=\E\Bigl[\sum_{k\le\min(\rho,\,n-1)}\Xi_k\Bigr] .
\]
Then $v_n\ge J-\Delta_n(L)$.
\end{theorem}
The proof is in Appendix~\ref{ap-disc}.
The sequence $L_j$ is needed because at step $k$ the remaining problem has $n-k$ observations and the guard compares stopping with the value $v_{n-k}$ of the remaining problem (the analogue of Lemma~\ref{L:loss-cont}); one may take $L_j=1$ for all $j$ to start and improve the numbers by induction on $n$, as in Corollary~\ref{C:iter}. We checked \eqref{eq:rec} and the recursion for $A_k$, $G_k$ numerically for $n=5$ with $c=1.9469$, by the exact enumeration of the rule and of the margins; the identity holds to $10^{-12}$. Every step corresponds to the continuous argument: $a_k$ to the hyperbola $2/(1-t)$, $\Gamma_k$ to $\Gamma_t$, \eqref{eq:rec} to the cancellation identity \eqref{eq:cancel}, and $\Xi_k$ to $\Xi_t\,\dd t$. The discrete version can give valid lower bounds for $v_n$ at moderate $n$ without the passage to the limit; it is not evaluated beyond the check.

\subsection{Estimating $\Delta(L)$: from the integral to five terms}\label{S84}
By Theorem~\ref{T:Delta} the lower bound for $V$ is only as good as our estimate of
\[
\Delta(L)=\int_0^1\E\bigl[\Xi_t;\rho_L>t\bigr]\dd t .
\]
The integrand is the mean of a function of the whole configuration of the rejected atoms, restricted to an event which says that none of these atoms has been guarded. 
A direct evaluation for the countable histories is hopeless, and the integrals of Poisson functionals do not factor. The work consists of replacing this by a finite sum of integrals in at most three real variables. Each step loosens the bound; the section explains where, and by how much. We first describe the geometry of the estimate, then its three principal tools, then the end of the time interval, where $\Xi_t$ is of order $1/(1-t)$ and the guard is needed for convergence.

\paragraph{The rescaled picture.} At time $t$ the past atoms have the rescaled scores $z_i=(1-t)x_i$. If nothing is known about the history, they form a Poisson process of intensity $\lambda_t=t/(1-t)$ on $(0,\infty)$. Indeed, the number of past atoms with $z_i<w$ is Poisson with mean $t\,w/(1-t)$. The margin $d_\boldz(w)$ is a constant plus a sum over the points $z_i$ of $\boldz$, with the summand $\mathbf 1\{z_i<w\}-p(z_i)$. The gain $\Xi(\boldz)$ is the integral of the positive part of the margin over $w<2$ plus the integral of its negative part over $w>2$.

Early in the time interval there are few atoms, and $\Xi(\boldz)$ depends on a few variables. Late in the time interval $\lambda_t$ is large. By the law of large numbers the margin is then close to its mean $(\lambda_t+1)(w-2)+\tfrac23-p(w)$. This mean is $\frac13$ at $w=2$, and it vanishes at $w=2-1/(3\lambda_t+4)$. The fluctuations of the margin are of order $\lambda_t^{1/2}$, so the margin changes sign in a window of width of order $\lambda_t^{-1/2}$. Therefore $\Xi(\boldz_t)$ is of order one: the width $\lambda_t^{-1/2}$ times the height $\lambda_t^{1/2}$.

\begin{figure}[!htbp]\centering
\includegraphics[width=0.8\textwidth]{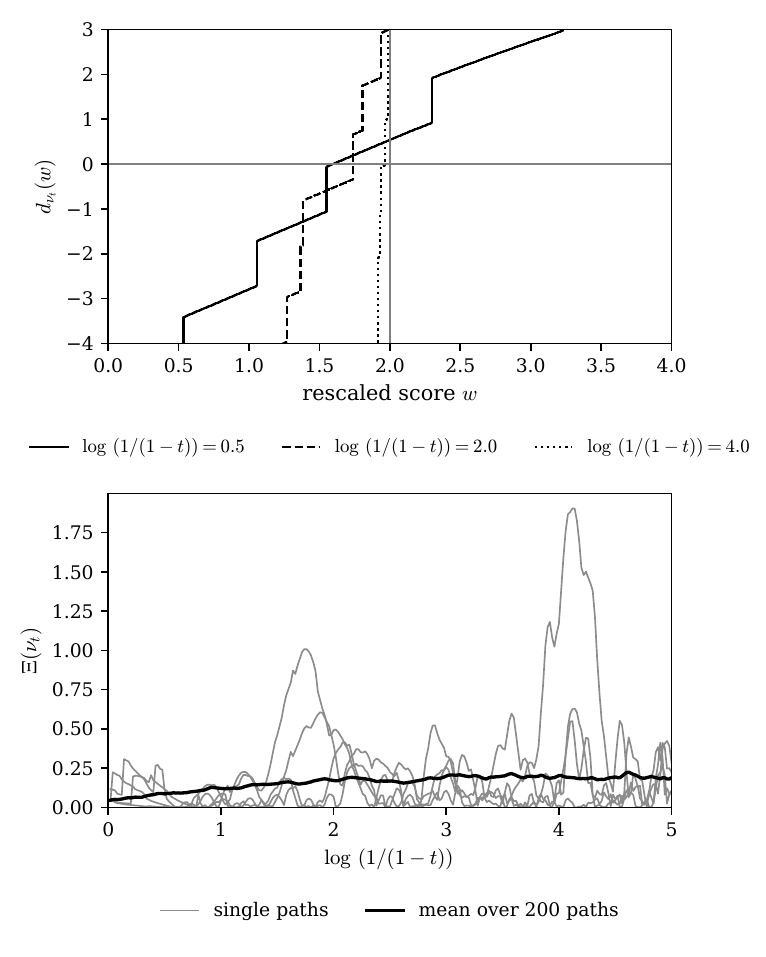}
\caption{Top: the margin $d_{\boldz_t}(w)$ as a function of the rescaled score at three times on one simulated path; it jumps by one at each rescaled score $z_i$ and becomes steep as $\lambda_t$ grows, with the root near $w=2$. Bottom: $\Xi(\boldz_t)$ on four paths and its mean over 200 paths, without the guard; the mean stays near $0.2$ for $\log(1/(1-t))$ up to $5$.}\label{F:margin}
\end{figure}

Since $\Xi_t=\Xi(\boldz_t)/(1-t)$, the gain rate is of order $1/(1-t)$. The bound for $\E[\Xi(\boldz_t)]$ obtained from the moments grows at most like $\log\frac1{1-t}$. So the integral over $t$ diverges, unless the event $\{\rho_L>t\}$ cuts it off by a power of $1-t$. This does happen, and it is why the integrals converge. For a hyperbolic level $\ell/(1-t)$, the probability that no atom arrives below it between $t_1$ and $t$ is $((1-t)/(1-t_1))^{\ell}$. Figure~\ref{F:margin} shows the margin at three times on one simulated path, and $\Xi(\boldz_t)$ along a few paths.

\paragraph{Where does $\rho_L>t$ come from?} The event $\{\rho_L>t\}$ says that none of the $\chi$-acceptable atoms which arrived on $[0,t]$ was guarded. These are the atoms below the hyperbola $2/(1-s)$ at arrival. An atom is not guarded if its loss of stopping is not small compared with the lower bound $L$ for the value. For an atom with rescaled score $\zeta=(1-s)x\le2$ at arrival, \eqref{eq:guard} fails if and only if
\begin{equation}\label{eq:U}
U_\boldz(\zeta):=\sum_{z\in\boldz}h_\zeta(z)\ \ge\ r_L(\zeta),\qquad h_\zeta(z)=\mathbf 1\{z<\zeta\}-e^{-z},\quad r_L(\zeta)=L-1-\zeta+e^{-\zeta},
\end{equation}
where $\boldz$ is the configuration of the atoms before it, in the rescaled scores at time $s$ (the substitution $q_s(x)=1+N+\zeta$, $\Gamma_{s-}=\sum e^{-z}$). Thus an atom is \emph{not} guarded only if there are many atoms below it: $\sum\mathbf 1\{z<\zeta\}$ must exceed $r_L(\zeta)+\sum e^{-z}$. For an atom with a small score this is very unlikely. For atoms with $\zeta$ near $2$ it is a matter of ordinary fluctuations. This is how the guard cuts down the weight of late times. By time $t$ atoms with small scores have arrived below the hyperbola, and none of them was guarded.

\paragraph{Three cases.} The idea behind the estimate is to \emph{keep one atom} out of the history and to treat the others by a coarse bound. Choose two levels $\ell_1\le\ell_2\le2$ for the rescaled scores; in natural coordinates $(t,x)$ they are the hyperbolas $x_1(t)=\ell_1/(1-t)$ and $x_2(t)=\ell_2/(1-t)$, and the atoms are classified by their position relative to these two hyperbolas. Call an atom \emph{low} if its rescaled score at arrival is below $\ell_1$, \emph{middle} if between $\ell_1$ and $\ell_2$. At every time $t$ exactly one of the following holds:
\begin{itemize}[nosep]
\item[\rm(a)] no atom has arrived below the upper level $\ell_2$;
\item[\rm(b)] no low atom has arrived, and the last atom below the upper level is a middle atom;
\item[\rm(c)] a low atom has arrived (the last low atom is then the \emph{kept} atom).
\end{itemize}
In case (a) the atoms below the hyperbola are all in the thin band between $\ell_2/(1-s)$ and $2/(1-s)$, or there are none; we do not use the guard at all, and the probability of the case is $e^{-A}$, with $A=\int_0^t\ell_2(s)/(1-s)\,\dd s$ the area below the level. For a constant level $\ell_2$ the integral is elementary: $A=\ell_2\log\frac1{1-t}$ and $e^{-A}=(1-t)^{\ell_2}$. In the cases (b) and (c) there is a specific atom below the upper level (the middle atom of (b) or the last low atom of (c)); on $\{\rho_L>t\}$ it was not guarded, and this is what we use. All other atoms below the hyperbola are \emph{discarded}: on their account we ask nothing. This loosens the bound by about $0.019$ in the simulation at $L=2$, and it reduces the dimension: with one kept atom the event is an inequality for a Poisson sum, and the other conditions have the form \emph{no atom in a given region}, which has an explicit probability and leaves a Poisson process in the complement.

Formally, with $\mathbf a_0(t)$, $\mathbf a_k^{\rm mid}(t)$, $\mathbf a_k^{\rm low}(t)$ the indicators of the three cases, where $k$ runs over the atoms which arrived before $t$ and $\mathbf a_k^{\rm mid}(t)$, $\mathbf a_k^{\rm low}(t)$ say that atom $k$ is the kept atom at time $t$ (so at most one term of the sum is nonzero), and $\mathbf 1_{E_k}$ the indicator that $k$ was not guarded, one has almost surely for every $t$ that exactly one indicator is one, and
\begin{equation}\label{eq:threecases}
\mathbf 1\{\rho_L>t\}\le\mathbf a_0(t)+\sum_{k:\,t_k<t}\bigl(\mathbf a_k^{\rm mid}(t)+\mathbf a_k^{\rm low}(t)\bigr)\mathbf 1_{E_k}.
\end{equation}
Multiply by $\Xi_t$ and integrate. We shall write the three kinds of terms in turn.

\paragraph{The term without a kept atom.} In case (a) no atom is below the upper level. The atoms before $t$ are then a Poisson process with the intensity cut at the level, namely (in the rescaled scores at time $t$) $\varrho(y)\,\dd y$ with $$\varrho(y)=\frac1{1-t}\int_0^t\mathbf 1\{y(1-s)\ge\ell_2(s)(1-t)\}\dd s.$$ 
That is, an atom which arrives at  time $s$ has at time $t$ the rescaled score $y$ if its score at arrival is $y(1-s)/(1-t)$, and this is above the level iff $y(1-s)\ge\ell_2(s)(1-t)$. The probability of the case is the probability that the atoms in the removed region are absent, $e^{-A_{\ell_2}(0,t)}$, and, given this, the remaining atoms are Poisson with the intensity $\varrho$. So
\[
\E\bigl[\mathbf a_0(t)\Xi_t\bigr]=\frac{e^{-A_{\ell_2}(0,t)}}{1-t}\ \overline{\Xi}\bigl[\varrho\bigr],\qquad \overline{\Xi}[\mu]:=\E[\Xi(\beta^\mu)],
\]
with $\beta^\mu$ the Poisson process of the density $\mu$. The integral over $t\le t_1$ is the first term, $R^*_1$. No inequality was used in it, and it does not contain $L$: this is why it is the same in all columns of the table below, and why it is over half of the sum at the last step.

\paragraph{The term with one kept atom.} Suppose the kept atom arrived at time $u$ with the rescaled score $\zeta$ (a point of the strip $\zeta<\ell_2(u)$). Given that it is the kept atom, the others are in the complement of an explicit region: before $u$ no atom is below $\ell_1$ (middle case) or no restriction (low case), and between $u$ and $t$ no atom is below level $\ell_2$ (middle) or $\ell_1$ (low). The probability of the region is $e^{-A_{\ell_1}(0,u)-A_{\ell_2}(u,t)}$ in the middle case and $e^{-A_{\ell_1}(u,t)}$ in the low case. In addition we need the event $E_k$ that the kept atom was not guarded. By \eqref{eq:U}, this is the event that a sum over the atoms \emph{before} $u$ is at least a number. We estimate its probability by the exponential Chebyshev inequality:
\begin{equation}\label{eq:cheb}
\mathbf 1\{U\ge r\}\le e^{\theta(U-r)},\qquad\theta\ge0 .
\end{equation}
Why is this good? Because for a Poisson process the exponential of a sum is again a Poisson functional with a closed form,
\[
\E[e^{\theta U_\boldz(\zeta)}]=\exp\Bigl(\int_0^\infty\bigl(e^{\theta h_\zeta(y)}-1\bigr)\varrho^{\ell}_{0,u;\,u}(y)\,\dd y\Bigr),
\]
and, more importantly, the tilted measure $e^{\theta U}\dd P/\E[e^{\theta U}]$ is again the law of a Poisson process, with the intensity multiplied by $e^{\theta h_\zeta(y)}$. The factor $e^{\theta h_\zeta}$ exceeds one below the kept atom ($h_\zeta=1-e^{-y}>0$ there) and is less than one above it ($h_\zeta=-e^{-y}<0$). So under the new law the atoms which arrived below the kept atom are more numerous, and those above it less: precisely the configurations in which the kept atom was \emph{not} guarded are given more weight. We compute $\Xi$ under this new Poisson law.

Assembling, and writing $z=\zeta(1-t)/(1-u)$ for the rescaled score of the kept atom at the later time $t$ and $\mu(y)$ for the tilted density of the other atoms at $t$, one gets
\begin{equation}\label{eq:keptterm}
\E\Bigl[\sum_k\mathbf a_k(t)\mathbf 1_{E_k}\Xi_t\Bigr]\le\frac1{1-t}\int_0^t\!\!\int_0^{\ell_2(u)}W(u,\zeta;t)\ \overline{\Xi}_{+z}[\mu]\,\frac{\dd \zeta\,\dd u}{1-u},
\end{equation}
where the sum over the atoms $k$ became the integral over the position $(u,\zeta)$ of the kept atom (Mecke's formula), the weight and $\mu$ are those of the low case for $\zeta<\ell_1$ and of the middle case otherwise, and $W(u,\zeta;t)=\exp(-\text{areas}-\theta r_L(\zeta)+c_\theta(u,\zeta))$ collects (i) the probability that the excluded regions are empty, (ii) the exponential Chebyshev factor $e^{-\theta r}\E[e^{\theta U}]$, and $\overline{\Xi}_{+z}[\mu]$ is the mean of $\Xi$ for a Poisson configuration with the density $\mu$ \emph{plus one point at $z$}, the kept atom. The number $L$ enters the whole of the estimate only through $r_L(\zeta)$, which is why the bounds in the columns of the table vary with $L$ only in the kept-atom term. The exponent $\theta$ may be chosen separately for each $(u,\zeta)$ and each later time $t$, because the inequality \eqref{eq:cheb} is applied for each $t$ separately; every choice is a valid estimate, and for the numerical evaluation it is chosen to minimise the integrand.

\paragraph{The mean of the gain under a Poisson law.} Both terms need $\overline{\Xi}[\mu]$ for a Poisson process with given density. Here we use the structure of the margin. For a fixed rescaled score $w$ the margin is a constant plus a sum over the points of the process,
\[
Z_w=d_\beta(w)=c(w)+\sum_{z\in\beta}f_w(z),\qquad c(w)=w-\tfrac43-p(w),\quad f_w(y)=\mathbf 1\{y<w\}-p(y),
\]
(this is $d_\beta(w)=1+N_\beta(w)+w-\tfrac73-\sum p(y)-p(w)$ with the constant $1-\tfrac73=-\tfrac43$). For Poisson process the characteristic function of the sum is 
\[
\phi_w(s)=\E[e^{\mathrm isZ_w}]=\exp\Bigl(\mathrm isc(w)+\int_0^\infty\bigl(e^{\mathrm isf_w(y)}-1\bigr)\mu(y)\,\dd y\Bigr),
\]
and the mean of the positive part of a random variable is an integral of its characteristic function:
\begin{equation}\label{eq:pospart}
\E[Z^{\pm}]=\pm\frac12\E[Z]+\frac1\pi\int_0^\infty\frac{1-\operatorname{Re}\phi(s)}{s^2}\,\dd s .
\end{equation}
(To see this, write $|Z|=\frac2\pi\int_0^\infty(1-\cos sZ)s^{-2}\dd s$ and use $Z^\pm=\frac12(|Z|\pm Z)$.) Then
\[
\overline{\Xi}[\mu]=\int_0^2\E[Z_w^+]\dd w+\int_2^\infty\E[Z_w^-]\dd w
\]
is a two-dimensional integral of an elementary function, and for one kept atom the constant $c(w)$ is changed by $f_w(z)$. This is why every term of the five is an integral over at most \emph{three} real variables (the time, the score of the kept atom, and the later time), with a two-dimensional integral and the integral of the characteristic function inside; one more kept atom would make the integrals five-dimensional.

\paragraph{The late times.} As $t\to1$ the intensity $\lambda_t$ grows, and the cruder estimates have to be replaced. By \eqref{eq:pospart} and the bound $\E[Z^\pm]\le\frac12(\pm m+\sqrt{m^2+\varsigma^2})$ with $m$ and $\varsigma^2$ the mean and variance of $Z_w$, the mean of $\Xi$ is at most a constant times $\log\frac1{1-t}$, which is not integrable against the weights $1/(1-t)$ alone. We use the fact that the margin at the rescaled score $w$ has the mean of order $\lambda_t(w-2)$ and fluctuations of order $\sqrt{\lambda_t}$, so that only the scores $w$ within about $\lambda_t^{-1/2}$ of $2$ matter; for the scores farther from $2$ an exponential estimate of the Chebyshev type (the same two steps as above) is used, and then the bound for $\E[\Xi(\boldz_t)]$ stays bounded as $t\to1$ instead of growing like $\log\frac1{1-t}$. For level $\ell_*/(1-t)$ with constant $\ell_*\le4/5$ the weights decay like $((1-t)/(1-t_1))^{\ell_*}$, and the integral over $t>t_1$ is finite; it gives the terms $R_2$ and $K_2^*$. The parameters of the late-time estimate (four numbers) are chosen by a numerical search.

The last term, $D_3$, deals with a kept atom which arrives after time $t_0$. Such an atom is, by the choice of the level, a low atom with $\zeta<\ell_*\le4/5$, and for it $\int_0^\infty h_\zeta(y)\,\dd y=\zeta-1<0$ so that the sum $U_\boldz(\zeta)$ in \eqref{eq:U} has a mean at most $-\lambda_{t_0}/5$: such an atom is guarded except with a probability which is exponentially small in $\lambda_{t_0}$. This is the reason for the condition on $\ell_*$, and for the tiny size of $D_3$ (below $10^{-17}$ in our evaluation).

\paragraph{Where the five terms come from.} The bound has five terms because the estimate cuts the time and the event $\{\rho_L>t\}$ in two ways, and each piece is treated by the method that suits it. The two cuts are as follows.
\begin{itemize}[nosep]
\item[\rm(i)] \emph{By the history.} Either no atom has arrived below the upper level (case (a): the terms called $R$), or one atom below the level is kept, and the guard is applied to it (cases (b), (c): the terms called $K$). The terms $R$ need no inequality: the history is a Poisson process with a truncated intensity and the mean of $\Xi_t$ is computed exactly. In the terms $K$ the guard is used, through the event that the kept atom was not guarded, and this is where $L$ enters and where most of the estimate is lost.
\item[\rm(ii)] \emph{By the time.} The early part $t\le t_1$ (the index $1$) and the late part $t>t_1$ (the index $2$), where $\lambda_t=t/(1-t)$ is so large that the exact computation is replaced by the estimates which use the Law of Large Numbers for the margin, as described above. The remaining piece $D_3$ is the kept atom which arrives in the last stretch $t>t_0$: it must be a low atom, and such an atom is almost surely guarded, so the term is negligible.
\end{itemize}
In this way $R_1^*$ is the exact contribution of the quiet beginning, when nothing has been seen below the level and the guard cannot cut anything; $K_1^*$ is the contribution of the first atoms below the level, estimated by the exponential Chebyshev inequality; $R_2$ and $K_2^*$ are the same two contributions at the late times, and $D_3$ is the last remainder. The numbers in Table~\ref{Tab:five} show that $R_1^*$ is a constant of $0.064$ which does not depend on $L$, that $K_1^*$ decreases from $0.17$ to $0.047$ when $L$ grows from $1.4$ to $2.2$, and that the three terms of the late times together are about $0.002$. Each of the five numbers bounds the integral of $\Xi_t$ over one piece of a partition of an event which contains $\{\rho_L>t\}$, so their sum bounds $\Delta(L)$; the precise statement is the next theorem, and the proofs in the appendices consist of working out these pieces.

\begin{theorem}[the five terms]\label{T:five}
Let $1-e^{-5}\le t_0$ and $1-t_1\le\frac12(1-t_0)$, and let the two levels be equal to $\ell_*/(1-t)$ from $t_0$ on, with a constant $0<\ell_*\le4/5$. Then for every real $L$, every choice of the exponents $\theta$, and of four further parameters in the late-time terms,
\[
\Delta(L)\le R_1^*+R_2+K_1^*+K_2^*+D_3,
\]
where $$R_1^*=\int_0^{t_1}\E[\Xi_t;\text{\rm case (a)}]\dd t,$$
 $K_1^*$ is the estimate \eqref{eq:keptterm} integrated over $t\le t_1$ for the kept atoms before $t_0$, $R_2$ and $K_2^*$ are the estimates of the same two parts for $t>t_1$, and $D_3$ that for the kept atom after $t_0$. The number $L$ enters only through $r_L$ in the weight $W(u,\zeta;t)$ of \eqref{eq:keptterm}, and through a factor $e^{7/5-L}$ in $D_3$. Hence if $L\le V$, then $V\ge7/3-(R_1^*+R_2+K_1^*+K_2^*+D_3)$.
\end{theorem}

The proof, with the precise form of the five terms, is in Appendices~\ref{ap-five} and~\ref{ap-late}.

\subsection{Numerical values}\label{S85}
The evaluation used $t_0=1-e^{-7}$ and $t_1=1-e^{-7.7}$, the levels $0.8/(1-t)$ and $1.25/(1-t)$ before $t_0$, and $0.8/(1-t)$ after it. The start $L=1.4$ is admissible, since the rank of the selected atom is at least $2$ unless the lowest atom is selected, which no rule does with probability above $0.580164$, so that $V\ge2-0.580164>1.41$. Its result is itself a lower bound and may be used as $L$ (Corollary~\ref{C:iter}). The successive bounds are
\[
2.0908,\ 2.2146,\ 2.2200,\ 2.2201,\ 2.2202 .
\]
Starting instead from $L=1.8$ (admissible since $V>1.85$, by the limit of the values $v_n$) one gets $2.1932,\ 2.2191,\ 2.2201,\ 2.2202$, and from $L=2$ (admissible since $V>2.041$ by Section~\ref{S82}) $2.2096,\ 2.2198,\ 2.2201,\ 2.2202$. The three sequences end at the same number, which is the solution of $L=7/3-\bar\Delta(L)$, $\bar\Delta$ being the sum of the five terms. The sum is decreasing in $L$, and near $L=2.2$ it decreases by less than $0.04$ when $L$ increases by $1$, so each step is less than $0.04$ of the step before.
\begin{table}[h]\centering\small
\begin{tabular}{lcccc}\toprule
 & $L=1.4$ & $L=1.8$ & $L=2$ & last step\\\midrule
$R_1^*$ & $0.06413$ & $0.06413$ & $0.06413$ & $0.06413$\\
$K_1^*$ & $0.17474$ & $0.07364$ & $0.05747$ & $0.04714$\\
$R_2+K_2^*+D_3$ & $0.00364$ & $0.00233$ & $0.00206$ & $0.00187$\\
sum & $0.24250$ & $0.14009$ & $0.12365$ & $0.11313$\\
$7/3-\text{sum}$ & $2.0908$ & $2.1932$ & $2.2096$ & $2.2202$\\\bottomrule
\end{tabular}
\caption{The five terms. Each entry is an upper bound of its term, evaluated cell by cell; the entries and the sums are rounded up separately, and the last line is truncated.}\label{Tab:five}
\end{table}
We conclude (the nature of the computation is discussed in Section~\ref{S87}):
\[
V>2.2202\quad .
\]

\subsection{Keeping the margins which a rule gives up: the cap}\label{S86}
The estimate above is far from sharp: the simulated value of the part of $\Delta(2)$ up to time $1-e^{-5}$ is about $0.060$, while the five terms add up to $0.124$. The loss is in two places: about $0.042$ in the exponential estimate \eqref{eq:cheb}, and about $0.019$ in the discarded atoms. We now recover part of it by a different device, which concerns the inequality of Proposition~\ref{P:cmp} rather than its estimate.

In the proof of Proposition~\ref{P:cmp} we bounded the loss of a rule from below by throwing away two nonnegative quantities. The exact identity for the rule $\tau^T$ is
\begin{equation}\label{eq:exact}
\E[R_{\tau^T}]=\frac73-\E\Bigl[\int_0^{\tau\wedge T}\Xi_t\,\dd t\Bigr]+\E\Bigl[\sum_{i\ \text{rejected}}d_i^-\Bigr]+\E\bigl[d_\tau^+;\tau\le T\bigr],
\end{equation}
where the sum is over the atoms rejected up to $T$. The gain per unit time $\Xi$ counts the amount $(d)^-$ which a rule \emph{could} gain by stopping at an atom with a negative margin; if the rule rejects such an atom, it \emph{loses} that amount, and in \eqref{eq:exact} this loss appears as the middle term, which we dropped. The point of the cap is to keep a part of it: of each rejected atom with a negative margin keep the amount $\min\{d_i^-,c\}$, $c>0$ a constant.

Put
\[
\Xi^c_t=\Bigl(\Xi_t-\int_0^\infty\min\{d_t(x)^-,c\}\,\dd x\Bigr)^+\ \le\ \Xi_t ,
\]
and let $\sigma_c$ be the first time of an atom with a margin at most $-c$.
\begin{lemma}[the margin of a guarded atom]\label{L:guardmargin}
Let $\kappa_0=\frac16/(1-e^{-1/2})<0.4236$ and $c_L=\min\{\frac83-e^{-2}-L,\ \frac53-\kappa_0L\}$. Every $L$-guarded atom has a margin less than $-c_L$.
\end{lemma}
\begin{proof}[Idea of the proof]
For a guarded atom $q<L+\Gamma+e^{-w}$, $w=(1-t)x\le2$, and $\sum p\ge\sum e^{-y}=\Gamma$ since $e^{-y}\le p(y)$, so that $d<L-\frac73-(p(w)-e^{-w})$. On $[\frac12,2]$ the function $p(w)-e^{-w}$ is at least its value at $w=2$, which is $\frac13-e^{-2}$, which gives the first term of the minimum; for $w<\frac12$ a separate argument gives the second. The full proof is in Appendix~\ref{ap-cap}.
\end{proof}
For a cap $c\le c_L$ the first atom with a margin at most $-c$ comes not later than the first guarded atom, $\sigma_c\le\rho_L$. The cap is useful because it separates the integral into two parts, with different behaviour.
\begin{theorem}[inequality with a cap]\label{T:cap}
Let $L\le V$ and $0<c\le c_L$. Then
\[
V\ \ge\ \frac73-\E\Bigl[\int_0^{\sigma_c}\Xi_t\,\dd t\Bigr]-\E\Bigl[\int_{\sigma_c}^{\rho_L}\Xi^c_t\,\dd t\Bigr] .
\]
\end{theorem}
The proof is in Appendix~\ref{ap-cap}.
The first mean has no $L$ and no guard in it: it is taken up to the first atom with a very negative margin. The second is taken from that time up to the guard, and with $\Xi^c$ in place of $\Xi$. We may think of the two as follows. A rule has two ways to gain on the hyperbola. Up to $\sigma_c$ nothing is known against it. At $\sigma_c$ there is an atom with a margin at most $-c$: a rule that rejects it gives up at least $c$; and afterwards it may gain only what is left of $\Xi$ after deducting the amounts of the margins which it gives up, that is, $\Xi^c$.

Each of the two means is estimated by the method of the preceding section, with these changes. In the first, the event is $\{\sigma_c>t\}$: every atom so far has a margin above $-c$. Instead of $E_k$ we use the event $D_k$ that the margin of the kept atom exceeds $-c$, which, since $d$ is a sum over the atoms below it, is a statement about the \emph{number of the atoms below the kept atom}: if the kept atom has the score $\zeta$ and there are $n$ atoms below it, the margin is at least about $n-\text{const}$. The exponential estimate is then applied separately for each value of that number, with an exponent of its own; the count (Lemma~\ref{L:count}) reduces the loss of the exponential estimate. In the second mean, $\Xi^c$ is the positive part of a difference of two integrals, so that the characteristic-function formula does not apply to it. We bound it above by a function of the kind of $\Xi$, namely
\[
\Xi^c(\boldz)=\bigl(P-2c\bigr)^++\bigl(P'-2c\bigr)^+,\qquad P=\int_0^2(d_\boldz(w)+c)^+\dd w,\quad P'=\int_2^\infty(d_\boldz(w)+c)^-\dd w,
\]
(an identity; one has $PP'=0$), and for any two weights $\varpi_1$ on $(0,2)$, $\varpi_2$ on $(2,\infty)$ integrating to one,
\[
\Xi^c(\boldz)\le\int_0^2\bigl(d_\boldz(w)+c-2c\varpi_1(w)\bigr)^+\dd w+\int_2^\infty\bigl(d_\boldz(w)+c+2c\varpi_2(w)\bigr)^-\dd w,
\]
which is again a sum over $w$ of the positive part of a constant plus a Poisson sum; the weights are ramps, chosen from finite lists. The mean is then given by \eqref{eq:pospart}.
\begin{lemma}\label{L:count}
Let $\bar h=\sup_{y<\zeta}h_\zeta(y)<1$. The event $U_\boldz(\zeta)\ge r>0$ forces at least $\lfloor r/\bar h\rfloor+1$ atoms below $\zeta$. Consequently one may apply \eqref{eq:cheb} on each event $\{N_\boldz(\zeta)=k\}$ separately, with an exponent $\theta_k$ of its own.
\end{lemma}
\begin{proof}
Atoms above $\zeta$ contribute $-e^{-y}<0$ to $U$, atoms below contribute at most $\bar h$.
\end{proof}

\subsection{Remarks on the numerical evaluation}\label{S87}
The terms in the five-term bound were evaluated with the levels, parameters and grids listed above. With the cap, taking $c=0.3$ (admissible for every $L\le2.2313$: $c_L>0.3$ there), the evaluation was made at $L=1$ and then at $L=2.2313$, with the levels $0.8/(1-t)$ and $1.5/(1-t)$, and gave in floating point
\[
V\ge2.2629\ (L=1),\qquad V\ge2.2749\ (L=2.2313),
\]
hence the statement $V\ge2.27$. The two brackets of the evaluation are as follows (the entries are values of integrals on grids).
\begin{table}[h]\centering\small
\begin{tabular}{lcc}\toprule
 & $L=1$ & $L=2.2313$\\\midrule
first bracket (no $L$): case (a) & $0.04437$ & $0.04437$\\
\ \ one kept atom & $0.00374$ & $0.00374$\\
\ \ late times & $0.00075$ & $0.00075$\\
\ \ sum & $0.04886$ & $0.04886$\\
second bracket: case (a), up to $1-e^{-4}$ & $0.00184$ & $0.00184$\\
\ \ one kept atom, up to $1-e^{-4}$ & $0.01321$ & $0.00470$\\
\ \ times from $1-e^{-4}$ to $1-e^{-7.7}$ & $0.00197$ & $0.00097$\\
\ \ late times & $0.00454$ & $0.00206$\\
\ \ sum & $0.02156$ & $0.00957$\\
$7/3-$ both sums & $2.2629$ & $2.2749$\\\bottomrule
\end{tabular}
\caption{The two brackets of the capped inequality (floating point, grids).}\label{Tab:brackets}
\end{table}
The grids of both evaluations and the checks made on them are described in Appendix~\ref{ap-comp}. We summarise what the evaluations give.
\begin{enumerate}[nosep]
\item The inequality $V\ge7/3-\Delta(L)$ for $L\le V$ (Theorem~\ref{T:Delta}) and the five-term estimate of $\Delta(L)$ (Theorem~\ref{T:five}) are proved in Section~\ref{S83} and Appendix~\ref{AP}. The cell-by-cell evaluation giving $2.2202$ has an upper bound for every cell; the programs are available, and an independent implementation would be desirable. A second evaluation in floating point, with the characteristic function of Proposition~\ref{ap-P:mean} in the place of a lattice and with the exponents chosen by the Chernoff rule (the minimum over $\theta$ of $-\theta r_L(\zeta)+c_\theta$), gives at $L=2.2202$ the terms $0.0643$ (${\rm R}^*_1$), $0.0401$ (${\rm K}^*_1$) and $0.0004$ (the late terms), and $7/3$ minus their sum $2.2285$. Every certified entry of Table~\ref{Tab:five} at the last step is above the floating value of the same term, except ${\rm R}^*_1$, where the two agree within the grid error of the second evaluation (one to two per cent).
\item The capped values $2.2629$ and $2.2749$ are floating point evaluations on grids by one set of programs; a second implementation exists for the first entry of the first bracket only (it gives the upper bound $0.04542$ for that entry, and the last line is then $2.2738$). We state the result as $2.27$ and not with the digits of the last line.
\item The estimates are not sharp. An exact evaluation of the capped inequality would give about $2.30$, by the simulation of the two means (together about $0.033$ against $0.058$ for the two brackets). Two kept atoms would recover about $0.003$. Levels and a cap which depend on the time have not been tried.
\item The comparison with the best memoryless rule, whose value $W=2.3266$ would replace $7/3$, requires the continuation value of that rule, which is given by integrals, and the estimates of this section have not been written for it.
\end{enumerate}

\section{Open problems}\label{S9}
\begin{enumerate}[label=\textup{(\arabic*)}]
\item \emph{The order of $V-v_n$.} Theorem~\ref{T:gap} gives $c/n\le V-v_n\le C\sqrt{\log n/n}$. Which of the two is the truth? The construction of Section~\ref{S5} loses a factor of order $\sqrt n$ from the strip $[T,1)$, where the optimal rule is replaced by a hyperbola; a better rule for the end of the time interval could be the natural way to improve the upper estimate.
\item \emph{The value.} The certified bounds are
\[
2.2202<V<2.313633 .
\]
The floating-point evaluation of Section~\ref{S86} gives about $2.27$ on the lower side, and the simulated rule of Section~\ref{S73} has the loss $2.3065$ on the upper side. On the upper side the rules we know remember either a few scores or a window, and the improvement of the classes of rules is slow; on the lower side the estimates of Section~\ref{S8} lose most in the exponential Chebyshev step and in the discarded atoms.
\item \emph{Two kept atoms.} A simulation indicates that keeping two rejected atoms in the estimate of $\Delta(L)$ would recover about $0.003$; the integrals become five-dimensional.
\item \emph{A second Bellman backup.} The rule $\pi$ of Section~\ref{S73} has a loss known only by simulation; its own backup, a rule which improves $\pi$, has no explicit continuation value.
\item \emph{The late-time pole of the optimal threshold.}\label{pr:pole} For the memoryless optimum the threshold satisfies $f(t)\sim2/(1-t)$ as $t\to1$ (Section~\ref{S6}). Our argument
appealing to the law of large numbers
 suggests the same asymptotics for the overall optimal threshold: $(1-t)H_t\to2$ in probability.
A pathwise statement cannot hold, since $H_t$ sticks to past scores which may cluster arbitrarily.
The latter possibility was the 
 original argument for $V<W$ \cite{GJap}.

\end{enumerate}

\clearpage
\appendix
\begin{center}\Large\bfseries Appendices\end{center}
\makeatletter
\def\@seccntformat#1{\@ifundefined{#1@cntformat}{\csname the#1\endcsname\quad}{\csname #1@cntformat\endcsname}}
\def\section@cntformat{Appendix~\thesection.\quad}
\makeatother
\section{Proofs for Section~\ref{S8}}\label{AP}

This appendix contains the proofs of the statements of Sections~\ref{S83}--\ref{S87} which are not proved in the text, together with the precise form of the five terms and of the two brackets. We keep the notation of Section~\ref{S8} with two conventions: here $g$ stands for the function $p(y)=\P[\xi>y]$ of the hyperbola $b=2$ of Section~\ref{S73} (the inverse function $g$ of Section~\ref{S4} does not occur), and $\mathsf h(y)=-y\,g'(y)$; the plain letter $h$ stands for the function $h_\zeta$ of~\eqref{eq:U} when $\zeta$ is fixed. We write $\Pi$ for the Poisson process, $\lambda_t=t/(1-t)$, and the \emph{configuration} $\boldz_t$ for the collection of the rescaled scores $(1-t)x_i$ of the atoms with $t_i<t$. The time variable of Appendix~\ref{ap-late} is the original time $t$ or, where stated, $\eta_t=\log\frac1{1-t}$.

\subsection{Facts about the Poisson process}\label{ap-facts}

This section collects the facts about the Poisson process which the proofs use: the law of the rescaled scores at a fixed time, the compensation formula for sums over the atoms, the mean loss of a stop, three formulas for a Poisson process on a general space, and the fact that randomised rules do not lower the value. For the general theory of Poisson processes see \cite{K93, LP}.

\begin{lemma}[rescaled scores at a fixed time]\label{ap-L:config}
For a fixed $t<1$ the rescaled scores at $t$ of the atoms before $t$, that is the numbers $(1-t)x_i$ with $t_i<t$, form a Poisson process on $(0,\infty)$ with the intensity $\lambda_t\,\dd y$. Hence, for measurable $f\ge0$ and $S=\sum_{t_i<t}f((1-t)x_i)$,
\[
\E[S]=\lambda_t\int_0^\infty f,\qquad{\rm Var}(S)=\lambda_t\int_0^\infty f^2,\qquad\E[e^{-S}]=\exp\Bigl(-\lambda_t\int_0^\infty(1-e^{-f})\Bigr).
\]
\end{lemma}
\begin{proof}
The map $(u,x)\mapsto(1-t)x$ carries the Lebesgue measure on $[0,t)\times(0,\infty)$ to $t/(1-t)$ times the Lebesgue measure on $(0,\infty)$, and the mapping theorem for Poisson processes applies. The three formulas are Campbell's formulas.
\end{proof}

\begin{lemma}[compensation formula]\label{ap-L:comp}
Let $H(t,x)\ge0$ be a function of the time, the score and the path which is measurable with respect to the product of the predictable $\sigma$-field and the Borel sets of $(0,\infty)$. Then
\[
\E\Bigl[\sum_iH(t_i,x_i)\Bigr]=\E\Bigl[\int_0^1\!\!\int_0^\infty H(t,x)\,\dd x\,\dd t\Bigr] .
\]
\end{lemma}
\begin{proof}
For $H=\ind_A\ind_{(a,b]}(t)\ind_B(x)$ with $A\in\mathcal F_a$ and $B$ of finite length, the number of atoms in $(a,b]\times B$ is independent of $\mathcal F_a$ and has the mean $(b-a)|B|$, so both sides are equal. Both sides are measures in $H$, and they are finite on the sets $\{x\le K\}$; these functions are closed under products and generate the product of the predictable $\sigma$-field and the Borel sets, so the equality extends.
\end{proof}
The functions $H$ used below are of two kinds. The first is $\ind\{t\le\tau\wedge b\}\,F(t,x)$, where $\tau$ is a stopping rule and $F(t,x)$ is determined by the atoms before $t$ and is left-continuous in $t$ for fixed $x$ and in $x$ for fixed $t$ (for instance $F=d_t(x)^-$). The second is $\ind_A\ind\{t>\tau\}\,\phi(x_\tau,x)$ with $A\in\mathcal F_\tau$ and $\phi$ measurable. Both are measurable in the sense of the lemma: the first as a limit of functions which are piecewise constant in $x$, the second because $\ind_A\ind\{t>\tau\}$ and $x_\tau\ind\{t>\tau\}$ are left-continuous and adapted.

\begin{lemma}[loss of a stop]\label{ap-L:stop}
Let $\tau$ be a stopping rule, and let $x_\tau$ be the selected score. For every event $A\in\mathcal F_\tau$ on which an atom is selected,
\[
\E[R_\tau;A]=\E\bigl[q_\tau(x_\tau);A\bigr].
\]
\end{lemma}
\begin{proof}
$R_\tau-1$ is the number of the atoms before $\tau$ with a score below $x_\tau$, which is $N_\tau(x_\tau)$, plus the number of the atoms after $\tau$ with a score below $x_\tau$. By Lemma~\ref{ap-L:comp} with $H(t,x)=\ind_A\ind\{t>\tau\}\ind\{x\le(1-\varepsilon)x_\tau\}$ the mean on $A$ of the number of the later atoms with a score at most $(1-\varepsilon)x_\tau$ is $(1-\varepsilon)\E[(1-\tau)x_\tau;A]$, and $\varepsilon\to0$ by monotone convergence.
\end{proof}

The next three lemmas are stated for a Poisson process on a general space; below they are applied to the atoms in a region of the plane and to configurations, which are Poisson processes on $(0,\infty)$. Let $\mathfrak P$ be a Poisson process on a measurable space with a $\sigma$-finite intensity measure $\alpha$ without atoms.

\begin{lemma}[sums over the atoms {\cite[Theorem 4.1]{LP}}]\label{ap-L:mecke}
For every measurable function $F\ge0$ of a point and a counting measure,
\[
\E\Bigl[\sum_{x\in\mathfrak P}F(x,\mathfrak P)\Bigr]=\int\E\bigl[F(x,\mathfrak P+\delta_x)\bigr]\,\alpha(\dd x).
\]
\end{lemma}

\begin{lemma}[exponential formula {\cite[Section 3.2]{K93}}]\label{ap-L:campbell}
Let $f$ be a bounded measurable real function with $\int|f|\,\dd\alpha<\infty$. Then the sum $\int f\,\dd\mathfrak P$ converges absolutely almost surely, and for every complex number $\omega$ the variable $\exp\bigl(\omega\int f\,\dd\mathfrak P\bigr)$ is integrable and $\E\bigl[\exp\bigl(\omega\int f\,\dd\mathfrak P\bigr)\bigr]=\exp\bigl(\int(e^{\omega f}-1)\,\dd\alpha\bigr)$.
\end{lemma}

\begin{lemma}[exponential change of the law]\label{ap-L:tilt}
Let $f$ be as in Lemma~\ref{ap-L:campbell}. For every measurable function $\psi\ge0$ of a counting measure,
\[
\E\Bigl[\exp\Bigl(\int f\,\dd\mathfrak P\Bigr)\psi(\mathfrak P)\Bigr]=\exp\Bigl(\int\bigl(e^{f}-1\bigr)\dd\alpha\Bigr)\,\E\bigl[\psi(\mathfrak P^{f})\bigr],
\]
where $\mathfrak P^{f}$ is a Poisson process with the intensity measure $e^{f}\alpha$.
\end{lemma}
\begin{proof}
Put $c_f=\exp\int(e^{f}-1)\,\dd\alpha$, and let $\P^{f}$ be the measure with the density $c_f^{-1}\exp(\int f\,\dd\mathfrak P)$ with respect to $\P$; it is a probability measure by Lemma~\ref{ap-L:campbell} with $\omega=1$. Let $B_1,\dots,B_n$ be disjoint sets of finite measure $\alpha$, $c_1,\dots,c_n\ge0$ and $b=\sum_jc_j\ind_{B_j}$. By Lemma~\ref{ap-L:campbell} for $f-b$,
\[
\E^{f}\Bigl[\exp\Bigl(-\sum_jc_j\,\mathfrak P(B_j)\Bigr)\Bigr]=c_f^{-1}\exp\Bigl(\int\bigl(e^{f-b}-1\bigr)\dd\alpha\Bigr)=\prod_j\exp\Bigl(-(1-e^{-c_j})\int_{B_j}e^{f}\dd\alpha\Bigr).
\]
This is the Laplace transform of independent Poisson variables with the means $\int_{B_j}e^{f}\dd\alpha$, which are finite because $f$ is bounded. Hence under $\P^{f}$ the counts of disjoint sets of finite measure are independent Poisson variables with these means. These joint laws determine the law of a point process with a $\sigma$-finite intensity, so under $\P^{f}$ the process $\mathfrak P$ has the law of $\mathfrak P^{f}$. Therefore
\[
\E[\exp(\int f\,\dd\mathfrak P)\,\psi(\mathfrak P)]=c_f\,\E^{f}[\psi(\mathfrak P)]=c_f\,\E[\psi(\mathfrak P^{f})] .
\]

\end{proof}

\begin{lemma}[randomisation]\label{ap-L:random}
Let $\xi$ be a random element independent of $\Pi$, and let $\tau$ be a stopping rule for the filtration generated by $\xi$ and the atoms. Then $\E[R_\tau;\xi\in B]\ge V\,\P[\xi\in B]$ for every measurable $B$. In particular the infimum of the loss over such rules is $V$.
\end{lemma}
\begin{proof}
Since $\{\tau\le t\}$ belongs to the $\sigma$-field generated by $\xi$ and the atoms up to $t$, its indicator is a measurable function of $\xi$ and of these atoms; so $\tau=\phi(\xi,\Pi)$ with $\phi$ measurable, and we write $\tau_m=\phi(m,\Pi)$. For every value $m$ of $\xi$ the section $\tau_m$ is a stopping rule for the atoms, because the section at $m$ of a set in the $\sigma$-field of $\xi$ and the atoms up to $t$ is in the $\sigma$-field of the atoms up to $t$; and $\E[R_\tau;\xi\in B]=\int_B\E[R_{\tau_m}]\,\P[\xi\in\dd m]$ by Tonelli's theorem.
\end{proof}

\subsection{Identities for the margin}\label{ap-margin}

The comparison with the hyperbola in Section~\ref{S83} rests on two facts about the margin, proved here. Integrated over the scores below the hyperbola, the margin equals minus the mean rate $(2+D_t)/(1-t)$ at which the continuation value $\Wc{t}$ increases while every atom is rejected; hence the gain per unit time $\Xi_t$ is the integral of the negative part of the margin minus this rate. Along a path, $\Wc{t}$ increases continuously at the rate $D_t/(1-t)$ and by a jump at each arrival.

Let $\mathsf h(y)=-y\,g'(y)$, that is $\mathsf h(y)=y/3$ for $y\le2$ and $\mathsf h(y)=8/(3y^2)$ for $y>2$. The function $g$ is continuously differentiable, $0<g\le1$, and
\[
\int_0^\infty g=2,\qquad\int_0^\infty g^2=\frac{28}{27},\qquad\int_0^\infty \mathsf h=2 .
\]
For $t<1$ put $D_t=\sum_{t_i<t}\mathsf h((1-t)x_i)$.

\begin{lemma}[the margin integrated over the scores]\label{ap-L:three}
Almost surely, for all $t<1$, $\Wc{t-}<\infty$ and
\begin{align}
&\int_0^{2/(1-t)}d_t(x)\,\dd x=-\frac{2+D_t}{1-t},\label{ap-E:drift}\\
&\frac{2+D_t}{1-t}-\int_0^\infty d_t(x)^-\,\dd x=-\,\Xi_t,\label{ap-E:rate}\\
&\int_0^\infty d_t(x)^-\,\dd x\le\frac{\Wc{t-}^2}{2(1-t)},\qquad\Xi_t\le\frac{6+2N_t(2/(1-t))+\frac12\Wc{t-}^2}{1-t} .\label{ap-E:xibound}
\end{align}
Moreover, almost surely, for all $a<b<1$ simultaneously,
\begin{equation}\label{ap-E:path}
\Wc{b}=\Wc{a}+\int_a^b\frac{D_u}{1-u}\,\dd u+\sum_{i:\,a<t_i\le b}g\bigl((1-t_i)x_i\bigr),
\end{equation}
and the same holds with $\Wc{b-}$ on the left and the sum over $a<t_i<b$. In particular $\Wc{t}$ is nondecreasing in $t$.
\end{lemma}
The identity~\eqref{ap-E:drift} says that the conditional loss of the hyperbolic rule does not change in the mean while that rule continues: the mean increase $(2+D_t)/(1-t)$ of the continuation value per unit time, if every atom were rejected, is compensated by the margins of the atoms at which the rule stops.
\begin{proof}
Substitute $w=(1-t)x$ and write $z_i=(1-t)x_i$. Then
\[
(1-t)\int_0^{2/(1-t)}d_t(x)\,\dd x=\int_0^2\bigl(1+N(w)+w-\frac73-\sum_ig(z_i)-g(w)\bigr)\dd w ,
\]
where $N(w)$ is the number of the $z_i$ below $w$. Since $\int_0^2N(w)\,\dd w=\sum_i(2-z_i)^+$ and $\int_0^2g=\frac43$, this is $-2+\sum_i\bigl((2-z_i)^+-2g(z_i)\bigr)$, and $(2-y)^+-2g(y)=-\mathsf h(y)$ in both ranges of $y$. This is \eqref{ap-E:drift}. Next,
\[
\frac{2+D_t}{1-t}-\int_0^\infty d_t^-=-\int_0^{2/(1-t)}d_t-\int_0^{2/(1-t)}d_t^--\int_{2/(1-t)}^\infty d_t^-=-\,\Xi_t ,
\]
which is \eqref{ap-E:rate}. For \eqref{ap-E:xibound}, $N_t\ge0$ and $g\le1$ give $d_t(x)\ge(1-t)x-\Wc{t-}$, so $d_t(x)^-\le(\Wc{t-}-(1-t)x)^+$; and for $x\le2/(1-t)$, $d_t(x)^+\le3+N_t(2/(1-t))$.

For \eqref{ap-E:path}: for an atom $i$ and $u\ge t_i$,
\[
\frac{\dd}{\dd u}g((1-u)x_i)=-x_ig'((1-u)x_i)=\mathsf h((1-u)x_i)/(1-u) .
\]
Integrate from $a$ for the atoms up to $a$ and from $t_i$ for those in $(a,b]$, and sum; all the terms are nonnegative. By Lemma~\ref{ap-L:config}, $\E[\Wc{t}]=\frac73+2\lambda_t<\infty$, so almost surely all the terms are finite for all $a<b<1$.
\end{proof}

\subsection{Proofs of Lemma~\ref{L:loss-cont} and Proposition~\ref{P:guard}}\label{ap-guard}

Lemma~\ref{L:loss-cont} bounds from below the loss of a rule which has not stopped by time $u$: the atoms after $u$ form a copy of the problem, which contributes at least $V$, and each rejected atom stays below the selected one with a known probability. Proposition~\ref{P:guard} applies the lemma at a guarded atom, where the loss of stopping is at most $L+\Gamma$ and the loss of continuing at least $V+\Gamma$.

\begin{proof}[Proof of {\rm Lemma~\ref{L:loss-cont}}]
Let $N^+$ be the number of the atoms after $u$ with a score below the selected one, and $N^+=\infty$ if no atom is selected. Let $\sigma$ be the rule which is $\tau$ on $A$ and $\chi_u$ on the complement of $A$; it selects an atom after $u$, or none. In the rescaled coordinates at $u$ the atoms after $u$ form a copy of $\Pi$ which is independent of $\mathcal F_u$, and $\sigma$ is a stopping rule for this copy which uses, in addition, the atoms up to $u$; these play the part of the randomisation $\xi$ of Lemma~\ref{ap-L:random}, and $A$ is an event determined by $\xi$. The rank of the selected atom within the copy is $1+N^+$. Hence Lemma~\ref{ap-L:random} gives $\E[1+N^+;A]\ge V\,\P[A]$.

For an atom $i$ with $t_i\le u$ let $Z_i$ be the number of the atoms after $u$ with a score at most $x_i$. On $A$ the selected atom comes after $u$; if $Z_i=0$ its score exceeds $x_i$, and the atom $i$ is counted in the rank. Hence $R_\tau\ge1+N^++\sum_{t_i\le u}\ind\{Z_i=0\}$ on $A$. Given $\mathcal F_u$, $Z_i$ is Poisson with the mean $(1-u)x_i$, so the mean on $A$ of the last sum is $\E[\Gamma_u;A]$.
\end{proof}

\begin{proof}[Proof of {\rm Proposition~\ref{P:guard}}]
We may assume $\E[R_\tau]<\infty$; otherwise there is nothing to prove. Write $\rho=\rho_L$. On $\{\tau\le\rho\}$ the two rules select the same atom, so only the event $\{\rho<\tau\}$ matters. Lemma~\ref{L:loss-cont} is stated for a fixed time, so on $\{\rho<\tau\}$ we approximate $\rho$ from above by the times of a grid; any nested sequence of grids of $[0,1)$ whose mesh tends to $0$ on every interval $[0,T]$ would do. For $n\ge1$ and $k\ge0$ let $a_{n,k}=1-2^{-k/2^n}$, and for $k\ge1$ let
\[
A_{n,k}=\{a_{n,k-1}<\rho\le a_{n,k}<\tau\}\in\mathcal F_{a_{n,k}} .
\]
By Lemma~\ref{L:loss-cont} at time $a_{n,k}$, and because $\Gamma_t$ is nondecreasing in $t$, $\E[R_\tau;A_{n,k}]\ge\E[V+\Gamma_\rho;A_{n,k}]$. For fixed $n$ the events $A_{n,k}$ are disjoint, and their union increases with $n$ to $\{\rho<\tau\}$. Summing over $k$ and letting $n\to\infty$,
\[
\E[R_\tau;\rho<\tau]\ge\E[V+\Gamma_\rho;\rho<\tau].
\]
On the other hand, by Lemma~\ref{ap-L:stop}, by the definition of a guarded atom, where $\Gamma_{\rho-}+e^{-(1-\rho)x_\rho}=\Gamma_\rho$, and by $L\le V$,
\[
\E[R_{\tau\wedge\rho};\rho<\tau]=\E[q_\rho(x_\rho);\rho<\tau]\le\E[L+\Gamma_\rho;\rho<\tau]\le\E[R_\tau;\rho<\tau].\qedhere
\]
\end{proof}

\subsection{From $\Delta(L)$ to the five terms}\label{ap-five}

Theorem~\ref{T:five} bounds $\Delta(L)=\E\bigl[\int_0^{\rho_L}\Xi_t\,\dd t\bigr]$ by five terms. The proof replaces the event $\{\rho_L>t\}$ by a larger event which keeps at most one rejected atom: either no atom has arrived below the upper level, or the last atom below one of the two levels, the \emph{kept atom}, was not guarded (Lemma~\ref{ap-L:kept}). On each of these events the configuration at time $t$ is a Poisson process with an explicit density, and the mean of the gain under a Poisson law is an integral of a characteristic function (Proposition~\ref{ap-P:mean}). The probability that the kept atom was not guarded is bounded by an exponential estimate, which keeps the configuration Poisson (Proposition~\ref{ap-P:one}). The times after $t_1$ and the kept atoms after $t_0$ are treated in Appendix~\ref{ap-late}.

In this section $\ell_1\le\ell_2\le2$ are measurable functions on $[0,1)$ and $t_0<t_1<1$; the further conditions of Theorem~\ref{T:five} are used only in Appendix~\ref{ap-late}. An atom $(u,x)$ with the rescaled score $\zeta=(1-u)x$ is \emph{low} if $\zeta<\ell_1(u)$ and \emph{middle} if $\ell_1(u)\le\zeta<\ell_2(u)$.

The margin and the gain per unit time are functions of the configuration $\boldz_t$. For a configuration $\boldz$ and $w>0$ let $N_\boldz(w)$ be the number of the points of $\boldz$ below $w$, and
\[
d_\boldz(w)=1+N_\boldz(w)+w-\frac73-\sum_{z\in\boldz}g(z)-g(w),\qquad
\Xi(\boldz)=\int_0^2\bigl(d_\boldz(w)\bigr)^+\dd w+\int_2^\infty\bigl(d_\boldz(w)\bigr)^-\dd w .
\]
Then $d_t(x)=d_{\boldz_t}((1-t)x)$ and, by the substitution $w=(1-t)x$,
\[
\Xi_t=\frac{\Xi(\boldz_t)}{1-t}.
\]
In the same way, an atom which arrives at time $t$ with the rescaled score $\zeta\le2$ fails to be $L$-guarded if and only if
\begin{equation}
U_{\boldz_t}(\zeta)\ \ge\ r_L(\zeta),\qquad U_\boldz(\zeta)=\sum_{z\in\boldz}h_\zeta(z),\quad h_\zeta(y)=\ind\{y<\zeta\}-e^{-y},\quad r_L(\zeta)=L-1-\zeta+e^{-\zeta}.
\end{equation}

\subsubsection{One rejected atom is kept}\label{ap-S:kept}

Let $t<1$, and let $k$ denote an atom $(t_k,x_k)$ below the hyperbola with $t_k<t$. Put
\begin{align*}
a_0(t)&=\ind\{\text{no atom has arrived below the upper level before }t\},\\
a^{\rm mid}_k(t)&=\ind\{k\text{ is middle, no low atom before }t_k,\text{ no atom below the upper level in }(t_k,t)\},\\
a^{\rm low}_k(t)&=\ind\{k\text{ is low, no low atom in }(t_k,t)\}.
\end{align*}
The first is the case (a) of Section~\ref{S84}; the second and the third are the cases (b) and (c) with the kept atom $k$.

\begin{lemma}[one kept atom]\label{ap-L:kept}
Almost surely, for every $t<1$, exactly one of the indicators $a_0(t)$, $a^{\rm mid}_k(t)$, $a^{\rm low}_k(t)$, $t_k<t$, is equal to one. Hence, with $\zeta_k=(1-t_k)x_k$ and $\ind_{E_k}=\ind\{U_{\boldz_{t_k}}(\zeta_k)\ge r_L(\zeta_k)\}$ the indicator that the atom $k$ is not $L$-guarded (see~\eqref{eq:U}),
\[
\ind\{\rho_L>t\}\ \le\ a_0(t)+\sum_{k:\,t_k<t}\bigl(a^{\rm mid}_k(t)+a^{\rm low}_k(t)\bigr)\ind_{E_k},
\]
and
\begin{equation}\label{ap-E:split}
\Delta(L)\ \le\ \int_0^1\E\bigl[a_0(t)\,\Xi_t\bigr]\dd t+\int_0^1\E\Bigl[\sum_{k:\,t_k<t}\bigl(a^{\rm mid}_k(t)+a^{\rm low}_k(t)\bigr)\ind_{E_k}\,\Xi_t\Bigr]\dd t .
\end{equation}
\end{lemma}

We keep only one rejected atom for the following reason. With one kept atom, the conditions on the other atoms are of two kinds: that no atom lies in a region of the plane, which has an explicit probability and leaves the atoms outside the region a Poisson process; and the exponential factor of Appendix~\ref{ap-S:exp}, which changes the intensity of a Poisson process and leaves it Poisson. Every term is then an integral, over at most three real variables, of an elementary weight times a mean under a Poisson law. With two kept atoms the two conditions are dependent and the integrals are over five variables; these statements are not part of this text.

A simulation at $L=2$ indicates what is lost by discarding the other atoms and by the exponential estimate: of the difference between the sum $0.124$ of the five terms and the simulated value $0.060$ of $\Delta(2)$, about $0.019$ comes from the discarded atoms and about $0.042$ from the exponential estimate. These two do not add up to the difference: the simulation covers the times up to $1-e^{-5}$ only, and the five terms contain $0.002$ for the times after $1-e^{-7.7}$ alone.

\subsubsection{The term without a kept atom}

For a measurable function $\ell$ on $[0,1)$ with values in $[0,2]$, which we identify with level $\ell(s)/(1-s)$, and times $t'<t''\le t$ let
\[
A_\ell(t',t'')=\int_{t'}^{t''}\frac{\ell(s)}{1-s}\,\dd s,\qquad
\varrho^{\ell}_{t',t'';\,t}(y)=\frac1{1-t}\int_{t'}^{t''}\ind\bigl\{y\,(1-s)\ge\ell(s)\,(1-t)\bigr\}\,\dd s\quad(y>0).
\]
The first is the area below the level between the two times, so that $e^{-A_\ell(t',t'')}$ is the probability that no atom arrives below the level between them. The second is the intensity of a Poisson process: for $0\le a<b$, $\int_a^b\varrho^{\ell}_{t',t'';\,t}(y)\,\dd y$ is the expected number of the atoms which arrive between $t'$ and $t''$ at or above the level and whose rescaled score at time $t$ lies in $(a,b)$. An atom which arrives at time $s$ has the rescaled score $y$ at time $t$ when its rescaled score at its arrival is $y(1-s)/(1-t)$; the indicator says that this is at least $\ell(s)$. For $\ell=0$ these are all the atoms, and $\varrho^{0}_{0,t;\,t}=\lambda_t=t/(1-t)$; always $\varrho^{\ell}_{t',t'';\,t}\le(t''-t')/(1-t)$. For a bounded density $\mu\ge0$ on $(0,\infty)$ let $\beta^\mu$ be a Poisson process with this density, and for $z>0$
\[
\overline{\Xi}[\mu]=\E[\Xi(\beta^\mu)],\qquad\overline{\Xi}^{+z}[\mu]=\E[\Xi(\beta^\mu+\delta_z)],
\]
the mean of the gain under a Poisson law of the configuration, without and with one more point at $z$; we use the second for $z\le2$, the rescaled score at time $t$ of a kept atom. Both are finite: for a configuration $\nu$ with $C=\frac73+\sum_{y\in\nu}g(y)<\infty$ the argument of~\eqref{ap-E:xibound} gives $\Xi(\nu)\le6+2N_\nu(2)+\frac12C^2$, and for a Poisson process with a bounded density the right side has a finite mean.

\begin{proposition}[no atom below the upper level]\label{ap-P:reg}
For every $t<1$,
\[
\E\bigl[a_0(t)\,\Xi_t\bigr]=\frac{1}{1-t}\,e^{-A_{\ell_2}(0,t)}\ \overline{\Xi}\bigl[\varrho^{\ell_2}_{0,t;\,t}\bigr].
\]
\end{proposition}

The integral of the right side over $t\le t_1$ is the term ${\rm R}^*_1$.

\subsubsection{The probability that the kept atom was not guarded}\label{ap-S:exp}

By~\eqref{eq:U} the event $E_k$ is the event that a sum over the atoms before $t_k$ exceeds a number. For every $\theta\ge0$,
\[
\ind\{U\ge r\}\ \le\ e^{\theta(U-r)} .
\]
If $S=\sum_yf(y)$ is a sum over the points of a Poisson process, then $e^{S}/\E[e^{S}]$ is the density of a probability measure under which the process is again Poisson, with the intensity multiplied by $e^{f}$ (Lemma~\ref{ap-L:tilt}). The next proposition is the result of these two steps. Let $\vartheta\ge0$ be a measurable function of $(u,\zeta,t)$ with $u<t_0$, $0<\zeta\le2$ and $u<t<1$, the \emph{exponent}. For a kept atom which arrives at time $u$ with the rescaled score $\zeta$, and a later time $t$, write $\theta=\vartheta(u,\zeta,t)$ and
\begin{gather*}
z=\zeta\,\frac{1-t}{1-u},\qquad c^{\ell}_\theta(u,\zeta)=\int_0^\infty\bigl(e^{\theta h_\zeta(y)}-1\bigr)\,\varrho^{\ell}_{0,u;\,u}(y)\,\dd y,\\
W^{\rm mid}=\exp\bigl(-A_{\ell_1}(0,u)-A_{\ell_2}(u,t)-\theta\,r_L(\zeta)+c^{\ell_1}_\theta(u,\zeta)\bigr),\\
W^{\rm low}=\exp\bigl(-A_{\ell_1}(u,t)-\theta\,r_L(\zeta)+c^{0}_\theta(u,\zeta)\bigr),\\
\mu^{\rm mid}(y)=e^{\theta h_\zeta(y(1-u)/(1-t))}\,\varrho^{\ell_1}_{0,u;\,t}(y)+\varrho^{\ell_2}_{u,t;\,t}(y),\\
\mu^{\rm low}(y)=e^{\theta h_\zeta(y(1-u)/(1-t))}\,\varrho^{0}_{0,u;\,t}(y)+\varrho^{\ell_1}_{u,t;\,t}(y).
\end{gather*}
Here $z$ is the rescaled score of the kept atom at time $t$. In the densities, $y$ is a rescaled score at time $t$, and $y(1-u)/(1-t)$ is the rescaled score of the same atom at time $u$, where it is compared with $\zeta$. By the exponential formula (Lemma~\ref{ap-L:campbell}), $e^{c^{\ell}_\theta(u,\zeta)}$ is the mean of $e^{\theta U_\boldz(\zeta)}$ when $\boldz$ is a Poisson process with the density $\varrho^{\ell}_{0,u;\,u}$, that is, the configuration at time $u$ given that no atom arrived below the level before $u$; for $\ell=0$, $c^{0}_\theta(u,\zeta)=\lambda_u\int_0^\infty(e^{\theta h_\zeta(y)}-1)\,\dd y$. The weights and the densities depend on $(u,\zeta,t)$, which we omit. Both densities are bounded by $(e^{\theta}u+t-u)/(1-t)$, since $h_\zeta<1$.

\begin{proposition}[one kept atom]\label{ap-P:one}
For every $t<1$, with $\bar t=\min\{t,t_0\}$,
\begin{align*}
\E\Bigl[\sum_{k:\,t_k<\bar t}a^{\rm mid}_k(t)\,\ind_{E_k}\,\Xi_t\Bigr]
&\le\frac1{1-t}\int_0^{\bar t}\!\!\int_{\ell_1(u)}^{\ell_2(u)}W^{\rm mid}\ \overline{\Xi}^{+z}\bigl[\mu^{\rm mid}\bigr]\,\dd\zeta\,\frac{\dd u}{1-u},\\
\E\Bigl[\sum_{k:\,t_k<\bar t}a^{\rm low}_k(t)\,\ind_{E_k}\,\Xi_t\Bigr]
&\le\frac1{1-t}\int_0^{\bar t}\!\!\int_{0}^{\ell_1(u)}W^{\rm low}\ \overline{\Xi}^{+z}\bigl[\mu^{\rm low}\bigr]\,\dd\zeta\,\frac{\dd u}{1-u}.
\end{align*}
\end{proposition}

The integral over $t\le t_1$ of the sum of the two right sides is the term ${\rm K}^*_1$. Each weight is a product of three factors. The factor with the areas is the probability that no atom arrived in the regions which the case excludes. The factor $e^{-\theta r_L(\zeta)+c_\theta}$ is the bound $e^{-\theta r}\,\E[e^{\theta U}]$ of the probability that $U\ge r$, that is, that the kept atom was not guarded, given that no atom arrived in the excluded region before it; it is the only place where $L$ enters. Under the density $\mu$ the atoms which arrived before the kept atom have their intensity multiplied by $e^{\theta h_\zeta}$, which exceeds one for the atoms below the kept atom and is less than one for the atoms above it; this accounts for the fact that an atom fails to be guarded when many atoms lie below it. The exponent may be chosen separately for each time and score of the kept atom, and also for each later time $t$, since the inequality is proved for each $t$; every choice gives a valid estimate.

\subsubsection{The mean of the gain under a Poisson law}\label{ap-S:mean}

Let $\mu\ge0$ be a bounded density on $(0,\infty)$ and $\beta=\beta^\mu$. The margin at $w$ is a constant plus a sum over the points of a Poisson process:
\[
d_\beta(w)=c(w)+\sum_{z\in\beta}f_w(z),\qquad c(w)=w-\frac43-g(w),\qquad f_w(y)=\ind\{y<w\}-g(y).
\]
The law of such a variable is known through its characteristic function, and the mean of its positive part is an integral of the characteristic function, whose real variable we denote by $\alpha$.

\begin{proposition}[the mean of the gain]\label{ap-P:mean}
For $w>0$ let $Z_w=d_\beta(w)$. Then
\begin{gather*}
\E[Z_w]=c(w)+\int_0^\infty f_w(y)\,\mu(y)\,\dd y,\qquad{\rm Var}(Z_w)=\int_0^\infty f_w(y)^2\,\mu(y)\,\dd y,\\
\varphi_w(\alpha)=\E[e^{i\alpha Z_w}]=\exp\Bigl(i\alpha c(w)+\int_0^\infty\bigl(e^{i\alpha f_w(y)}-1\bigr)\mu(y)\,\dd y\Bigr),\\
\E\bigl[(Z_w)_\pm\bigr]=\pm\frac12\,\E[Z_w]+\frac1\pi\int_0^\infty\frac{1-{\rm Re}\,\varphi_w(\alpha)}{\alpha^2}\,\dd\alpha,\\
\overline{\Xi}[\mu]=\int_0^2\E\bigl[Z_w^+\bigr]\dd w+\int_2^\infty\E\bigl[Z_w^-\bigr]\dd w .
\end{gather*}
For $\overline{\Xi}^{+z}[\mu]$ the constant $c(w)$ is replaced by $c(w)+f_w(z)$. Moreover $\E[(Z_w)_\pm]\le\frac12\bigl(\pm m+\sqrt{m^2+\varsigma^2}\bigr)$, where $m$ and $\varsigma^2$ are the mean and the variance of $Z_w$.
\end{proposition}

With Propositions~\ref{ap-P:reg} and~\ref{ap-P:one} this makes ${\rm R}^*_1$ and ${\rm K}^*_1$ integrals of explicit functions: over time $t$, and for ${\rm K}^*_1$ over the time and the score of the kept atom; inside, over the rescaled score $w$ and the variable $\alpha$ of the characteristic function. The term ${\rm R}^*_1$ involves no inequality.

\subsubsection{The late times}\label{ap-S:late}

The estimates for the times after $t_1$ and for the kept atoms after $t_0$ are explained in Section~\ref{S84} (the paragraphs on the late times and on ${\rm D}_3$); the statements with their constants, and their proofs, are in Appendix~\ref{ap-late}.

Theorem~\ref{T:five} follows: in~\eqref{ap-E:split} the times $t\le t_1$ give ${\rm R}^*_1$ by Proposition~\ref{ap-P:reg} and at most ${\rm K}^*_1$ by Proposition~\ref{ap-P:one}, for the kept atoms before $t_0$; the times $t>t_1$ give at most ${\rm R}_2$ and ${\rm K}^*_2$, and the kept atoms after $t_0$ at most ${\rm D}_3$.

\subsubsection{Proofs of Lemma~\ref{ap-L:kept} and Propositions~\ref{ap-P:reg}, \ref{ap-P:one}}

\begin{proof}[Proof of {\rm Lemma~\ref{ap-L:kept}}]
Almost surely no two atoms have the same time, and for every $t<1$ finitely many atoms arrive below the hyperbola before $t$. If none of them is below the upper level, then $a_0(t)=1$ and there is no middle and no low atom, so the other indicators vanish. Otherwise $a_0(t)=0$; let $k_0$ be the last atom below the upper level before $t$. An indicator $a^{\rm mid}_k(t)$ can be equal to one only for $k=k_0$, and an indicator $a^{\rm low}_k(t)$ only for the last low atom before $t$. If $k_0$ is low, it is the last low atom, because a later low atom would be below the upper level: $a^{\rm low}_{k_0}(t)=1$ and $a^{\rm mid}_{k_0}(t)=0$. If $k_0$ is middle and no low atom precedes it, there is no low atom before $t$, because a low atom is below the upper level and $k_0$ is the last such atom: $a^{\rm mid}_{k_0}(t)=1$ and every $a^{\rm low}_k(t)$ vanishes. If $k_0$ is middle and some low atom precedes it, then $a^{\rm mid}_{k_0}(t)=0$, and the last low atom $j_0$ before $t_{k_0}$ is the last low atom before $t$: $a^{\rm low}_{j_0}(t)=1$.

On $\{\rho_L>t\}$ every atom below the hyperbola with $t_k<t$ fails to be guarded, so every $E_k$ holds. By the first part exactly one term of the right side of the inequality has its indicator $a$ equal to one. If it is $a_0(t)$ the right side is $1$; otherwise it is $\ind_{E_k}$ for one atom $k$ with $t_k<t$, which is $1$ on $\{\rho_L>t\}$. So the right side is $1$ on $\{\rho_L>t\}$. Multiplying by $\Xi_t\ge0$ and integrating gives~\eqref{ap-E:split}.
\end{proof}

\begin{proof}[Proof of {\rm Proposition~\ref{ap-P:reg}}]
Let $B=\{(s,x):s<t,\ x<\ell_2(s)/(1-s)\}$. Then $a_0(t)=\ind\{\Pi(B)=0\}$, an event of the probability $e^{-A_{\ell_2}(0,t)}$. On this event $\boldz_t$ is the image, under $(s,x)\mapsto(1-t)x$, of the atoms with $s<t$ outside $B$. By the mapping theorem this image is a Poisson process on $(0,\infty)$, and its density at $y$ is $(1-t)^{-1}$ times the length of the set of the $s<t$ with $y/(1-t)\ge\ell_2(s)/(1-s)$, which is $\varrho^{\ell_2}_{0,t;\,t}(y)\le\lambda_t$. Since the event $\{\Pi(B)=0\}$ is independent of the atoms outside $B$, $\E[a_0(t)\,\Xi(\boldz_t)]=e^{-A_{\ell_2}(0,t)}\,\overline{\Xi}[\varrho^{\ell_2}_{0,t;\,t}]$, and $\Xi_t=\Xi(\boldz_t)/(1-t)$.
\end{proof}

\begin{proof}[Proof of {\rm Proposition~\ref{ap-P:one}}]
For a counting measure $\eta$ on the plane and $r<1$ let $\boldz_r(\eta)$ be the configuration at time $r$ of the atoms of $\eta$ with times before $r$. Almost surely $\sum_{z\in\boldz_r}e^{-z}<\infty$ for every $r<1$, because this sum is nondecreasing in $r$ and has a finite mean (Lemma~\ref{ap-L:config}); so $U_{\boldz_r}(\zeta)$ is defined.

We begin with the middle atoms. Fix $t$. For a point $p=(u,\zeta/(1-u))$ with $u<\bar t$ and $\ell_1(u)\le\zeta<\ell_2(u)$ put
\[
F(p,\eta)=\ind\{\eta(B_1)=0\}\,\ind\{\eta(B_2)=0\}\ \Xi\bigl(\boldz_t(\eta)\bigr)\,\ind\bigl\{U_{\boldz_u(\eta)}(\zeta)\ge r_L(\zeta)\bigr\},
\]
where $B_1=\{(s,x):s<u,\ (1-s)x<\ell_1(s)\}$ is the set of the points before $u$ below the lower level and $B_2=\{(s,x):u<s<t,\ (1-s)x<\ell_2(s)\}$ the set of the points between $u$ and $t$ below the upper level; put $F(p,\eta)=0$ for the other points. By~\eqref{eq:U}, almost surely $\sum_ka^{\rm mid}_k(t)\,\ind_{E_k}\,\Xi(\boldz_t)=\sum_{p\in\Pi}F(p,\Pi)$, the sum on the left being over the atoms $k$ with $t_k<\bar t$. The function $F$ is measurable in $(p,\eta)$. By Lemma~\ref{ap-L:mecke}, and since the intensity $\dd u\,\dd x$ is $\dd\zeta\,\dd u/(1-u)$ in the variables $(u,\zeta)$, its mean is
\[
\int_0^{\bar t}\!\!\int_{\ell_1(u)}^{\ell_2(u)}\E\bigl[F(p,\Pi+\delta_p)\bigr]\,\dd\zeta\,\frac{\dd u}{1-u}.
\]
Fix $p$. The point $p$ has time $u$, so it belongs neither to $B_1$ nor to $B_2$; adding it does not change the configuration at time $u$, and it adds the point $z$ to the configuration at time $t$. By $\ind\{U\ge r\}\le e^{\theta(U-r)}$,
\[
\E\bigl[F(p,\Pi+\delta_p)\bigr]\le e^{-\theta r_L(\zeta)}\ \E\Bigl[\ind\{\Pi(B_1)=0\}\,\ind\{\Pi(B_2)=0\}\ e^{\theta U_{\boldz_u}(\zeta)}\ \Xi\bigl(\boldz_t+\delta_z\bigr)\Bigr].
\]
Let $\mathcal A$ be the set of the points before $u$ at or above the lower level, and $\mathcal A'$ the set of the points between $u$ and $t$ at or above the upper level. On the event $\{\Pi(B_1)=0,\ \Pi(B_2)=0\}$ almost surely every atom before $t$ is in $\mathcal A\cup\mathcal A'$, $\boldz_u$ is the configuration at time $u$ of the atoms in $\mathcal A$, and $\boldz_t$ is the configuration at time $t$ of the atoms in $\mathcal A\cup\mathcal A'$. The sets $B_1$, $B_2$ and $\mathcal A\cup\mathcal A'$ are disjoint; so the two events, of the probabilities $e^{-A_{\ell_1}(0,u)}$ and $e^{-A_{\ell_2}(u,t)}$, are independent of each other and of the restriction $\mathfrak P$ of $\Pi$ to $\mathcal A\cup\mathcal A'$. Apply Lemma~\ref{ap-L:tilt} to $\mathfrak P$ with $\psi(\mathfrak P)=\Xi(\boldz_t(\mathfrak P)+\delta_z)$ and
\[
f(s,x)=\theta\,\ind_{\mathcal A}(s,x)\,h_\zeta\bigl((1-u)x\bigr).
\]
This function is bounded by $\theta$. The image of the Lebesgue measure on $\mathcal A$ under $(s,x)\mapsto(1-u)x$ has the density $\varrho^{\ell_1}_{0,u;\,u}\le u/(1-u)$, and $\int_0^\infty|h_\zeta|\le\zeta+1$; so $f$ is integrable, $\int f\,\dd\mathfrak P=\theta\,U_{\boldz_u}(\zeta)$ and $\int(e^{f}-1)\,\dd s\,\dd x=c^{\ell_1}_\theta(u,\zeta)$. Under the changed law the atoms in $\mathcal A$ have intensity $e^{\theta h_\zeta((1-u)x)}\dd s\,\dd x$ and those in $\mathcal A'$ the intensity $\dd s\,\dd x$. An atom of $\mathcal A$ with the rescaled score $y$ at time $t$ has the rescaled score $y(1-u)/(1-t)$ at time $u$; by the mapping theorem the configuration at time $t$ is a Poisson process with the density $\mu^{\rm mid}$. Hence the last mean is
\[
e^{-A_{\ell_1}(0,u)-A_{\ell_2}(u,t)+c^{\ell_1}_\theta(u,\zeta)}\ \overline{\Xi}^{+z}\bigl[\mu^{\rm mid}\bigr],
\]
and with the factor $e^{-\theta r_L(\zeta)}$ and $\Xi_t=\Xi(\boldz_t)/(1-t)$ this is the first claim.

For the low atoms, $\zeta<\ell_1(u)$, the function $F$ has one indicator, of the event that no atom arrives below the lower level between $u$ and $t$; $\mathcal A$ is the set of all the points before $u$, and $\mathcal A'$ the set of the points between $u$ and $t$ at or above the lower level. The same steps give the second claim: the only void event has the probability $e^{-A_{\ell_1}(u,t)}$, the atoms before $u$ are unrestricted and have the density $\lambda_u$ at time $u$, which gives the constant $c^0_\theta(u,\zeta)$, and the configuration at time $t$ has the density $\mu^{\rm low}$.
\end{proof}

\subsubsection{Proof of Proposition~\ref{ap-P:mean}}

\begin{proof}[Proof of {\rm Proposition~\ref{ap-P:mean}}]
By the definition of $d_\boldz(w)$, $d_\beta(w)=w-\frac43-g(w)+\sum_{z\in\beta}(\ind\{z<w\}-g(z))$ when $\sum_{z\in\beta}g(z)<\infty$, which holds almost surely because its mean is $\int_0^\infty g(y)\,\mu(y)\,\dd y\le2\sup\mu$. The function $f_w$ is bounded by $1$, and $\int_0^\infty|f_w(y)|\,\mu(y)\,\dd y\le(w+2)\sup\mu$. The mean and the variance are Campbell's formulas, and the characteristic function is Lemma~\ref{ap-L:campbell} with $\omega=i\alpha$. For a real number $x$,
\[
\int_0^\infty\frac{1-\cos\alpha x}{\alpha^2}\,\dd\alpha=|x|\int_0^\infty\frac{1-\cos r}{r^2}\,\dd r=\frac\pi2\,|x| ,
\]
so by Tonelli's theorem $\E[|Z_w|]=\frac2\pi\int_0^\infty(1-{\rm Re}\,\varphi_w(\alpha))\,\alpha^{-2}\,\dd\alpha$; the integrand is at most $\frac12\E[Z_w^2]$ and at most $2/\alpha^2$, so the integral converges, and the formula for $\E[(Z_w)_\pm]$ follows from $x_\pm=\frac12(|x|\pm x)$. The formula for $\overline{\Xi}[\mu]$ is the definition of $\Xi$ and Tonelli's theorem. Adding a point $z$ to the configuration adds $f_w(z)$ to $d_\beta(w)$. The last inequality is $\E[|Z_w|]\le\sqrt{\E[Z_w^2]}$.
\end{proof}

\subsection{The late times}\label{ap-late}

This section gives the estimates of the late times, explained in Section~\ref{S84}, with their constants. The proof has four steps.
\begin{enumerate}[nosep]
\item The atoms above the hyperbola form a Poisson process independent of the atoms below it, and the atoms below enter the margin only through the sum $S_t$ of their rescaled scores (Lemmas~\ref{ap-L:above} and~\ref{ap-L:scalar}).
\item At the rescaled score $w$ the margin has a mean of the order $\lambda_t(w-2)$ and a variance of the order $\lambda_t$ (Lemma~\ref{ap-L:moments}). Estimates of a positive part (Lemma~\ref{ap-L:pos}) turn these two moments into a bound for the mean of the gain which does not grow with $t$ (Propositions~\ref{ap-P:latemean} and~\ref{ap-P:beyond}).
\item Integrated against the decaying probability, this bound gives ${\rm R}_2$ (Proposition~\ref{ap-P:R2}); the same bound under the changed law of a kept atom gives ${\rm K}^*_2$ (Lemma~\ref{ap-L:Hkept} and Proposition~\ref{ap-P:K2}).
\item A kept atom which arrives after $t_0$ is low, and the probability that it was not guarded is exponentially small in $\lambda_{t_0}$; this gives ${\rm D}_3$ (Proposition~\ref{ap-P:D3}).
\end{enumerate}
Steps 3 and 4 are written for two kinds of events, because the same proofs serve the cap in Appendix~\ref{ap-cap}. We write $\eta_t=\log\frac1{1-t}$ and, as before, $\lambda_t=t/(1-t)$; thus $\lambda_t=e^{\eta_t}-1$.

\subsubsection{The atoms above and below the hyperbola}

An atom $(\tau,x)$ is \emph{below the hyperbola} if $x\le2/(1-\tau)$ and \emph{above} it otherwise. The atoms below and the atoms above are the restrictions of $\Pi$ to two disjoint sets, hence independent Poisson processes. For $t<1$ let $\beta_t$ be the configuration at time $t$ of the atoms above the hyperbola with times before $t$, and
\[
S_t=\sum_{k:\,t_k<t,\ x_k\le2/(1-t_k)}(1-t)\,x_k ,
\]
the sum over the atoms below the hyperbola of their rescaled scores at time $t$. A rescaled score decreases in time, so each term is at most $2$.

\begin{lemma}\label{ap-L:above}
For a fixed $t<1$, $\beta_t$ is a Poisson process on $(0,\infty)$ with the density
\[
\lambda^{>}_t(y)=\Bigl(\frac1{1-t}-\max\{1,2/y\}\Bigr)^+ ,
\]
and it is independent of the atoms below the hyperbola. The deficit $e_t=\lambda_t-\lambda^{>}_t$ satisfies
\[
e_t(y)=\min\{\lambda_t,(2/y-1)^+\},\qquad0\le e_t\le\lambda_t,\qquad e_t=0\ \text{on}\ [2,\infty),\qquad\int_0^2e_t(y)\,\dd y=2\eta_t .
\]
\end{lemma}
\begin{proof}
An atom $(\tau,x)$ above the hyperbola with $\tau<t$ has the rescaled score $y=(1-t)x$ at time $t$, and the condition $x>2/(1-\tau)$ is $1-\tau>2(1-t)/y$. By the mapping theorem the density at $y$ is $(1-t)^{-1}$ times the length of the set of these $\tau<t$, which is $(1-t)^{-1}\bigl(\min\{t,\,1-2(1-t)/y\}\bigr)^+$; this is $\lambda_t$ for $y\ge2$ and $\bigl(\frac1{1-t}-\frac2y\bigr)^+$ for $y<2$. The formula for $e_t$ follows, and $2/y-1\le\lambda_t$ if and only if $y\ge2(1-t)$, so that
\[
\int_0^2e_t=2(1-t)\lambda_t+\int_{2(1-t)}^2(2/y-1)\,\dd y=2t+2\eta_t-2t .
\]

\end{proof}

For a configuration $\beta$ and $S\ge0$ let
\[
\Xi_S(\beta)=\int_0^2\Bigl(d_\beta(w)+\frac13S\Bigr)^+\dd w+\int_2^\infty\Bigl(d_\beta(w)+\frac13S\Bigr)^-\dd w,\qquad\overline{\Xi}(t,S)=\E[\Xi_S(\beta_t)].
\]

\begin{lemma}[the atoms below the hyperbola as one number]\label{ap-L:scalar}
Almost surely, for every $t<1$, $\Xi(\boldz_t)\le\Xi_{S_t}(\beta_t)$. Moreover $\Xi_S(\beta)\le\Xi(\beta)+\frac23S$.
\end{lemma}
\begin{proof}
The configuration $\boldz_t$ consists of $\beta_t$ and of the rescaled scores $z_k\le2$ of the atoms below the hyperbola. Hence $d_{\boldz_t}(w)=d_{\beta_t}(w)+\sum_k\bigl(\ind\{z_k<w\}-g(z_k)\bigr)$, and $g(z_k)=1-\frac13z_k$. For $w>2$ the term of $k$ is $\frac13z_k$, and for $w\le2$ it is $\frac13z_k-\ind\{z_k\ge w\}\le\frac13z_k$. So $d_{\boldz_t}=d_{\beta_t}+\frac13S_t$ on $(2,\infty)$ and $d_{\boldz_t}\le d_{\beta_t}+\frac13S_t$ on $(0,2]$. For the second claim, $\bigl(d+\frac13S\bigr)^+\le d^++\frac13S$ and $\bigl(d+\frac13S\bigr)^-\le d^-$.
\end{proof}

\subsubsection{Mean and variance of the margin}

\begin{lemma}\label{ap-L:moments}
Let $t<1$, $\lambda=\lambda_t$, $\eta=\eta_t$ and $\beta=\beta_t$. For $w=2-p$ with $0\le p<2$,
\[
\E\bigl[d_\beta(w)\bigr]\le-\Bigl(\lambda+\frac43\Bigr)p+2\eta+\frac13,\qquad{\rm Var}\bigl(d_\beta(w)\bigr)\le\frac{28}{27}\lambda,\qquad{\rm Var}\bigl(d_\beta(w)\bigr)\le\frac{10}{27}\lambda\ \ \text{if}\ p\le1,
\]
and for $w=2+p$ with $p>0$,
\[
\E\bigl[d_\beta(w)\bigr]\ge(\lambda+1)\,p-2\eta+\frac13,\qquad{\rm Var}\bigl(d_\beta(w)\bigr)\le\Bigl(\frac{10}{27}+p\Bigr)\lambda .
\]
\end{lemma}
\begin{proof}
By Proposition~\ref{ap-P:mean} with $\mu=\lambda^{>}_t$, $\E[d_\beta(w)]=w-\frac43-g(w)+\int_0^w\lambda^{>}_t(y)\,\dd y-\int_0^\infty g(y)\,\lambda^{>}_t(y)\,\dd y$ and ${\rm Var}(d_\beta(w))=\int_0^\infty f_w(y)^2\lambda^{>}_t(y)\,\dd y\le\lambda\int_0^\infty f_w(y)^2\,\dd y$. By Lemma~\ref{ap-L:above}, $\int_0^\infty g(y)\,\dd y=2$ and $0\le g\le1$,
\[
\lambda w-2\eta\le\int_0^w\lambda^{>}_t\le\lambda w\quad(w\ge2),\qquad\int_0^w\lambda^{>}_t\le\lambda w\quad(w\le2),\qquad2\lambda-2\eta\le\int_0^\infty g\,\lambda^{>}_t\le2\lambda .
\]
\emph{Below $2$.} For $w=2-p$, $g(w)=\frac13+\frac13p$ and $w-\frac43-g(w)=\frac13-\frac43p$, so the mean is at most $\frac13-\frac43p+\lambda(2-p)-2\lambda+2\eta$. The integral
\[
\int_0^\infty f_w^2=\int_0^w(y/3)^2\dd y+\int_w^2(1-y/3)^2\dd y+\frac2{27}
\]
has the derivative $\frac23w-1$ in $w$; so on $[0,2]$ it is at most the larger of its values $\frac{28}{27}$ at $w=0$ and $\frac{10}{27}$ at $w=2$, and on $[1,2]$ at most its values at $w=1$ and $w=2$, which are both $\frac{10}{27}$.

\emph{Above $2$.} For $w=2+p$, $g(w)\le\frac13$ and $w-\frac43-g(w)\ge p+\frac13$, so the mean is at least $p+\frac13+\lambda(2+p)-2\eta-2\lambda$. And
\[
\int f_w^2=\int_0^2(y/3)^2\dd y+\int_2^w(1-g)^2+\int_w^\infty g^2\le\frac8{27}+p+\frac2{27} .
\]

\end{proof}

\subsubsection{Estimates of a positive part}

The margin at a fixed rescaled score is a constant plus a sum over a Poisson process. The next lemma bounds the mean of its positive part in two ways: by the mean and the variance alone (a), and by an exponential estimate of the Chebyshev type (b). Parts (c) and (d) integrate (a) and (b) over a range of scores in which the mean decreases linearly; (c) is used where the mean is small compared with the standard deviation, and (d) beyond.

Let $\phi(\omega)=e^{\omega}-1-\omega$ for $\omega>0$. The function $x\mapsto(e^{x}-1-x)/x^2=\int_0^1(1-r)e^{rx}\dd r$ is increasing.

\begin{lemma}\label{ap-L:pos}
Let $\beta$ be a Poisson process with a bounded density $\mu$ on $(0,\infty)$, $f$ a measurable function with $|f|\le1$ and $\int_0^\infty|f(y)|\mu(y)\,\dd y<\infty$, and $Y=c_0+\sum_{z\in\beta}f(z)$ with a real number $c_0$; let $m=\E[Y]$ and $\varsigma^2={\rm Var}(Y)$.
\begin{enumerate}
\item[\rm(a)] $\E[Y_\pm]\le\frac12\bigl(\pm m+\sqrt{m^2+\varsigma^2}\bigr)$, and the right side with the sign $+$ is nondecreasing in $m$ and in $\varsigma^2$.
\item[\rm(b)] For every $\omega>0$, $\E[Y_\pm]\le\frac1{e\,\omega}\exp\bigl(\pm\omega\,m+\phi(\omega)\,\varsigma^2\bigr)$.
\end{enumerate}
Let now $(Y_p)_{0<p\le P}$ be variables of this form with $\E[Y_p]\le B-kp$ and ${\rm Var}(Y_p)\le \mathsf V$, where $k>0$ and $\mathsf V>0$, such that $p\mapsto\E[(Y_p)^+]$ is measurable.
\begin{enumerate}
\item[\rm(c)] If $B\ge0$, then
\[
\int_0^P\frac12\Bigl(\bar m+\sqrt{\bar m^2+\mathsf V}\Bigr)\dd p\le\frac{B^2+B\sqrt{\mathsf V}}{2k}+\frac{\mathsf V}{8k}\Bigl(1+2\,{\rm arsinh}\frac{kP}{\sqrt{\mathsf V}}\Bigr),\qquad\bar m=B-kp .
\]
\item[\rm(d)] Let $c_*>0$, $\omega_0>0$ and $\epsilon_0=2\phi(\omega_0)/\omega_0^2$. Then
\[
\int_{\{p\le P:\ kp-B\ge c_*\sqrt{\epsilon_0\mathsf V}\}}\E\bigl[(Y_p)^+\bigr]\dd p\le\frac{\epsilon_0\mathsf V}{e\,k\,c_*^2}\,e^{-c_*^2/2}+\frac{2}{e\,\omega_0^2\,k}\,e^{-\phi(\omega_0)\mathsf V}.
\]
\end{enumerate}
\end{lemma}
\begin{proof}
(a) is the last statement of Proposition~\ref{ap-P:mean}; the monotonicity is elementary.

(b) By Lemma~\ref{ap-L:campbell}, $\log\E[e^{\pm\omega Y}]=\pm\omega m+\int_0^\infty(e^{\pm\omega f(y)}-1\mp\omega f(y))\mu(y)\,\dd y$. Since $(e^{x}-1-x)/x^2$ is increasing, $e^{x}-1-x\le\phi(\omega)x^2/\omega^2$ for $x\le\omega$; with $x=\pm\omega f\le\omega$ the integral is at most $\phi(\omega)\int_0^\infty f(y)^2\mu(y)\,\dd y=\phi(\omega)\varsigma^2$. And $x^+\le e^{\omega x}/(e\,\omega)$ for every real $x$.

(c) The function $\frac12(\bar m+\sqrt{\bar m^2+\mathsf V})$ is at most $\bar m+\frac12\sqrt{\mathsf V}$ for $\bar m\ge0$. Its integral over the $p\le\min\{B/k,P\}$ is therefore at most $(B^2+B\sqrt{\mathsf V})/(2k)$: if $B/k>P$, because $BP-\frac12kP^2\le B^2/(2k)$ and $P\sqrt{\mathsf V}\le B\sqrt{\mathsf V}/k$. Where $\bar m<0$ put $x=kp-B\in(0,kP]$; the function is $\frac12(\sqrt{x^2+\mathsf V}-x)$, $\dd p=\dd x/k$, and for $X\ge0$
\[
\int_0^X\frac12\bigl(\sqrt{x^2+\mathsf V}-x\bigr)\dd x=\frac14\Bigl(X\sqrt{X^2+\mathsf V}-X^2+\mathsf V\,{\rm arsinh}\frac X{\sqrt{\mathsf V}}\Bigr)\le\frac{\mathsf V}8\Bigl(1+2\,{\rm arsinh}\frac X{\sqrt{\mathsf V}}\Bigr),
\]
because $X\sqrt{X^2+\mathsf V}-X^2=X\mathsf V/(\sqrt{X^2+\mathsf V}+X)\le\frac12\mathsf V$.

(d) Put $x=kp-B$. Since $\phi(\omega)/\omega^2$ is increasing, $\phi(\omega)\le\frac12\epsilon_0\omega^2$ for $0<\omega\le\omega_0$. If $c_*\sqrt{\epsilon_0\mathsf V}\le x\le\omega_0\epsilon_0\mathsf V$, apply (b) with $\omega=x/(\epsilon_0\mathsf V)\le\omega_0$: the exponent is at most $-\omega x+\frac12\epsilon_0\omega^2\mathsf V=-x^2/(2\epsilon_0\mathsf V)$, so $\E[(Y_p)^+]\le\frac{\epsilon_0\mathsf V}{e\,x}e^{-x^2/(2\epsilon_0\mathsf V)}$. With $z=x/\sqrt{\epsilon_0\mathsf V}$ the integral of this bound over $x\ge c_*\sqrt{\epsilon_0\mathsf V}$ is
\[
\frac{\epsilon_0\mathsf V}{e\,k}\int_{c_*}^\infty\frac{e^{-z^2/2}}{z}\,\dd z\le\frac{\epsilon_0\mathsf V}{e\,k\,c_*^2}\int_{c_*}^\infty z\,e^{-z^2/2}\,\dd z=\frac{\epsilon_0\mathsf V}{e\,k\,c_*^2}\,e^{-c_*^2/2}.
\]
If $x\ge\omega_0\epsilon_0\mathsf V$, apply (b) with $\omega=\omega_0$: the exponent is at most $-\omega_0x+\phi(\omega_0)\mathsf V=-\omega_0x+\frac12\omega_0^2\epsilon_0\mathsf V\le-\frac12\omega_0x$, and the integral of $\frac1{e\,\omega_0}e^{-\omega_0x/2}$ over $x\ge\omega_0\epsilon_0\mathsf V$ is $\frac{2}{e\,\omega_0^2k}e^{-\phi(\omega_0)\mathsf V}$.
\end{proof}

\subsubsection{The mean of the gain at a late time}\label{ap-S:latemean}

The estimate of this subsection is used three times: under the law of the atoms above the hyperbola, under the changed law of a kept atom which was not guarded, and under the changed law of a kept atom whose margin exceeds minus the cap. In the three cases the mean and the variance of the margin obey bounds of one shape, the condition $({\rm H})$ below, and the estimate uses the law only through these bounds. We therefore state it once. The idea of the estimate is the following. Within about $\lambda_t^{-1/2}$ of score $2$ the mean of the margin is comparable with its standard deviation, and the bound by the two moments is used; there the margin is of the order $\lambda_t^{1/2}$ on an interval of the length $\lambda_t^{-1/2}$. Farther from $2$ the mean dominates, and the exponential estimate makes the contribution small. So the bound stays of the order one as $t\to1$.

Let $t<1$, $\lambda=\lambda_t$, $\eta=\eta_t$ and $0<p_1\le1$, and put
\[
\kappa=\lambda+\frac43,\qquad b_0=2\eta+\frac13,\qquad\kappa'=\lambda+1,\qquad b'_0=2\eta-\frac13 .
\]
We say that a bounded density $\mu$ on $(0,\infty)$ \emph{satisfies the condition $({\rm H})$ at time $t$ with the numbers} $c_{\rm low},c_{\rm up},V_+,\pi_0,\varrho\ge0$ if, for $\beta=\beta^\mu$, with $0<p<2$ in the first line and $p>0$ in the second,
\begin{align*}
&\E\bigl[d_\beta(2-p)\bigr]\le b_0+c_{\rm low}+\varrho\,\ind\{p>1\}-\kappa p,\qquad
{\rm Var}\bigl(d_\beta(2-p)\bigr)\le\begin{cases}\frac{10}{27}\lambda+V_+,&0<p\le1,\\[2pt]\frac{28}{27}\lambda+\pi_0,&1<p<2,\end{cases}\\
&\E\bigl[-d_\beta(2+p)\bigr]\le b'_0+c_{\rm up}-\kappa'p,\qquad{\rm Var}\bigl(d_\beta(2+p)\bigr)\le\Bigl(\frac{10}{27}+p\Bigr)\lambda+V_+\qquad(p>0).
\end{align*}
By Lemma~\ref{ap-L:moments} the density $\lambda^{>}_t$ of the atoms above the hyperbola satisfies $({\rm H})$ with the five numbers equal to zero. For a density $\mu$ and $S\ge0$ let $\overline{\Xi}[\mu](S)=\E[\Xi_S(\beta^\mu)]$, so that $\overline{\Xi}(t,S)=\overline{\Xi}[\lambda^{>}_t](S)$.

\begin{proposition}[the mean of the gain at a late time]\label{ap-P:latemean}
Let $1-e^{-1/6}<t<1$ and $S\ge0$, and let $\mu$ satisfy $({\rm H})$ at time $t$ with the numbers $c_{\rm low},c_{\rm up},V_+,\pi_0,\varrho$. Put
\[
b=b_0+c_{\rm low}+\frac13S,\qquad q^2=\frac{10}{27}\lambda+V_+,\qquad b'=b'_0+c_{\rm up},\qquad V_1=\Bigl(\frac{10}{27}+p_1\Bigr)\lambda+V_+ .
\]
Let $c_*>0$, $\omega_0>0$ and $\omega_1>0$ be such that $\gamma_1=\omega_1\kappa'-\phi(\omega_1)\lambda>0$, and put $\epsilon_0=2\phi(\omega_0)/\omega_0^2$ and
\[
\mathsf a(z)=\frac18\Bigl(1+2\,{\rm arsinh}\bigl(z+c_*\sqrt{\epsilon_0}\bigr)\Bigr)+\frac{\epsilon_0}{e\,c_*^2}\,e^{-c_*^2/2}\qquad(z\ge0).
\]
Then $\overline{\Xi}[\mu](S)\le G_{\rm low}+G_{\rm up}$, where
\begin{align*}
G_{\rm low}&=\frac{b^2+b\,q}{2\kappa}+\frac{q^2}{\kappa}\,\mathsf a\Bigl(\frac bq\Bigr)+\frac{2}{e\,\omega_0^2\,\kappa}\,e^{-\phi(\omega_0)q^2}+\frac2e\exp\Bigl(-\frac12(\kappa-b-\varrho)+\phi(\tfrac12)\Bigl(\frac{28}{27}\lambda+\pi_0\Bigr)\Bigr),\\
G_{\rm up}&=\frac{b'^2+b'\sqrt{V_1}}{2\kappa'}+\frac{V_1}{\kappa'}\,\mathsf a\Bigl(\frac{b'}{\sqrt{V_1}}\Bigr)+\frac{2}{e\,\omega_0^2\,\kappa'}\,e^{-\phi(\omega_0)V_1}\\
&\qquad+\frac{1}{e\,\omega_1\gamma_1}\exp\Bigl(-\gamma_1p_1+\omega_1b'+\phi(\omega_1)\Bigl(\frac{10}{27}\lambda+V_+\Bigr)\Bigr).
\end{align*}
\end{proposition}

\begin{proof}
Let $\beta=\beta^\mu$ and $Z_w=d_\beta(w)+\frac13S$, so that $\overline{\Xi}[\mu](S)=\int_0^2\E[Z_w^+]\dd w+\int_2^\infty\E[Z_w^-]\dd w$. By Proposition~\ref{ap-P:mean}, $Z_w$ is a constant plus a sum of $f_w$ over $\beta$, and $|f_w|\le1$; so Lemma~\ref{ap-L:pos} applies. The condition on $t$ gives $b'_0>0$, hence $b'>0$ and $b>0$.

\emph{Below $2$.} Let $w=2-p$. By $({\rm H})$, for $0<p\le1$ the variable $Z_w$ has a mean at most $b-\kappa p$ and a variance at most $q^2$. Put $P=\min\{1,(b+c_*\sqrt{\epsilon_0}\,q)/\kappa\}$. For $0<p\le P$ we use Lemma~\ref{ap-L:pos}(a) and (c) with $B=b$, $k=\kappa$, $\mathsf V=q^2$; since $\kappa P/q\le b/q+c_*\sqrt{\epsilon_0}$, the integral is at most $\frac{b^2+bq}{2\kappa}+\frac{q^2}{8\kappa}\bigl(1+2\,{\rm arsinh}(b/q+c_*\sqrt{\epsilon_0})\bigr)$. For $P<p\le1$ we have $\kappa p-b\ge c_*\sqrt{\epsilon_0q^2}$, and Lemma~\ref{ap-L:pos}(d) applies. These are the first three terms of $G_{\rm low}$. For $1<p<2$ the mean is at most $b+\varrho-\kappa p$ and the variance at most $\frac{28}{27}\lambda+\pi_0$; by Lemma~\ref{ap-L:pos}(b) with $\omega=\frac12$,
\[
\E[Z_w^+]\le\frac2e\exp\bigl(\frac12(b+\varrho-\kappa p)+\phi\bigl(\frac12\bigr)\bigl(\frac{28}{27}\lambda+\pi_0\bigr)\bigr) ,
\]
which is at most its value at $p=1$, and the interval has the length $1$. This is the last term.

\emph{Above $2$.} Let $w=2+p$. Since $S\ge0$, $Z_w^-\le(d_\beta(w))^-=(-d_\beta(w))^+$, and by $({\rm H})$ the variable $-d_\beta(w)$ has a mean at most $b'-\kappa'p$ and a variance at most $V_1$ for $p\le p_1$ and at most $\bigl(\frac{10}{27}+p\bigr)\lambda+V_+$ in general. For $0<p\le p_1$ the same two steps, with $b'$, $\kappa'$, $V_1$ and $P'=\min\{p_1,(b'+c_*\sqrt{\epsilon_0V_1})/\kappa'\}$, give the first three terms of $G_{\rm up}$. For $p>p_1$, by Lemma~\ref{ap-L:pos}(b) with $\omega=\omega_1$,
\begin{align*}
\E\bigl[(d_\beta(w))^-\bigr]&\le\frac1{e\,\omega_1}\exp\Bigl(\omega_1(b'-\kappa'p)+\phi(\omega_1)\Bigl(\Bigl(\frac{10}{27}+p\Bigr)\lambda+V_+\Bigr)\Bigr)\\
&=\frac1{e\,\omega_1}\exp\Bigl(-\gamma_1p+\omega_1b'+\phi(\omega_1)\Bigl(\frac{10}{27}\lambda+V_+\Bigr)\Bigr),
\end{align*}
whose integral over $p>p_1$ is the last term.
\end{proof}

\subsubsection{The same estimate for all the times after $t_1$}

The bound of Proposition~\ref{ap-P:latemean} depends on the time through $\lambda_t$ and $\eta_t$. The integral over $t$ needs one bound for all the times after $t_1$; it is obtained by showing that each term is largest at $t=t_1$.

Let $t_1\ge1-e^{-5}$, and write $\eta_1=\eta_{t_1}$, $\lambda_1=\lambda_{t_1}$, $b_1=2\eta_1+\frac13$. Let $c_*>0$, $\omega_0>0$, $0<p_1\le1$ and $0<\omega_1\le1$ be such that
\begin{equation}\label{ap-E:param}
\delta_1=p_1\bigl(\omega_1-\phi(\omega_1)\bigr)-\frac{10}{27}\phi(\omega_1)>0\qquad\text{and}\qquad\delta_1\ge2\,\omega_1\,(1-t_1).
\end{equation}

\begin{proposition}[the estimate after $t_1$]\label{ap-P:beyond}
For every $t\ge t_1$ let $\mu_t$ be a density which satisfies $({\rm H})$ at time $t$ with numbers $c_{\rm low}(t)\le C_{\rm low}$, $c_{\rm up}(t)\le C_{\rm up}$, $V_+(t)\le\bar V_+$ and with $\pi_0$, $\varrho$, where $C_{\rm low},C_{\rm up},\bar V_+,\pi_0,\varrho\ge0$ do not depend on $t$. Put
\[
\mathsf q^2=\frac{10}{27}+\bar V_+(1-t_1),\qquad\mathsf q'^2=\mathsf q^2+p_1,\qquad q_1=\sqrt{\tfrac{10}{27}\lambda_1},\qquad s_1=\sqrt{\bigl(\tfrac{10}{27}+p_1\bigr)\lambda_1},
\]
and
\begin{align*}
g_0&=\frac12\Bigl((b_1+C_{\rm low})^2+(b_1+C_{\rm up})^2\Bigr)(1-t_1)+\frac12\Bigl(\mathsf q\,(b_1+C_{\rm low})+\mathsf q'(b_1+C_{\rm up})\Bigr)\sqrt{1-t_1}\\
&\quad+\mathsf q^2\,\mathsf a\Bigl(\frac{b_1+C_{\rm low}}{q_1}\Bigr)+\mathsf q'^2\,\mathsf a\Bigl(\frac{b_1+C_{\rm up}}{s_1}\Bigr)+\frac{2\,(1-t_1)}{e\,\omega_0^2}\Bigl(e^{-\phi(\omega_0)q_1^2}+e^{-\phi(\omega_0)s_1^2}\Bigr)\\
&\quad+\frac{1}{e\,\omega_1(\omega_1-\phi(\omega_1))\lambda_1}\exp\Bigl(-\delta_1\lambda_1+2\omega_1\eta_1+\omega_1C_{\rm up}+\phi(\omega_1)\bar V_+\Bigr),\\
g_1&=\frac13(b_1+C_{\rm low})(1-t_1)+\frac16\,\mathsf q\sqrt{1-t_1}+\frac{\mathsf q^2}{12\,q_1},\qquad g_2=\frac1{18}(1-t_1),\\
\varepsilon&=\frac2e\exp\Bigl(-\frac{31}{90}\lambda_1+\eta_1-\frac12+\frac12(C_{\rm low}+\varrho)+\phi(\tfrac12)\,\pi_0\Bigr).
\end{align*}
Then for every $t\ge t_1$ and $S\ge0$,
\[
\overline{\Xi}[\mu_t](S)\ \le\ g_0+g_1S+g_2S^2+\varepsilon\,e^{S/6}.
\]
\end{proposition}

The right side does not depend on the time. Under the law of the atoms above the hyperbola the five numbers are zero, and the proposition bounds $\overline{\Xi}(t,S)$ for all $t\ge t_1$.

\begin{proof}
Let $t\ge t_1$, $\eta=\eta_t\ge5$, and apply Proposition~\ref{ap-P:latemean} with the notation there. We use $\kappa\ge e^{\eta}$, $\kappa'=e^{\eta}$, $e^{-\eta}=1-t$, and
\[
q^2\le\frac{10}{27}e^{\eta}+\bar V_+\le\mathsf q^2e^{\eta},\qquad V_1\le\mathsf q'^2e^{\eta},
\]
because $\bar V_+=\bar V_+(1-t_1)\,e^{\eta_1}\le\bar V_+(1-t_1)\,e^{\eta}$. Write $B=b_0+C_{\rm low}$, so that $b\le B+\frac13S$; all the terms of $G_{\rm low}$ and $G_{\rm up}$ are nondecreasing in $b$ and in $b'$, and the first terms $(b^2+bq)/(2\kappa)$ and $(b'^2+b'\sqrt{V_1})/(2\kappa')$ are nondecreasing in $q$ and in $V_1$.

\emph{The first terms.} We have
\begin{align*}
\frac{b^2+bq}{2\kappa}&\le\frac12B^2e^{-\eta}+\frac12\,\mathsf q Be^{-\eta/2}+\Bigl(\frac13Be^{-\eta}+\frac16\,\mathsf q e^{-\eta/2}\Bigr)S+\frac1{18}e^{-\eta}S^2,\\
\frac{b'^2+b'\sqrt{V_1}}{2\kappa'}&\le\frac12B'^2e^{-\eta}+\frac12\,\mathsf q'B'e^{-\eta/2}
\end{align*}
with $B'=b_0+C_{\rm up}$, which is at least $b'=b'_0+c_{\rm up}$ because $b'_0=b_0-\frac23$. For a constant $C\ge0$ the functions $\bigl(2x+\frac13+C\bigr)^2e^{-x}$, $\bigl(2x+\frac13+C\bigr)e^{-x/2}$ and $\bigl(2x+\frac13+C\bigr)e^{-x}$ are decreasing for $x\ge2$, their logarithmic derivatives being at most $4/\bigl(2x+\frac13\bigr)-1$, $2/\bigl(2x+\frac13\bigr)-\frac12$ and $2/\bigl(2x+\frac13\bigr)-1$. So these bounds are at most their values at $\eta=\eta_1$: the first line of $g_0$, the first two terms of $g_1S$, and $g_2S^2$.

\emph{The terms with $\mathsf a$.} The function $\mathsf a$ is nondecreasing with $\mathsf a'\le\frac14$, and $q^2/\kappa\le\mathsf q^2$, $V_1/\kappa'\le\mathsf q'^2$. Since $q\ge\sqrt{\frac{10}{27}\lambda_t}\ge q_1$,
\[
\frac bq\le\frac{b_0+C_{\rm low}}{\sqrt{\frac{10}{27}\lambda_t}}+\frac{S}{3q_1}\le\frac{b_1+C_{\rm low}}{q_1}+\frac{S}{3q_1},
\]
because $\bigl(2x+\frac13+C\bigr)e^{-x/2}$ and $(1-e^{-x})^{-1/2}$ are decreasing for $x\ge2$. So the second term of $G_{\rm low}$ is at most $\mathsf q^2\mathsf a((b_1+C_{\rm low})/q_1)+\frac{\mathsf q^2}{12q_1}S$. In the same way $b'/\sqrt{V_1}\le(b_1+C_{\rm up})/s_1$, and the second term of $G_{\rm up}$ is at most $\mathsf q'^2\mathsf a((b_1+C_{\rm up})/s_1)$.

\emph{The terms with $\omega_0$.} They are at most $\frac{2}{e\omega_0^2}e^{-\eta}e^{-\phi(\omega_0)\frac{10}{27}\lambda_t}$ and $\frac{2}{e\omega_0^2}e^{-\eta}e^{-\phi(\omega_0)\bigl(\frac{10}{27}+p_1\bigr)\lambda_t}$, which decrease in $t$.

\emph{The last term of $G_{\rm low}$.} Its exponent is
\[
-\Bigl(\frac12-\frac{28}{27}\phi(\tfrac12)\Bigr)\lambda+\eta-\frac12+\frac16S+\frac12\bigl(c_{\rm low}+\varrho\bigr)+\phi(\tfrac12)\pi_0\le-\frac{31}{90}\lambda+\eta-\frac12+\frac16S+\frac12\bigl(C_{\rm low}+\varrho\bigr)+\phi(\tfrac12)\pi_0,
\]
because $\phi\bigl(\frac12\bigr)=e^{1/2}-\frac32<\frac3{20}$; and $x-\frac{31}{90}(e^{x}-1)$ is decreasing for $x\ge2$. This gives $\varepsilon\,e^{S/6}$.

\emph{The last term of $G_{\rm up}$.} Here $\gamma_1=(\omega_1-\phi(\omega_1))\lambda+\omega_1\ge(\omega_1-\phi(\omega_1))\lambda_1>0$, because $\phi(\omega_1)<\omega_1$ for $\omega_1\le1$. With $b'\le2\eta+C_{\rm up}$, the exponent is at most
\[
-p_1\bigl(\omega_1-\phi(\omega_1)\bigr)\lambda+\omega_1(2\eta+C_{\rm up})+\phi(\omega_1)\Bigl(\frac{10}{27}\lambda+\bar V_+\Bigr)=-\delta_1\lambda+2\omega_1\eta+\omega_1C_{\rm up}+\phi(\omega_1)\bar V_+ ,
\]
and $2\omega_1x-\delta_1(e^{x}-1)$ is nonincreasing for $x\ge\eta_1$ by the second condition of~\eqref{ap-E:param}. This gives the last term of $g_0$.
\end{proof}

\subsubsection{The term ${\rm R}_2$}

Without a kept atom, the bound of Proposition~\ref{ap-P:beyond} is integrated against the probability that no atom arrives below the level after $t_1$. The atoms below the hyperbola enter through $S_t$, which on this event is the contribution of the atoms before $t_1$, shrunk by the factor $(1-t)/(1-t_1)$, plus that of the atoms which arrive later above the level (Lemma~\ref{ap-L:sum}).

After $t_1$ the two levels are equal to $\ell_*/(1-t)$. For $t_1<t<1$ put $r_t=(1-t)/(1-t_1)$, let $A_t$ be the event that no atom arrives below this level at a time in $[t_1,t)$, and let $S'_t$ be the sum of the rescaled scores at time $t$ of the atoms below the hyperbola which arrive at a time in $[t_1,t)$ at or above the level. Put
\[
m_1=\frac12\bigl(4-\ell_*^2\bigr),\qquad m_2=\frac16\bigl(8-\ell_*^3\bigr)+m_1^2 .
\]

\begin{lemma}[the sum of the atoms below the hyperbola]\label{ap-L:sum}
\begin{enumerate}
\item[\rm(a)] For every $t<1$ and $\theta\ge0$, $\E[S_t]\le2$ and $\E\bigl[\exp(\theta S_t)\bigr]\le\exp\bigl(2\theta e^{2\theta}\bigr)$; in particular $\E\bigl[\exp\bigl(\frac16S_t\bigr)\bigr]\le e^{1/2}$.
\item[\rm(b)] Let $t_1<t<1$. The atoms below the hyperbola with times before $t_1$, the variable $S'_t$ and the event $A_t$ are independent; $\P[A_t]=r_t^{\ell_*}$; on $A_t$,
\[
S_t=r_t\,S_{t_1}+S'_t ;
\]
and $\E[S'_t]\le m_1$, $\E[S'^2_t]\le m_2$.
\end{enumerate}
\end{lemma}
\begin{proof}
In the variables $(s,\zeta)$, $\zeta=(1-s)x$, the atoms below the hyperbola are a Poisson process with the intensity $\dd\zeta\,\dd s/(1-s)$ on $[0,1)\times(0,2]$, and an atom $(s,\zeta)$ has the rescaled score $\zeta(1-t)/(1-s)\le2$ at time $t$.

(a) By Campbell's formula $\E[S_t]=\int_0^t\!\int_0^2\zeta\frac{1-t}{1-s}\,\dd\zeta\,\frac{\dd s}{1-s}=2t$. By Lemma~\ref{ap-L:campbell} and $e^{x}-1\le xe^{x}$ for $x\ge0$, the logarithm of $\E[e^{\theta S_t}]$ is at most $\theta e^{2\theta}\E[S_t]\le2\theta e^{2\theta}$. For $\theta=\frac16$ the exponent is $\frac13e^{1/3}<\frac12$, because $\bigl(\frac32\bigr)^3>e$.

(b) The restrictions of the process to the three disjoint sets $\{s<t_1\}$, $\{t_1\le s<t,\ \zeta\ge\ell_*\}$ and $\{t_1\le s<t,\ \zeta<\ell_*\}$ are independent; $S'_t$ is a function of the second and $A_t$ is the event that the third is empty, which has the probability $\exp\bigl(-\ell_*\int_{t_1}^t\frac{\dd s}{1-s}\bigr)=r_t^{\ell_*}$. On $A_t$ every atom below the hyperbola before $t$ is in one of the first two sets, and the atoms before $t_1$ contribute $r_t\,S_{t_1}$ to $S_t$. By Campbell's formulas the mean of $S'_t$ is $\int_{t_1}^t\!\int_{\ell_*}^2\zeta\frac{1-t}{1-s}\,\dd\zeta\,\frac{\dd s}{1-s}=m_1(1-r_t)$, and its variance is
\[
\int_{t_1}^t\!\int_{\ell_*}^2\zeta^2\bigl(\frac{1-t}{1-s}\bigr)^2\dd\zeta\,\frac{\dd s}{1-s}=\frac16(8-\ell_*^3)(1-r_t^2) .
\]

\end{proof}

\begin{proposition}[the times after $t_1$ without a kept atom]\label{ap-P:R2}
Let $t_1\ge1-e^{-5}$, let the upper level be $\ell_*/(1-t)$ after $t_1$, with $0<\ell_*\le2$, and let the four parameters satisfy~\eqref{ap-E:param}. Let $g_0$, $g_1$, $g_2$, $\varepsilon$ be the constants of Proposition~\ref{ap-P:beyond} with the five numbers equal to zero, and
\[
\mathsf p_0=\E\bigl[a_0(t_1)\bigr],\qquad \mathsf p_1=\E\bigl[a_0(t_1)\,S_{t_1}\bigr],\qquad \mathsf p_2=\E\bigl[a_0(t_1)\,S_{t_1}^2\bigr].
\]
Then
\[
\int_{t_1}^1\E\bigl[a_0(t)\,\Xi_t\bigr]\,\dd t\ \le\ {\rm R}_2:=\mathsf p_0\,\frac{g_0+g_1m_1+2g_2m_2}{\ell_*}+\frac{g_1\,\mathsf p_1}{1+\ell_*}+\frac{2g_2\,\mathsf p_2}{2+\ell_*}+\frac{e^{1/2}\,\varepsilon}{\ell_*}.
\]
Moreover $\mathsf p_0=e^{-A_{\ell_2}(0,t_1)}$, $\mathsf p_1=\mathsf p_0M_1$ and $\mathsf p_2=\mathsf p_0(M_2+M_1^2)$, where
\[
M_j=\int_0^{t_1}\!\!\int_{\ell_2(s)}^2\Bigl(\zeta\,\frac{1-t_1}{1-s}\Bigr)^j\dd\zeta\,\frac{\dd s}{1-s}\qquad(j=1,2).
\]
\end{proposition}
\begin{proof}
Let $t_1<t<1$. By Lemma~\ref{ap-L:scalar}, $(1-t)\,\Xi_t=\Xi(\boldz_t)\le\Xi_{S_t}(\beta_t)$. The variables $a_0(t)$ and $S_t$ are functions of the atoms below the hyperbola, of which $\beta_t$ is independent (Lemma~\ref{ap-L:above}); so $(1-t)\,\E[a_0(t)\,\Xi_t]\le\E[a_0(t)\,\overline{\Xi}(t,S_t)]$. An atom which arrives below the level in $[t_1,t)$ is below the upper level, so $a_0(t)\le a_0(t_1)\ind_{A_t}$, and on $A_t$, $S_t=r_tS_{t_1}+S'_t$. By Proposition~\ref{ap-P:beyond} and $(x+y)^2\le2x^2+2y^2$,
\[
a_0(t)\,\overline{\Xi}(t,S_t)\le a_0(t_1)\ind_{A_t}\Bigl(g_0+g_1\bigl(r_tS_{t_1}+S'_t\bigr)+2g_2\bigl(r_t^2S_{t_1}^2+S'^2_t\bigr)\Bigr)+\varepsilon\,\ind_{A_t}\,e^{(r_tS_{t_1}+S'_t)/6}.
\]
By Lemma~\ref{ap-L:sum}(b) the pair $(a_0(t_1),S_{t_1})$, the variable $S'_t$ and the event $A_t$ are independent, and $r_tS_{t_1}+S'_t\le S_t$, so that the mean of the last exponential is at most $e^{1/2}$ by Lemma~\ref{ap-L:sum}(a). Hence
\[
\E\bigl[a_0(t)\,\overline{\Xi}(t,S_t)\bigr]\le r_t^{\ell_*}\Bigl(\mathsf p_0\,g_0+g_1\bigl(\mathsf p_1r_t+\mathsf p_0m_1\bigr)+2g_2\bigl(\mathsf p_2r_t^2+\mathsf p_0m_2\bigr)+e^{1/2}\varepsilon\Bigr).
\]
With $\dd t/(1-t)=-\dd r_t/r_t$ the integral over $t\in(t_1,1)$ is an integral over $r_t\in(0,1)$, and $\int_0^1x^{\ell_*+j}\,\dd x/x=1/(\ell_*+j)$ for $j=0,1,2$. This is the inequality.

On the event $a_0(t_1)=1$ every atom below the hyperbola before $t_1$ arrived at or above the upper level, so $S_{t_1}$ is the sum $X$ of the rescaled scores at $t_1$ of these atoms; $X$ is independent of the event, which has the probability $e^{-A_{\ell_2}(0,t_1)}$, and by Campbell's formulas $\E[X]=M_1$ and $\E[X^2]=M_2+M_1^2$.
\end{proof}

With $t_1=1-e^{-7.7}$, the upper level $1.25/(1-t)$ before $1-e^{-7}$ and $\ell_*=0.8$, and the four parameters $(c_*,\omega_0,p_1,\omega_1)=(2,\,0.25,\,0.2,\,0.25)$, ${\rm R}_2=0.0000993$; this is the part of ${\rm R}_2$ in the entry of the late terms of the table of Theorem~\ref{T:five}.

\subsubsection{A kept atom: the two kinds of event and the changed law}\label{ap-S:kinds}

The estimates with a kept atom are used for two events: that the kept atom was not guarded (for ${\rm K}^*_2$ and ${\rm D}_3$), and that its margin was above minus the cap (for the cap of Appendix~\ref{ap-cap}). Both are events that a sum over the earlier atoms exceeds a number, and we treat them together. Let $0<\zeta\le2$. In the first kind, which is that of Appendix~\ref{ap-five},
\[
h(y)=h_\zeta(y)=\ind\{y<\zeta\}-e^{-y},\qquad r=r_L(\zeta),\qquad\iota=1,
\]
and in the second kind, which is that of the first bracket of Appendix~\ref{ap-cap}, with a cap $c>0$,
\[
h(y)=h'_\zeta(y)=\ind\{y<\zeta\}-g(y),\qquad r=r'(\zeta)-c,\qquad\iota=\frac13 .
\]
For an atom $k$ below the hyperbola, with the rescaled score $\zeta_k$ at its time $t_k$, let $D_k$ be the event that $\sum_{z\in\boldz_{t_k}}h(z)\ge r$, with $h$ and $r$ taken at $\zeta=\zeta_k$. In the first kind $D_k$ is the event that the atom is not $L$-guarded, by~\eqref{eq:U}. In the second kind it is the event that the margin of the atom is at least $-c$, because for $\zeta\le2$ the margin is $d_\boldz(\zeta)=\sum_{z\in\boldz}h'_\zeta(z)-r'(\zeta)$, where $r'(\zeta)=\frac73-\frac43\zeta$. In both kinds $h(y)>0$ for $y<\zeta$, $h(y)<0$ for $y\ge\zeta$, $|h|\le1$, and $h(z)\le\iota z$ for $0<z\le2$; hence, for a configuration which consists of $\beta$ and of points $z_j\le2$ with the sum $S$,
\begin{equation}\label{ap-E:scalarevent}
\sum_{z\in\beta}h(z)+\sum_jh(z_j)\ \le\ \sum_{z\in\beta}h(z)+\iota S .
\end{equation}

Let a kept atom arrive at time $u$ with the rescaled score $\zeta$, let $\theta\ge0$ and $u<t<1$, and put ${\mathsf s}=(1-t)/(1-u)$. The density at time $t$ of the atoms above the hyperbola, when the intensity of those which arrived before $u$ is multiplied by $e^{\theta h}$ of their rescaled score at $u$, is
\[
\mu_t(y)=\frac1{\mathsf s}\,e^{\theta h(y/{\mathsf s})}\,\lambda^{>}_u(y/{\mathsf s})+\Bigl(\frac1{\mathsf s}-\max\{1,2/y\}\Bigr)^+ ,
\]
the second term being the density of those which arrive between $u$ and $t$. For $\theta=0$ it is $\lambda^{>}_t$.

\begin{lemma}[the condition $({\rm H})$ for a kept atom]\label{ap-L:Hkept}
Let ${\mathsf s}\le\frac12$. The density $\mu_t$ satisfies $({\rm H})$ at time $t$ with the following numbers. In the first kind,
\begin{gather*}
\pi_0=\lambda_u\int_0^\zeta\bigl(e^{\theta(1-e^{-y})}-1\bigr)\dd y,\qquad\pi_1=\lambda_u\int_0^\zeta y\,\bigl(e^{\theta(1-e^{-y})}-1\bigr)\dd y,\qquad\varrho=\theta\lambda_ue^{-\zeta},\\
c_{\rm low}=\frac13{\mathsf s}\,\pi_1+\theta\lambda_ue^{-1/{\mathsf s}},\qquad c_{\rm up}=\frac13{\mathsf s}\,\theta\lambda_u(1+\zeta)e^{-\zeta},\qquad V_+=\Bigl(\frac13\zeta{\mathsf s}\Bigr)^2\pi_0 .
\end{gather*}
In the second kind,
\begin{gather*}
\pi_0=\lambda_u\int_0^\zeta\bigl(e^{\theta y/3}-1\bigr)\dd y,\qquad\pi_1=\lambda_u\int_0^\zeta y\,\bigl(e^{\theta y/3}-1\bigr)\dd y,\qquad\varrho=\theta\lambda_u\Bigl(2-\zeta+\frac16\zeta^2\Bigr),\\
c_{\rm low}=\frac13{\mathsf s}\,\pi_1+\frac43\theta\lambda_u{\mathsf s},\qquad c_{\rm up}=\theta\lambda_u{\mathsf s}\Bigl(1+\frac49\log\frac1{\mathsf s}\Bigr),\qquad V_+=\Bigl(\frac13\zeta{\mathsf s}\Bigr)^2\pi_0 .
\end{gather*}
In both kinds $c_{\rm low}$, $c_{\rm up}$ and $V_+$ are nonincreasing in $t$, and $\pi_0$, $\varrho$ do not depend on $t$.
\end{lemma}
\begin{proof}
The density $\mu_t$ is bounded, by $e^{\theta}\lambda_t$. Put $\delta=\mu_t-\lambda^{>}_t$, so that $\delta(y)={\mathsf s}^{-1}(e^{\theta h(y/{\mathsf s})}-1)\lambda^{>}_u(y/{\mathsf s})$, and for measurable $\varphi\ge0$
\[
\int_0^\infty\varphi(y)\,\delta_\pm(y)\,\dd y=\int_0^\infty\varphi({\mathsf s} y')\,\bigl(e^{\theta h(y')}-1\bigr)_\pm\,\lambda^{>}_u(y')\,\dd y' .
\]
By the signs of $h$, $\delta^+$ vanishes outside $\{y<\zeta{\mathsf s}\}$, a subset of $(0,1)$, and $\delta^-$ vanishes on it. With $\lambda^{>}_u\le\lambda_u$,
\[
\int_0^\infty\delta^+(y)\,\dd y\le\pi_0,\qquad\int y\,\delta^+(y)\,\dd y\le{\mathsf s}\,\pi_1 .
\]
In the first kind $1-e^{-\theta e^{-y'}}\le\theta e^{-y'}$, so for $y_0\ge0$
\[
\int_{y\ge y_0}\delta^-\le\theta\lambda_ue^{-\max\{\zeta,y_0/{\mathsf s}\}},\qquad\int y\,\delta^-(y)\,\dd y\le{\mathsf s}\,\theta\lambda_u(1+\zeta)e^{-\zeta}.
\]
In the second kind $1-e^{-\theta g(y')}\le\theta g(y')$; with $G(x)=\int_x^\infty g$, which is $2-x+\frac16x^2$ for $x\le2$ and $4/(3x)$ for $x\ge2$,
\[
\int_{y\ge y_0}\delta^-\le\theta\lambda_u\,G\bigl(\max\{\zeta,y_0/{\mathsf s}\}\bigr),\qquad\int\min\{\tfrac13y,1\}\,\delta^-(y)\,\dd y\le\theta\lambda_u{\mathsf s}\Bigl(1+\frac49\log\frac1{\mathsf s}\Bigr);
\]
the second because $\int_0^\infty\min\{\frac13{\mathsf s} y',1\}\,g(y')\,\dd y'$ is at most
\[
{\mathsf s}\int_0^2\frac13y'\bigl(1-\frac13y'\bigr)\dd y'+\frac49{\mathsf s}\int_2^{3/{\mathsf s}}\frac{\dd y'}{y'}+\int_{3/{\mathsf s}}^\infty\frac{4}{3y'^2}\dd y'={\mathsf s}\bigl(\frac{10}{27}+\frac49\log\frac32+\frac49+\frac49\log\frac1{\mathsf s}\bigr) ,
\]
and $\frac{10}{27}+\frac49\log\frac32+\frac49<1$.

Let $\beta=\beta^{\mu_t}$. By Proposition~\ref{ap-P:mean}, $\E[d_\beta(w)]=\E[d_{\beta_t}(w)]+\int_0^\infty f_w(y)\delta(y)\,\dd y$ and ${\rm Var}(d_\beta(w))\le{\rm Var}(d_{\beta_t}(w))+\int_0^\infty f_w(y)^2\delta^+(y)\,\dd y$, and the terms with $\beta_t$ are bounded in Lemma~\ref{ap-L:moments}. The function $f_w$ satisfies $|f_w|\le1$, $f_w(y)=\frac13y$ for $y<\min\{w,2\}$, and $f_w\le0$ on $[w,\infty)$.

\emph{Below $2$.} Here $\int f_w(y)\delta(y)\,\dd y\le\int\frac13y\,\delta^+(y)\,\dd y+\int_{y\ge w}\delta^-$, since $f_w(y)\le\frac13y$ for $y\le2$ and $f_w\ge-\ind\{y\ge w\}$. If $w\ge1$ then $w/{\mathsf s}\ge2$, and the bounds above give at most $c_{\rm low}$ in both kinds; in general they give at most $\frac13{\mathsf s}\pi_1+\varrho\le c_{\rm low}+\varrho$. If $w\ge1$, then $f_w(y)=\frac13y\le\frac13\zeta{\mathsf s}$ where $\delta^+>0$, so $\int f_w^2\delta^+\,\dd y\le V_+$; in general $\int f_w^2\delta^+\,\dd y\le\pi_0$.

\emph{Above $2$.} For $y<w$, $f_w(y)\le\min\{\frac13y,1\}$: with equality with $\frac13y$ for $y<2$, and for $2\le y<w$ because $\frac13y-1+4/(3y^2)$ vanishes at $2$ and is nondecreasing. So $-\int f_w(y)\delta(y)\,\dd y\le\int\min\{\frac13y,1\}\,\delta^-(y)\,\dd y\le c_{\rm up}$, the integral of $f_w\delta^+$ being nonnegative; and $\int f_w^2\delta^+\,\dd y\le V_+$ as before.

The monotonicity in $t$: ${\mathsf s}$ decreases in $t$, and ${\mathsf s}\bigl(1+\frac49\log\frac1{\mathsf s}\bigr)$ increases in ${\mathsf s}\le1$.
\end{proof}

\subsubsection{A kept atom at the times after $t_1$}

With a kept atom which arrives before $t_0$, the argument of Proposition~\ref{ap-P:R2} is repeated under the changed law of Proposition~\ref{ap-P:one}. By Lemma~\ref{ap-L:Hkept} the changed density satisfies $({\rm H})$, so Proposition~\ref{ap-P:beyond} applies to it; what remains is to collect the factors.

Let the exponent after $t_1$ be a measurable function $\vartheta'\ge0$ on $[0,t_0)\times(0,2]$, $\theta=\vartheta'(u,\zeta)$. For a kept atom $(u,\zeta)$ with $u<t_0$ let $W^{\rm mid}_1$ and $W^{\rm low}_1$ be the weights of Proposition~\ref{ap-P:one} at time $t=t_1$, formed with the functions $h$ and $r$ of the kind and with the exponent $\theta$; let $z_1=\zeta(1-t_1)/(1-u)$; and let $\upsilon^{\rm mid}$ and $\upsilon^{\rm low}$ be the measures on $(0,2]$ given, for measurable $\varphi\ge0$, by
\begin{align*}
\int\varphi\,\dd\upsilon^{\rm mid}&=\int_0^u\!\!\int_{\ell_1(s)}^2\varphi\Bigl(\zeta'\,\frac{1-t_1}{1-s}\Bigr)e^{\theta h\bigl(\zeta'\frac{1-u}{1-s}\bigr)}\,\dd\zeta'\,\frac{\dd s}{1-s}+\int_u^{t_1}\!\!\int_{\ell_2(s)}^2\varphi\Bigl(\zeta'\,\frac{1-t_1}{1-s}\Bigr)\dd\zeta'\,\frac{\dd s}{1-s},
\end{align*}
and for $\upsilon^{\rm low}$ by the same formula with $0$ in the place of $\ell_1$ and $\ell_1$ in the place of $\ell_2$. Let $g_0$, $g_1$, $g_2$, $\varepsilon$ be the constants of Proposition~\ref{ap-P:beyond} with $\pi_0$, $\varrho$ of Lemma~\ref{ap-L:Hkept} and with $C_{\rm low}$, $C_{\rm up}$, $\bar V_+$ equal to the numbers $c_{\rm low}$, $c_{\rm up}$, $V_+$ of that lemma at $t=t_1$. For a finite measure $\upsilon$ on $(0,2]$ with $M_j=\int x^j\upsilon(\dd x)$ put
\begin{align*}
\bar T(u,\zeta;\upsilon)={}&\frac{g_0+g_1m_1+2g_2m_2}{\ell_*}+\frac{g_1\,(z_1+M_1)}{1+\ell_*}+\frac{2g_2\bigl((z_1+M_1)^2+M_2\bigr)}{2+\ell_*}\\
&+\frac{e^{1/2}\varepsilon}{\ell_*}\exp\Bigl(\frac16z_1+\int\bigl(e^{x/6}-1\bigr)\upsilon(\dd x)\Bigr).
\end{align*}

\begin{proposition}[the times after $t_1$ with a kept atom before $t_0$]\label{ap-P:K2}
Let $1-e^{-5}\le t_0$, $1-t_1\le\frac12(1-t_0)$, let both levels be $\ell_*/(1-t)$ from $t_0$ on, with $0<\ell_*\le2$, and let the four parameters satisfy~\eqref{ap-E:param}. Then, in both kinds,
\begin{align*}
&\int_{t_1}^1\E\Bigl[\sum_{k:\,t_k<t_0}\bigl(a^{\rm mid}_k(t)+a^{\rm low}_k(t)\bigr)\ind_{D_k}\,\Xi_t\Bigr]\dd t\\
&\qquad\le\ \int_0^{t_0}\Bigl(\int_{\ell_1(u)}^{\ell_2(u)}W^{\rm mid}_1\,\bar T(u,\zeta;\upsilon^{\rm mid})\,\dd\zeta+\int_0^{\ell_1(u)}W^{\rm low}_1\,\bar T(u,\zeta;\upsilon^{\rm low})\,\dd\zeta\Bigr)\frac{\dd u}{1-u}.
\end{align*}
In the first kind the right side is the term ${\rm K}^*_2$. In the second kind it is the term ${\rm K}'_2$.
\end{proposition}
\begin{proof}
We treat the middle atoms; the low atoms are treated in the same way. Let $t>t_1$ and $r_t=(1-t)/(1-t_1)$. An atom which arrives below the level in $[t_1,t)$ is low, so $a^{\rm mid}_k(t)\le a^{\rm mid}_k(t_1)\ind_{A_t}$, and $(1-t)\Xi_t\le\Xi_{S_t}(\beta_t)$ by Lemma~\ref{ap-L:scalar}. As in the proof of Proposition~\ref{ap-P:one}, with the event $B_2$ taken between $u$ and $t_1$, the formula for sums over the atoms and $\ind\{U\ge r\}\le e^{\theta(U-r)}$ show that the left side, for the middle atoms, is at most the integral over $(u,\zeta)$, with respect to $\dd\zeta\,\dd u/(1-u)$, of
\[
e^{-\theta r}\ \E\Bigl[\ind\{\Pi(B_1)=0\}\,\ind\{\Pi(B_2)=0\}\ e^{\theta\sum_{z\in\boldz_u}h(z)}\int_{t_1}^1\ind_{A_t}\,\Xi_{S_t}(\beta_t)\,\frac{\dd t}{1-t}\Bigr],
\]
where now $S_t$ contains the rescaled score $\zeta(1-t)/(1-u)=r_tz_1$ of the kept atom. On the event of the two indicators the atoms before $t_1$ are in $A\cup A'$, with $A'$ taken up to $t_1$; this event has the probability $e^{-A_{\ell_1}(0,u)-A_{\ell_2}(u,t_1)}$ and is independent of the atoms in $A\cup A'$ and of the atoms after $t_1$. Lemma~\ref{ap-L:tilt}, applied to these atoms with the function $f=\theta\,\ind_A\,h((1-u)x')$, gives the factor $e^{c^{\ell_1}_\theta(u,\zeta)}$ and a Poisson process in which the atoms of $A$ have the intensity multiplied by $e^{\theta h}$. Under it, for $t>t_1$: the configuration $\beta_t$ of the atoms above the hyperbola is a Poisson process with the density $\mu_t$; the sum $X$ of the rescaled scores at $t_1$ of the atoms below the hyperbola in $A\cup A'$ is a sum over a Poisson process with the intensity $\upsilon^{\rm mid}$; the event $A_t$ and the variable $S'_t$ are as in Lemma~\ref{ap-L:sum}; these four are independent; and on $A_t$, $S_t=r_t(z_1+X)+S'_t$. Since $u<t_0$, we have ${\mathsf s}\le\frac12$ for $t\ge t_1$, so by Lemma~\ref{ap-L:Hkept} and Proposition~\ref{ap-P:beyond}
\[
\overline{\Xi}[\mu_t](S)\le g_0+g_1S+g_2S^2+\varepsilon\,e^{S/6}\qquad(t\ge t_1,\ S\ge0).
\]
As in the proof of Proposition~\ref{ap-P:R2}, the mean of $\ind_{A_t}\Xi_{S_t}(\beta_t)$ is therefore at most
\[
r_t^{\ell_*}\,\E\Bigl[g_0+g_1\bigl(r_t(z_1+X)+m_1\bigr)+2g_2\bigl(r_t^2(z_1+X)^2+m_2\bigr)+e^{1/2}\varepsilon\,e^{(z_1+X)/6}\Bigr],
\]
and the integral over $t>t_1$ with $\dd t/(1-t)=-\dd r_t/r_t$ gives the denominators $\ell_*$, $1+\ell_*$, $2+\ell_*$. By Campbell's formulas and Lemma~\ref{ap-L:campbell}, $\E[z_1+X]=z_1+M_1$, $\E[(z_1+X)^2]=(z_1+M_1)^2+M_2$ and
\[
\E[e^{(z_1+X)/6}]=\exp\bigl(\frac16z_1+\int(e^{x/6}-1)\,\upsilon^{\rm mid}(\dd x)\bigr) .
\]
Collecting the factors gives $W^{\rm mid}_1\,\bar T(u,\zeta;\upsilon^{\rm mid})$.
\end{proof}

\subsubsection{A kept atom which arrives after $t_0$}

After $t_0$ the two levels are equal, so a kept atom which arrives after $t_0$ is low, with $\zeta<\ell_*$. For such an atom the exponent $\theta=1$ is used, and a cruder estimate of the mean of the gain suffices, because the weight is exponentially small. Write $\eta_0=\eta_{t_0}$ and $\lambda_0=\lambda_{t_0}$.

\begin{lemma}[the exponent of a late low atom]\label{ap-L:lateexp}
Let $0<\zeta\le\frac45$ and $u<1$, and let $c_1(u,\zeta)=\int_0^\infty(e^{h(y)}-1)\,\lambda^{>}_u(y)\,\dd y$. In the first kind $r_L(\zeta)>L-\frac75$ and $c_1(u,\zeta)\le-\frac1{12}\lambda_u+2\eta_u$. In the second kind $r'(\zeta)\ge\frac{19}{15}$ and $c_1(u,\zeta)\le-\frac{19}{20}\lambda_u+2\eta_u$. Moreover $\pi_0\le0.313\,\lambda_u$ in the first kind and $\pi_0\le0.118\,\lambda_u$ in the second, for $\theta=1$.
\end{lemma}
\begin{proof}
\emph{First kind.} The function $e^{1-e^{-y}}-1$ is nonnegative, increasing and concave, so its integral over $(0,\zeta)$ is at most $\frac45$ times its value at $\frac25$, which is below $0.3911$: the integral is below $0.313$. For $x\ge0$, $1-e^{-x}\ge x-\frac12x^2$, so $\int_\zeta^\infty(1-e^{-e^{-y}})\dd y\ge x_0-\frac14x_0^2$ with $x_0=e^{-4/5}>0.449$, which exceeds $0.398$. With $\lambda^{>}_u=\lambda_u-e_u$ and Lemma~\ref{ap-L:above}, $c_1\le\lambda_u(0.313-0.398)+\int_0^2e_u\le-\frac1{12}\lambda_u+2\eta_u$. And $-\zeta+e^{-\zeta}$ is decreasing, so $r_L(\zeta)\ge L-1-\frac45+0.449$.

\emph{Second kind.} $\int_0^\zeta(e^{y/3}-1)\dd y\le3(e^{4/15}-1)-\frac45<0.118$. And
\[
\int_\zeta^\infty(1-e^{-g})\ge G\bigl(\frac45\bigr)-\frac12\int_{4/5}^\infty g^2=\frac{98}{75}-\frac12\bigl(\frac{28}{27}-1+\bigl(\frac{11}{15}\bigr)^3\bigr)=\frac{3682}{3375}>1.09 .
\]
Hence $c_1\le\lambda_u(0.118-1.09)+2\eta_u$. Finally $r'(\zeta)\ge\frac73-\frac{16}{15}$.
\end{proof}

\begin{lemma}[two cruder estimates of the mean of the gain]\label{ap-L:crude}
\begin{enumerate}
\item[\rm(a)] For every bounded density $\mu\ge0$ with $m=\sup\mu$ and every $S\ge0$, $\overline{\Xi}[\mu](S)\le\frac{14}3+\frac23S+\frac{230}{27}m+2m^2$.
\item[\rm(b)] Let $\mu$ satisfy $({\rm H})$ at time $t>1-e^{-1/6}$ with $p_1=1$, and let $b$, $q$, $b'$, $V_1$, $\kappa$, $\kappa'$ be as in Proposition~\ref{ap-P:latemean}. Then, with $\psi=\phi\bigl(\frac12\bigr)<\frac12$ and $\bar r=\frac12\kappa'-\psi\lambda>0$,
\begin{align*}
\overline{\Xi}[\mu](S)\le{}&\frac{b^2+bq}{2\kappa}+\frac{q^2}{8\kappa}\Bigl(1+2\,{\rm arsinh}\frac\kappa q\Bigr)+\frac2e\exp\Bigl(-\frac12(\kappa-b-\varrho)+\psi\Bigl(\frac{28}{27}\lambda+\pi_0\Bigr)\Bigr)\\
&+\frac{b'^2+b'\sqrt{V_1}}{2\kappa'}+\frac{V_1}{8\kappa'}\Bigl(1+2\,{\rm arsinh}\frac{\kappa'}{\sqrt{V_1}}\Bigr)\\
&+\frac{2}{e\,\bar r}\exp\Bigl(-\bar r+\frac12b'+\psi\Bigl(\frac{10}{27}\lambda+V_+\Bigr)\Bigr).
\end{align*}
\item[\rm(c)] Let $u\ge1-e^{-5}$, $0<\zeta\le\frac45$, $\theta=1$, $u<t<1$ and $S\ge0$. In both kinds
\[
\overline{\Xi}[\mu_t](S)\le\frac5{16}\log\frac1{\mathsf s}+\frac{60}{(1-u)^2}\,e^{S/6}.
\]
\end{enumerate}
\end{lemma}
\begin{proof}
(a) Let $\beta=\beta^\mu$ and $Z_w=d_\beta(w)+\frac13S$. For $w\le2$ the constant of $Z_w$ is $\frac43w-\frac73+\frac13S$, so $\E[|Z_w|]\le\frac73+\frac13S+\int_0^\infty|f_w(y)|\mu(y)\,\dd y\le\frac73+\frac13S+4m$, and the integral over $(0,2)$ of $\E[Z_w^+]$ is at most $\frac{14}3+\frac23S+8m$. For $w>2$, $Z_w^-\le(d_\beta(w))^-$ and $-d_\beta(w)\le\sum_{z\in\beta}g(z)+\frac53-w$, so $\int_2^\infty Z_w^-\dd w\le\frac12(\sum_{z\in\beta}g(z))^2$, whose mean is $\frac12\int_0^\infty g(y)^2\mu(y)\,\dd y+\frac12\bigl(\int_0^\infty g(y)\mu(y)\,\dd y\bigr)^2\le\frac{14}{27}m+2m^2$.

(b) This is the proof of Proposition~\ref{ap-P:latemean} with Lemma~\ref{ap-L:pos}(a) and (c) used on the whole of $0<p\le1$, below and above $2$, and Lemma~\ref{ap-L:pos}(b) with $\omega=\frac12$ for $p>1$.

(c) Put $\eta=\eta_t$, $\sigma=\eta_u\ge5$ and $\Delta=\log\frac1{\mathsf s}=\eta-\sigma$; then $\lambda_u>147$ and $(1-u)^{-2}=e^{2\sigma}$.

\emph{First kind, $\Delta<\log2$.} Here $\mu_t\le e\,\lambda_t<2e\,e^{\sigma}$, and by (a) the mean is at most $\frac{14}3+\frac23S+\frac{230}{27}2e\,e^{\sigma}+8e^2e^{2\sigma}$, where $8e^2<59.2$, $\frac{14}3+\frac{230}{27}2e\,e^{\sigma}<0.4\,e^{2\sigma}$ and $\frac23S\le4e^{S/6}$.

\emph{First kind, $\Delta\ge\log2$.} Apply (b) with the numbers of Lemma~\ref{ap-L:Hkept}. Here $\lambda\ge e^{\Delta}\lambda_u\ge2\lambda_u$, $\pi_1\le\zeta\pi_0\le\frac3{10}\lambda_u$, and with $\Delta-e^{\Delta}\le-1$,
\[
c_{\rm low}\le\lambda_ue^{-\Delta}\bigl(\tfrac1{10}+e^{-1}\bigr)\le\tfrac12e^{\sigma-\Delta},\qquad c_{\rm up}\le\tfrac13e^{\sigma-\Delta},\qquad V_+\le\tfrac1{40}\lambda_ue^{-2\Delta},\qquad\varrho\le\lambda_u .
\]
So $q^2\le\lambda$, $V_1\le\frac32\lambda$, and $b$, $b'$ are at most $B=2\eta+\frac13+\frac13S+\frac12e^{\sigma-\Delta}$. With $\kappa\ge e^{\eta}$ and $\kappa'=e^{\eta}$ the first terms of the two lines together are at most $B^2e^{-\eta}+\frac76Be^{-\eta/2}\le\frac{19}{12}B^2e^{-\eta}+\frac7{12}$, and
\[
B^2e^{-\eta}\le3e^{-\eta}\Bigl(\bigl(2\eta+\tfrac13\bigr)^2+\tfrac19S^2+\tfrac14e^{2\sigma-2\Delta}\Bigr)\le9+\tfrac1{300}S^2+\tfrac3{32}e^{\sigma}.
\]
For $X>0$ the function $\varsigma\mapsto\varsigma^2(1+2\,{\rm arsinh}(X/\varsigma))$ is nondecreasing, so in the terms with ${\rm arsinh}$ the variances may be replaced by $\lambda$ and $\frac32\lambda$; the arguments are then at most $\frac73\sqrt\lambda$, and ${\rm arsinh}\,x\le\log(1+2x)\le\frac12\eta+\log6$; the two terms are at most $\bigl(\frac18+\frac3{16}\bigr)(\eta+5)$. The exponent of the first exponential term is at most
\[
-\tfrac{31}{90}\lambda-\tfrac23+\tfrac12b+\tfrac12\varrho+\psi\pi_0\le-\tfrac{31}{90}\bigl(e^{\Delta}-2\bigr)\lambda_u+\eta-\tfrac12+\tfrac16S,
\]
and that of the second, where $\bar r\ge\frac7{20}\lambda+\frac12$, at most $-\frac{53}{180}(e^{\Delta}-2)\lambda_u+\eta$. For $\gamma\ge\frac12$ the function $xe^{-\gamma(x-2)}$ is decreasing on $[2,\infty)$, so the two terms are at most $e^{\sigma+S/6}$ and $e^{\sigma}$. With $S^2\le72e^{S/6}$,
\[
\overline{\Xi}[\mu_t](S)\le\tfrac7{12}+\tfrac{19}{12}\Bigl(9+\tfrac1{300}S^2+\tfrac3{32}e^{\sigma}\Bigr)+\tfrac5{16}(\sigma+\Delta+5)+e^{\sigma+S/6}+e^{\sigma}\le\tfrac5{16}\Delta+\bigl(17+\tfrac5{16}\sigma+3.2\,e^{\sigma}\bigr)e^{S/6},
\]
and $17+\frac5{16}\sigma+3.2e^{\sigma}\le e^{2\sigma}$ for $\sigma\ge5$.

\emph{Second kind.} The two cases are divided at $\Delta=\log4$. For $\Delta<\log4$, $h'_\zeta\le\frac4{15}$, so $\mu_t\le e^{4/15}\lambda_t<4e^{4/15}e^{\sigma}$, and (a) gives at most $55\,e^{2\sigma}+4e^{S/6}$. For $\Delta\ge\log4$, $\lambda\ge4\lambda_u$, $\pi_1\le\frac1{10}\lambda_u$,
\[
c_{\rm low}\le\tfrac{41}{30}\lambda_ue^{-\Delta},\qquad c_{\rm up}=\lambda_ue^{-\Delta}\bigl(1+\tfrac49\Delta\bigr),\qquad V_+\le\tfrac1{100}\lambda_ue^{-2\Delta},\qquad\varrho\le2\lambda_u,
\]
and $b$, $b'$ are at most $B=2\eta+\frac13+\frac13S+C$ with $C=e^{\sigma-\Delta}\max\{\frac{41}{30},1+\frac49\Delta\}$, for which $C^2e^{-\eta}\le\frac1{24}e^{\sigma}$; so $B^2e^{-\eta}\le9+\frac1{300}S^2+\frac18e^{\sigma}$. The terms with ${\rm arsinh}$ are bounded as before. The two exponents are at most $-\frac{31}{90}\bigl(e^{\Delta}-\frac72\bigr)\lambda_u+\eta-\frac12+\frac16S$ and $-\frac{53}{180}(e^{\Delta}-1)\lambda_u+\eta$, because $\frac{41}{240}+1+0.118\,\psi<\frac{31}{90}\cdot\frac72$ and $\frac18\bigl(1+\frac49\log4\bigr)+\frac{\psi}{1600}<\frac{53}{180}$; for $x=e^{\Delta}\ge4$ the two exponential terms are again at most $e^{\sigma+S/6}$ and $e^{\sigma}$, and the conclusion is the same.
\end{proof}

\begin{proposition}[a kept atom which arrives after $t_0$]\label{ap-P:D3}
Let $t_0\ge1-e^{-5}$ and let the lower level be $\ell_*/(1-t)$ from $t_0$ on, with $0<\ell_*\le\frac45$. Then
\[
\int_0^1\E\Bigl[\sum_{k:\,t_0\le t_k<t}a^{\rm low}_k(t)\,\ind_{D_k}\,\Xi_t\Bigr]\dd t\ \le\ 
\begin{cases}{\rm D}_3&\text{in the first kind,}\\ e^{c}\,{\rm D}'_3&\text{in the second kind,}\end{cases}
\]
where
\begin{align*}
{\rm D}_3&=\frac{e^{7/5-L}\,e^{-\lambda_0/12}}{\frac1{12}e^{\eta_0}-4}\Bigl(\frac{5}{16\,\ell_*}\,e^{2e^2+2\eta_0}+60\,\exp\bigl(\tfrac{19}{30}+\tfrac73e^{7/3}\bigr)\,e^{4\eta_0}\Bigr),\\
{\rm D}'_3&=\frac{e^{-19/15}\,e^{-\frac{19}{20}\lambda_0}}{\frac{19}{20}e^{\eta_0}-4}\Bigl(\frac{5}{16\,\ell_*}\,\exp\bigl(\tfrac23e^{2/3}\bigr)\,e^{2\eta_0}+60\,\exp\bigl(\tfrac2{15}+e+\tfrac12\bigr)\,e^{4\eta_0}\Bigr).
\end{align*}
\end{proposition}
\begin{proof}
Let $k$ be a low atom with $t_k=u\ge t_0$ and the rescaled score $\zeta<\ell_*$, and let $t>u$. By Lemma~\ref{ap-L:scalar} and~\eqref{ap-E:scalarevent}, $(1-t)\Xi_t\le\Xi_{S_t}(\beta_t)$, and $D_k$ implies $\sum_{z\in\beta_u}h(z)\ge r-\iota S_u$. The atoms above the hyperbola are independent of those below. Given the atoms below, Lemma~\ref{ap-L:tilt} for the atoms above the hyperbola before $t$, with the function $\ind\{\tau<u\}\,h((1-u)x')$, and $\ind\{U\ge r\}\le e^{U-r}$ give
\[
\E\bigl[\Xi_{S_t}(\beta_t)\,\ind_{D_k}\bigm|\text{atoms below the hyperbola}\bigr]\le\exp\bigl(-r+\iota S_u+c_1(u,\zeta)\bigr)\,\overline{\Xi}[\mu_t](S_t).
\]
By Lemmas~\ref{ap-L:lateexp} and~\ref{ap-L:crude}(c) the right side is at most
\[
e^{-r_*}\exp\bigl(\iota S_u-\gamma_*\lambda_u+2\eta_u\bigr)\Bigl(\frac5{16}\log\frac1{\mathsf s}+\frac{60}{(1-u)^2}\,e^{S_t/6}\Bigr),
\]
with $r_*=L-\frac75$, $\gamma_*=\frac1{12}$ in the first kind and $r_*=\frac{19}{15}-c$, $\gamma_*=\frac{19}{20}$ in the second. The left side of the claim is therefore at most $e^{-r_*}$ times the mean of a sum, over the atoms $(u,\zeta)$ below the hyperbola with $u\ge t_0$ and $\zeta<\ell_*$, of this expression integrated over the $t>u$ such that no atom arrives below the level between $u$ and $t$. By Lemma~\ref{ap-L:mecke} the mean is an integral over $(u,\zeta)$ with respect to $\dd\zeta\,\dd u/(1-u)$, and adding the atom $(u,\zeta)$ leaves $S_u$ unchanged and adds at most $\frac45$ to $S_t$. By Lemma~\ref{ap-L:sum}, with $u$ in the place of $t_1$: the event that no atom arrives below the level between $u$ and $t$ has the probability ${\mathsf s}^{\ell_*}$ and is independent of $S_u$ and of the sum $S'$ of the atoms which arrive between $u$ and $t$ at or above the level; and $S_t\le S_u+S'$ on it. Hence the means needed are at most
\[
\E\bigl[e^{\iota S_u}\bigr]{\mathsf s}^{\ell_*}\qquad\text{and}\qquad e^{2/15}\,\E\bigl[e^{\bigl(\iota+\frac16\bigr)S_u}\bigr]{\mathsf s}^{\ell_*}\,e^{1/2},
\]
where $e^{1/2}$ bounds the mean of $e^{S'/6}$, by $S'\le S_t$ and Lemma~\ref{ap-L:sum}(a); by the same lemma the two exponential moments of $S_u$ are at most $e^{2e^2}$ and $\exp\bigl(\frac73e^{7/3}\bigr)$ in the first kind, $\exp\bigl(\frac23e^{2/3}\bigr)$ and $e^{e}$ in the second. With $\Delta=\log\frac1{\mathsf s}$ and $\dd t/(1-t)=\dd\Delta$, $\int_0^\infty\Delta e^{-\ell_*\Delta}\dd\Delta=\ell_*^{-2}$ and $\int_0^\infty e^{-\ell_*\Delta}\dd\Delta=\ell_*^{-1}$; the integral over $\zeta<\ell_*$ gives a factor $\ell_*$. It remains to integrate $e^{-\gamma_*\lambda_u+j\eta_u}$, $j=2,4$, with respect to $\dd u/(1-u)=\dd\eta_u$ over $\eta_u\ge\eta_0$: the derivative of $\gamma_*(e^{x}-1)-jx$ is at least $\gamma_*e^{\eta_0}-4>0$, so the integral is at most $e^{-\gamma_*\lambda_0+j\eta_0}/(\gamma_*e^{\eta_0}-4)$.
\end{proof}

\subsubsection{The five terms}
\begin{proof}[Proof of {\rm Theorem~\ref{T:five}}]
By Lemma~\ref{ap-L:kept}, $\Delta(L)$ is at most the right side of~\eqref{ap-E:split}. The first integral is ${\rm R}^*_1$ for the times $t\le t_1$ (Proposition~\ref{ap-P:reg}) and at most ${\rm R}_2$ for the times $t>t_1$ (Proposition~\ref{ap-P:R2}). In the second integral, the kept atoms with $t_k<t_0$ give at most ${\rm K}^*_1$ for $t\le t_1$ (Proposition~\ref{ap-P:one}) and at most ${\rm K}^*_2$ for $t>t_1$ (Proposition~\ref{ap-P:K2}, first kind); the kept atoms with $t_k\ge t_0$ are low and give at most ${\rm D}_3$ (Proposition~\ref{ap-P:D3}, first kind). The exponents before and after $t_1$ are chosen independently, because the two parts are estimated separately. The last statement is Theorem~\ref{T:Delta}.
\end{proof}

\subsection{The cap}\label{ap-cap}

This section proves Theorem~\ref{T:cap} and gives the two brackets of its evaluation. The comparison of Section~\ref{S83} discards the negative margins of the atoms which a rule rejects; here each of them is kept up to a constant $c$, the cap. Keeping them leaves a constant $c$ on the right side, and the constant is removed by cutting the rule at the first atom whose margin is at most $-c$, since a rule which rejects that atom gives up at least $c$. A guarded atom has a margin below $-c_L$, so the cut comes before the guard. The bound then has two means, before and after the cut, and each is estimated by the method of Appendices~\ref{ap-five} and~\ref{ap-late}; the first with the event that the margin of the kept atom exceeds $-c$, refined by the number of the atoms below the kept atom, and the second with the capped gain $\Xi^c$ bounded by a function of the kind of $\Xi$.

\subsubsection{The margins which a rule gives up}

The proof of Proposition~\ref{P:cmp} gives more than its statement. For a rule $\tau$ switched to the hyperbolic rule at $T$, the loss is exactly
\begin{equation}
\E[R_{\tau^T}]=\frac73-\E\Bigl[\int_0^{\tau\wedge T}\Xi_t\,\dd t\Bigr]\ +\ \E\Bigl[\sum_{i\ \text{rejected}}d_i^-\Bigr]\ +\ \E\bigl[d_\tau^+;\tau\le T\bigr],
\end{equation}
where $d_i$ is the margin of atom $i$, and the sum is over the atoms which the rule rejects up to $T$. The gain per unit time is thus an upper estimate of what a rule can gain, and the two last terms are losses: the sizes of the negative margins of the atoms which it rejects, and the margin of the selected atom when it is positive. Theorem~\ref{T:Delta} discards both.

Here we keep, of each rejected atom with a negative margin, the amount $\min\{d_i^-,c\}$, where $c\ge0$ is a constant, the cap. For a configuration $\boldz$ let
\[
F_c(\boldz)=\int_0^\infty\min\bigl\{\bigl(d_\boldz(w)\bigr)^-,\,c\bigr\}\,\dd w,\qquad
P_c(\boldz)=\int_0^2\bigl(d_\boldz(w)+c\bigr)^+\dd w+\int_2^\infty\bigl(d_\boldz(w)+c\bigr)^-\dd w .
\]

\begin{lemma}[the gain with a cap]\label{ap-L:decomp}
For every configuration $\boldz$ with $\sum_{z\in\boldz}g(z)<\infty$ and every $c\ge0$, $\Xi(\boldz)=F_c(\boldz)+P_c(\boldz)-2c$, the three being finite. Hence
\[
\Xi^c(\boldz):=\bigl(\Xi(\boldz)-F_c(\boldz)\bigr)^+=\bigl(P_c(\boldz)-2c\bigr)^+\ \le\ \Xi(\boldz).
\]
\end{lemma}

With $\Xi^c_t=\Xi^c(\boldz_t)/(1-t)$ this is the function of Section~\ref{S86}: by the substitution $w=(1-t)x$, $F_c(\boldz_t)/(1-t)=\int_0^\infty\min\{d_t(x)^-,c\}\,\dd x$. By the compensation formula the mean of the sum of the amounts $\min\{d_i^-,c\}$ over all the atoms up to a stopping time is the mean of the integral of this function. The selected atom is counted in it although its margin is not given up; this adds at most $c$.

\begin{proposition}[every rule, with the margins kept up to a cap]\label{ap-P:every}
For every rule $\tau$, every $T<1$ and every $c\ge0$,
\[
\E[R_{\tau^T}]\ \ge\ \frac73-c-\E\Bigl[\int_0^{\tau\wedge T}\Xi^c_t\,\dd t\Bigr] .
\]
\end{proposition}

The constant $c$ is removed as follows. For $c>0$ let $\sigma_c$ be the time of the first atom with a margin at most $-c$; it is a stopping rule. If a rule $\tau$ rejects this atom it gives up at least $c$, which compensates the amount counted for the selected atom, and from $\sigma_c$ on it can gain at most the integral of $\Xi^c$.

\begin{proposition}[a rule cut at $\sigma_c$]\label{ap-P:cut}
Let $c>0$. For every rule $\tau$ and every $T<1$,
\[
\E\bigl[R_{(\tau\wedge\sigma_c)^T}\bigr]\ \le\ \E\bigl[R_{\tau^T}\bigr]+\E\Bigl[\int_{\sigma_c}^{\tau\wedge T}\Xi^c_t\,\dd t;\ \sigma_c<\tau,\ \sigma_c\le T\Bigr].
\]
\end{proposition}

To the rule $\tau\wedge\sigma_c$, which stops not later than $\sigma_c$, we apply Proposition~\ref{P:cmp}. With a rule $\tau$ which stops not later than $\rho_L$ (Proposition~\ref{P:guard}) this gives the inequality of Theorem~\ref{T:cap}. Since $\Xi^c\le\Xi$, its right side is at least $\frac73-\Delta(L)$ for every $0<c\le c_L$.

\subsubsection{The margin of a guarded atom}

A guarded atom has a loss of stopping $q<L+\Gamma+e^{-w}$, where $w$ is its rescaled score, and its margin is $q-\frac73-\sum g-g(w)$. Since $e^{-y}\le g(y)$ for all $y>0$, the margin is less than $L-\frac73-(g(w)-e^{-w})$, and on $[\frac12,2]$ the function $g(w)-e^{-w}$ is at least its value $\frac13-e^{-2}$ at $w=2$. A separate argument for $w<\frac12$ gives the bound $-\bigl(\frac53-\kappa_0L\bigr)$, with $\kappa_0=\frac16/(1-e^{-1/2})$.

\begin{lemma}[the margin of a guarded atom]\label{ap-L:guardmargin}
Let $L\ge0$ be real, $\kappa_0=\frac16/(1-e^{-1/2})$ and $c_L=\min\{\frac83-e^{-2}-L,\ \frac53-\kappa_0L\}$. Every $L$-guarded atom has a margin less than $-c_L$. For $L\ge1.5002$, $c_L=\frac83-e^{-2}-L$.
\end{lemma}

So for a cap $c\le c_L$ the first atom with a margin at most $-c$ comes not later than the first guarded atom, $\sigma_c\le\rho_L$, and the first mean of Theorem~\ref{T:cap} contains no guard and no $L$.

\subsubsection{The number of the atoms below the kept atom}

The exponential estimate of Appendix~\ref{ap-S:exp} can be refined, in both kinds of event of Appendix~\ref{ap-S:kinds}. Let $\bar h=\sup_{y<\zeta}h(y)$, which is $1-e^{-\zeta}$ in the first kind and $\frac13\zeta$ in the second. Since $h<\bar h$ below $\zeta$ and $h\le0$ elsewhere, the event $\sum_{z\in\boldz}h(z)\ge r$ with $r>0$ forces the number $N_\boldz(\zeta)$ of the atoms below the kept atom to be at least
\[
n(\zeta,r)=\Bigl\lfloor\frac r{\bar h}\Bigr\rfloor+1\qquad(r>0),\qquad n(\zeta,r)=0\qquad(r\le0).
\]
The exponential estimate is then applied on each value of this number separately, with an exponent of its own.

\begin{lemma}[the count]\label{ap-L:count}
Let $\boldz$ be a configuration with $\sum_{z\in\boldz}g(z)<\infty$, $U=\sum_{z\in\boldz}h(z)$, $r$ real, $n_1\ge0$ an integer, $n_0=\min\{n(\zeta,r),n_1\}$, and $\theta,\theta_{n_0},\dots,\theta_{n_1-1}\ge0$. Then
\[
\ind\{U\ge r\}\ \le\ \sum_{k=n_0}^{n_1-1}\ind\{N_\boldz(\zeta)=k\}\,e^{\theta_k(U-r)}+\ind\{N_\boldz(\zeta)\ge n_1\}\,e^{\theta(U-r)} .
\]
\end{lemma}

Let $Q\ge0$ be a measurable function of a configuration. It may depend, measurably, also on a time and on a point $(u,\zeta)$; then $Q(\boldz_t)$ in a sum over kept atoms means its value at time $t$ and at point $(t_k,\zeta_k)$ of the kept atom, and $\bar Q$, $\bar Q^{+z}$, $\mathsf X_k$ and $\mathsf Y$ are formed with $Q$ at time $t$ and at point $(u,\zeta)$. Write $\bar Q[\mu]=\E[Q(\beta^\mu)]$ and $\bar Q^{+z}[\mu]=\E[Q(\beta^\mu+\delta_z)]$. For a kept atom $(u,\zeta)$, a later time $t$ and an exponent $\theta$, let $\mu$ be the density $\mu^{\rm mid}$ or $\mu^{\rm low}$ of Appendix~\ref{ap-S:exp}, formed with the function $h$ of the kind, and split it as $\mu=\mu_1+\mathring\mu$, where
\[
\mu_1(y)=\ind\{y<z\}\,e^{\theta h(y(1-u)/(1-t))}\varrho^{\ell}_{0,u;\,t}(y)
\]
is the part of the atoms which were below the kept atom when it arrived ($\ell=\ell_1$ for a middle atom, $\ell=0$ for a low one). Let $\beta'$ and $\beta''$ be independent Poisson processes with the densities $\mu_1$ and $\mathring\mu$, and for an integer $k\ge0$
\[
\mathsf X_k(\theta)=\E\Bigl[Q\bigl(\beta'+\beta''+\delta_z\bigr)\,\ind\{\beta'\ \text{has}\ k\ \text{points}\}\Bigr],\qquad\text{so that}\qquad\sum_{k\ge0}\mathsf X_k(\theta)=\bar Q^{+z}[\mu].
\]
Let $\bar n\ge0$ be an integer, $n_1$ a measurable function of $(u,\zeta)$ with values in $\{0,\dots,\bar n\}$, and let the exponents $\theta,\theta_0,\dots,\theta_{\bar n-1}\ge0$ be measurable functions of $(u,\zeta,t)$. With $n_0=\min\{n(\zeta,r),n_1\}$ put
\begin{equation}\label{ap-E:Y}
\mathsf Y=\sum_{k=n_0}^{n_1-1}e^{-\theta_kr+c^{\ell}_{\theta_k}(u,\zeta)}\,\mathsf X_k(\theta_k)+e^{-\theta r+c^{\ell}_{\theta}(u,\zeta)}\Bigl(\bar Q^{+z}[\mu]-\sum_{k=0}^{n_1-1}\mathsf X_k(\theta)\Bigr),
\end{equation}
where $c^\ell_\theta$ is formed with $h$, and in the last term $\mu$ and $\mathsf X_k$ are taken at the exponent $\theta$.

\begin{proposition}[one kept atom, with the count]\label{ap-P:onecount}
Let $Q$ be such that the means $\bar Q^{+z}[\mu]$ which occur are finite. In both kinds, for every $t<1$, with $\bar t=\min\{t,t_0\}$,
\begin{align*}
\E\Bigl[\sum_{k:\,t_k<\bar t}a^{\rm mid}_k(t)\,\ind_{D_k}\,Q(\boldz_t)\Bigr]
&\le\int_0^{\bar t}\!\!\int_{\ell_1(u)}^{\ell_2(u)}e^{-A_{\ell_1}(0,u)-A_{\ell_2}(u,t)}\ \mathsf Y^{\rm mid}\,\dd\zeta\,\frac{\dd u}{1-u},\\
\E\Bigl[\sum_{k:\,t_k<\bar t}a^{\rm low}_k(t)\,\ind_{D_k}\,Q(\boldz_t)\Bigr]
&\le\int_0^{\bar t}\!\!\int_{0}^{\ell_1(u)}e^{-A_{\ell_1}(u,t)}\ \mathsf Y^{\rm low}\,\dd\zeta\,\frac{\dd u}{1-u},
\end{align*}
where $\mathsf Y^{\rm mid}$ and $\mathsf Y^{\rm low}$ are~\eqref{ap-E:Y} for a middle and for a low atom. Moreover $\mathsf Y\ge0$; the bracket of~\eqref{ap-E:Y} is $\sum_{k\ge n_1}\mathsf X_k(\theta)$; and $\mathsf Y$ does not decrease when $Q$ is replaced by a larger function. For $n_1=0$ and $Q=\Xi$, in the first kind and after division by $1-t$, this is Proposition~\ref{ap-P:one}.
\end{proposition}

The exponents may depend on the later time, because the inequality is proved for each $t$. The terms $\mathsf X_k$ are computed by a formula of the kind of Proposition~\ref{ap-P:mean} (Lemma~\ref{ap-L:countchar}).

\subsubsection{The first bracket}

On $\{\sigma_c>t\}$ every atom so far has a margin above $-c$; for the atoms below the hyperbola these are the events $D_k$ of the second kind. Lemma~\ref{ap-L:kept} holds for any events, so
\[
\E\Bigl[\int_0^{\sigma_c}\Xi_t\,\dd t\Bigr]\ \le\ \int_0^1\E\bigl[a_0(t)\,\Xi_t\bigr]\dd t+\int_0^1\E\Bigl[\sum_{k:\,t_k<t}\bigl(a^{\rm mid}_k(t)+a^{\rm low}_k(t)\bigr)\ind_{D_k}\,\Xi_t\Bigr]\dd t ,
\]
and the five parts of the right side are estimated as in Appendix~\ref{ap-five}.

\begin{theorem}[the first bracket]\label{ap-T:first}
Let $c>0$, and let $t_0$, $t_1$, the levels and the four parameters be as in Theorem~\ref{T:five}. Then
\[
\E\Bigl[\int_0^{\sigma_c}\Xi_t\,\dd t\Bigr]\ \le\ {\rm R}^*_1+{\rm R}_2+{\rm K}'_1+{\rm K}'_2+e^{c}\,{\rm D}'_3 ,
\]
where ${\rm R}^*_1$ and ${\rm R}_2$ are as in Theorem~\ref{T:five}; ${\rm K}'_1$ is the integral over $t\le t_1$ of the sum of the two right sides of Proposition~\ref{ap-P:onecount} divided by $1-t$, in the second kind with $Q=\Xi$; ${\rm K}'_2$ is the right side of Proposition~\ref{ap-P:K2} in the second kind; and ${\rm D}'_3$ is the number of Proposition~\ref{ap-P:D3}.
\end{theorem}

\subsubsection{The second bracket}

Since $\Xi^c\ge0$, the second mean of Theorem~\ref{T:cap} is at most $\int_0^1\E[\Xi^c_t;\rho_L>t]\,\dd t$, which is $\Delta(L)$ with $\Xi^c$ in the place of $\Xi$. The proof of Theorem~\ref{T:five} uses of the gain per unit time only that it is a nonnegative function of the configuration, except at the late times, where an upper bound of it is used.

The mean of $\Xi^c$ under a Poisson law is not given by Proposition~\ref{ap-P:mean}, because $\Xi^c$ is the positive part of a difference of two integrals. It is estimated by functions of the kind of $\Xi$.

\begin{lemma}[the two sides]\label{ap-L:twosides}
Let $c\ge0$ and let $\boldz$ be a configuration with $\sum_{z\in\boldz}g(z)<\infty$. Put $P=\int_0^2(d_\boldz(w)+c)^+\dd w$ and $P'=\int_2^\infty(d_\boldz(w)+c)^-\dd w$. Then $P\,P'=0$ and
\[
\Xi^c(\boldz)=(P-2c)^++(P'-2c)^+ .
\]
Consequently, for measurable functions $\varpi_1\ge0$ on $(0,2)$ and $\varpi_2\ge0$ on $(2,\infty)$ which do not depend on $\boldz$, each with an integral at most $1$,
\[
\Xi^c(\boldz)\ \le\ \Xi^{c;\varpi_1,\varpi_2}(\boldz):=\int_0^2\bigl(d_\boldz(w)+c-2c\,\varpi_1(w)\bigr)^+\dd w+\int_2^\infty\bigl(d_\boldz(w)+c+2c\,\varpi_2(w)\bigr)^-\dd w ,
\]
and $\Xi^{c;\varpi_1,\varpi_2}(\boldz)\le P_c(\boldz)\le\Xi(\boldz)+2c$.
\end{lemma}

The mean of $\Xi^{c;\varpi_1,\varpi_2}$ under a Poisson law is given by Proposition~\ref{ap-P:mean} with the constant of the margin at $w$ increased by $c-2c\,\varpi_1(w)$ for $w<2$ and by $c+2c\,\varpi_2(w)$ for $w>2$. In the evaluation the two functions are ramps: for slopes $r_1,r_2\ge c$,
\[
2c\,\varpi_1(w)=\bigl(H_1-r_1(2-w)\bigr)^+,\qquad2c\,\varpi_2(w)=\bigl(H_2-r_2(w-2)\bigr)^+,\qquad H_i=2\sqrt{c\,r_i},
\]
each of which has the integral $2c$. If $d_\boldz+c$ were a line of slope $r_1$ on $(0,2)$ which vanishes below $2$, the first term of $\Xi^{c;\varpi_1,\varpi_2}$ would be equal to $(P-2c)^+$; the slopes are chosen accordingly, from a finite list.

\begin{theorem}[the second bracket]\label{ap-T:second}
Let $L$, $t_0$, $t_1$, the levels and the four parameters be as in Theorem~\ref{T:five}, and $c\ge0$. Let $Q$ be a function of the configuration, of a time and of a point $(u,\zeta)$, and $Q_0$ a function of the configuration and of a time. Let each of them be, on each set of a partition of the range of its times and points into countably many measurable sets, one of the functions $\Xi^{c;\varpi_1,\varpi_2}$ of Lemma~\ref{ap-L:twosides}. Then
\[
\int_0^1\E\bigl[\Xi^c_t;\rho_L>t\bigr]\,\dd t\ \le\ {\rm R}^{c}_1+\tilde{\rm R}_2+{\rm K}^{c}_1+{\rm K}^*_2+{\rm D}_3 ,
\]
where $\tilde{\rm R}_2$, ${\rm K}^*_2$ and ${\rm D}_3$ are the terms of Theorem~\ref{T:five} for these parameters;
\[
{\rm R}^{c}_1=\int_0^{t_1}e^{-A_{\ell_2}(0,t)}\ \bar Q_0\bigl[\varrho^{\ell_2}_{0,t;\,t}\bigr]\,\frac{\dd t}{1-t};
\]
and ${\rm K}^{c}_1$ is the integral over $t\le t_1$ of the sum of the two right sides of Proposition~\ref{ap-P:onecount} divided by $1-t$, in the first kind with this $Q$.
\end{theorem}

\begin{theorem}[the two brackets]\label{ap-T:brackets}
Under the conditions of Theorems~\ref{T:five} and~\ref{T:cap}, with the times $t_0$, $t_1$, the levels and the exponents chosen separately for each of the two means,
\[
V\ \ge\ \frac73-\Bigl({\rm R}^*_1+{\rm R}_2+{\rm K}'_1+{\rm K}'_2+e^{c}\,{\rm D}'_3\Bigr)-\Bigl({\rm R}^{c}_1+\tilde{\rm R}_2+{\rm K}^{c}_1+{\rm K}^*_2+{\rm D}_3\Bigr).
\]
The first bracket is an upper estimate of the first mean of Theorem~\ref{T:cap}: its terms are those of Theorem~\ref{T:five} with the event that the kept atom is not guarded replaced by the event that its margin exceeds $-c$, and with the number of the atoms below the kept atom taken into account (Appendix~\ref{ap-cap}). The second bracket is an upper estimate of the second mean: its terms are those of Theorem~\ref{T:five} with $\Xi^c$ in the place of $\Xi$ for the times before $t_1$.
\end{theorem}
\begin{proof}
Theorem~\ref{ap-T:brackets} is Theorem~\ref{T:cap} with Theorems~\ref{ap-T:first} and~\ref{ap-T:second}. At a point $(u,\zeta)$ and a time $t$ one function $Q$ is used for all the terms of~\eqref{ap-E:Y}: Lemma~\ref{ap-L:twosides} is applied under the mean on the left side of Proposition~\ref{ap-P:onecount}, before the count. Some of the terms of~\eqref{ap-E:Y} are subtracted, so the means $\mathsf X_k$ cannot be replaced by upper estimates one at a time.
\end{proof}
A simulation with $L=2.2202$ and the times up to $1-e^{-4}$ indicates the sizes: $\Delta(L)$ is about $0.050$; the two means of Theorem~\ref{T:cap} together are about $0.033$ for $c=0.3$, and the second of them is at most about $0.001$. The two brackets of Section~\ref{S87} sum to $0.058$. At three points where the mean of $\Xi^c$ was simulated, the mean of the function with two ramps was between $1.3$ and $2.5$ times as large.

\subsubsection{The identity for the loss and the cap}

\begin{proof}[Proof of {\rm\eqref{eq:exact}}]
In the proof of Proposition~\ref{P:cmp}, $V_T-V_0=I_1+I_2+\ind\{\tau\le T\}\,d_\tau(x_\tau)$ on every path, and the means of $I_1+I_2$ and of $I_3=\sum_{t_i\le S}d_i^-$ satisfy $\E[I_1+I_2]=\E[I_3]-\E\bigl[\int_0^S\Xi_u\,\dd u\bigr]$, by~\eqref{ap-E:rate}. The sum $I_3$ is over the atoms up to $S=\tau\wedge T$, the selected one included, and $d_\tau^-+d_\tau=d_\tau^+$.
\end{proof}

\begin{proof}[Proof of {\rm Lemma~\ref{ap-L:decomp}}]
For real $x$ and $c\ge0$,
\[
x^+=\min\{x^-,c\}+(x+c)^+-c,\qquad x^-=\min\{x^-,c\}+(x+c)^- .
\]
The first: for $x\ge0$ the right side is $0+(x+c)-c$; for $-c\le x<0$ it is $-x+(x+c)-c=0$; for $x<-c$ it is $c+0-c=0$. The second: for $x\ge0$ both sides are $0$, and for $x<0$ it is $x^-=\min\{x^-,c\}+(x^--c)^+$. Put $x=d_\boldz(w)$ and integrate the first over $0<w<2$ and the second over $w>2$. The three integrals are finite, by the bounds of~\eqref{ap-E:xibound} for a configuration. The last statement follows, with $F_c\ge0$.
\end{proof}

\begin{lemma}\label{ap-L:sigma}
For $c>0$, almost surely finitely many atoms with a negative margin arrive before any time $T<1$; hence $\sigma_c$ is a stopping rule.
\end{lemma}
\begin{proof}
By $d_t(x)\ge(1-t)x-\Wc{t-}$ the set of the scores with a negative margin at time $t$ has a length at most $\Wc{t-}/(1-t)$, so by Lemma~\ref{ap-L:comp} the mean number of these atoms up to $T$ is at most $\E\bigl[\int_0^T\Wc{t-}/(1-t)\,\dd t\bigr]<\infty$. Whether an atom has a margin at most $-c$ is determined by the atoms up to its time.
\end{proof}

\begin{proof}[Proof of {\rm Proposition~\ref{ap-P:every}}]
Let $S=\tau\wedge T$ and $I_4=\sum_{t_i\le S}\min\{d_i^-,c\}$. In~\eqref{eq:exact} the two last terms are the mean of
\[
\sum_{i\ \text{rejected}}d_i^-+\ind\{\tau\le T\}d_\tau^+\ \ge\ \sum_{i\ \text{rejected}}\min\{d_i^-,c\}\ \ge\ I_4-c .
\]
By Lemma~\ref{ap-L:comp} with $H(t,x)=\ind\{t\le S\}\min\{d_t(x)^-,c\}$, $\E[I_4]=\E\bigl[\int_0^SF_c(\boldz_u)\,\frac{\dd u}{1-u}\bigr]$. Hence
\[
\E[R_{\tau^T}]\ge\frac73-c-\E\bigl[\int_0^S(\Xi_u-F_c(\boldz_u)/(1-u))\,\dd u\bigr] ,
\]
and the integrand is at most $\Xi^c_u$.
\end{proof}

\begin{proof}[Proof of {\rm Proposition~\ref{ap-P:cut}}]
Put $\tilde\tau=\tau\wedge\sigma_c$ and $\mathcal E=\{\sigma_c<\tau,\ \sigma_c\le T\}$, an event of $\mathcal F_{\sigma_c}$. Let $V_T$ and $\tilde V_T$ be the variables of the proof of Proposition~\ref{P:cmp} for $\tau$ and $\tilde\tau$. Outside $\mathcal E$ either $\tau\le\sigma_c$, and the two rules coincide, or $T<\sigma_c<\tau$, and neither has stopped by $T$; so $V_T=\tilde V_T$. On $\mathcal E$, by the identity on a path for both rules, with $S=\tau\wedge T$,
\[
V_T-\tilde V_T=\int_{\sigma_c}^S\frac{D_u}{1-u}\,\dd u+\sum_{i:\,\sigma_c<t_i\le S}g\bigl((1-t_i)x_i\bigr)+\ind\{\tau\le T\}\,d_\tau-d_{\sigma_c},
\]
where $d_{\sigma_c}\le-c$ is the margin of the atom at $\sigma_c$. As in the proofs of Propositions~\ref{P:cmp} and~\ref{ap-P:every}, with Lemma~\ref{ap-L:comp} for functions which vanish outside $\mathcal E$ and before $\sigma_c$, the mean on $\mathcal E$ of the first two terms is $\E[I'_3-\int_{\sigma_c}^S\Xi_u\,\dd u;\mathcal E]$ with $I'_3=\sum_{\sigma_c<t_i\le S}d_i^-$; $I'_3+\ind\{\tau\le T\}d_\tau\ge I_5-c$ with $I_5=\sum_{\sigma_c<t_i\le S}\min\{d_i^-,c\}$; and $\E[I_5;\mathcal E]=\E[\int_{\sigma_c}^SF_c(\boldz_u)\frac{\dd u}{1-u};\mathcal E]$. Hence
\[
\E\bigl[V_T-\tilde V_T;\mathcal E\bigr]\ge\E\Bigl[-\int_{\sigma_c}^S\Bigl(\Xi_u-\frac{F_c(\boldz_u)}{1-u}\Bigr)\dd u-c+c;\ \mathcal E\Bigr]\ge-\E\Bigl[\int_{\sigma_c}^S\Xi^c_u\,\dd u;\ \mathcal E\Bigr],
\]
and $\E[R_{\tau^T}]=\E[V_T]$, $\E[R_{\tilde\tau^T}]=\E[\tilde V_T]$.
\end{proof}

\begin{proof}[Proof of {\rm Lemma~\ref{ap-L:guardmargin}}]
Let $\psi(y)=g(y)-e^{-y}$. On $(0,2]$, $\psi(y)=1-\frac13y-e^{-y}$ vanishes at $0$ and has the derivative $e^{-y}-\frac13$, so it increases up to $\log3$ and decreases from there, and $\psi(2)=\frac13-e^{-2}>0$; for $y>2$, $\psi\ge0$ means $e^{y}\ge\frac34y^2$, which holds at $2$ and whose two sides have the derivatives $e^{y}\ge\frac32y$. So $\psi\ge0$. Let the atom arrive with the rescaled score $w\le2$ and find the configuration $\boldz$. By the guard, $1+N_\boldz(w)+w<L+\sum_{z\in\boldz}e^{-z}+e^{-w}$, so
\[
d_\boldz(w)<L-\frac73-\sum_{z\in\boldz}\psi(z)-\psi(w)\le L-\frac73-\psi(w).
\]
\emph{Let $w\ge\frac12$.} On $[\frac12,2]$, $\psi\ge\min\{\psi\bigl(\frac12\bigr),\psi(2)\}=\psi(2)$, because $\psi\bigl(\frac12\bigr)=\frac56-e^{-1/2}>0.2268$ and $\psi(2)<0.1981$. Hence $d_\boldz(w)<-\bigl(\frac73-L+\frac13-e^{-2}\bigr)\le-c_L$.

\emph{Let $w<\frac12$.} Since $g(y)=1-\frac13y$ for $y\le2$,
\[
-d_\boldz(w)=\frac{7-4w}{3}+\sum_{y\ge w}g(y)-\sum_{y<w}\frac y3,
\]
the sums being over the points of $\boldz$. The guard says
\[
\sum_{y<w}(1-e^{-y})<L-1-w+e^{-w}+\sum_{y\ge w}e^{-y}\le L+\sum_{y\ge w}e^{-y} .
\]
The function $y/(1-e^{-y})$ is increasing, so for $0<y<\frac12$, $\frac13y\le\kappa_0(1-e^{-y})$ with $\kappa_0=\frac16/(1-e^{-1/2})<0.4236$. Hence $\sum_{y<w}\frac13y<\kappa_0L+\sum_{y\ge w}g(y)$, and $-d_\boldz(w)>\frac53-\kappa_0L$. So $d_\boldz(w)<-c_L$ in this case as well. The number $\frac53-\kappa_0L$ is the larger of the two when $L(1-\kappa_0)\ge1-e^{-2}$, which holds for $L\ge1.5002$.
\end{proof}

\begin{proof}[Proof of {\rm Theorem~\ref{T:cap}}]
By Lemma~\ref{ap-L:guardmargin} an $L$-guarded atom has a margin less than $-c_L\le-c$, so $\sigma_c\le\rho_L$. Let $\varepsilon>0$, let $\tau$ be a rule with $\E[R_\tau]\le V+\varepsilon$, $\tau_1=\tau\wedge\rho_L$ and $\tau_2=\tau_1\wedge\sigma_c$. By Proposition~\ref{P:guard}, $\E[R_{\tau_1}]\le V+\varepsilon$. By Proposition~\ref{ap-P:cut} for $\tau_1$, which stops not later than $\rho_L$, and by Proposition~\ref{P:cmp} for $\tau_2$, which stops not later than $\sigma_c$, for every $T<1$
\[
\frac73\le\E\bigl[R_{\tau_2^T}\bigr]+\E\Bigl[\int_0^{\sigma_c}\Xi_t\,\dd t\Bigr]\le\E\bigl[R_{\tau_1^T}\bigr]+\E\Bigl[\int_{\sigma_c}^{\rho_L}\Xi^c_t\,\dd t\Bigr]+\E\Bigl[\int_0^{\sigma_c}\Xi_t\,\dd t\Bigr] .
\]
As $T\to1$, $\E[R_{\tau_1^T}]\to\E[R_{\tau_1}]\le V+\varepsilon$, as in the proof of Theorem~\ref{T:Delta}. Since $\varepsilon>0$ is arbitrary, the theorem follows.
\end{proof}

\subsubsection{The count}

\begin{proof}[Proof of {\rm Lemma~\ref{ap-L:count}}]
$U$ is the sum of $h(y)$ over the points $y<\zeta$, each term in $(0,\bar h)$, plus a sum of nonpositive terms. If $U\ge r>0$, then $N_\boldz(\zeta)\ge1$ and $\bar h\,N_\boldz(\zeta)>r$, so the integer $N_\boldz(\zeta)$ is at least $n(\zeta,r)$. If $U<r$ the left side of the claim is $0$. Otherwise $N_\boldz(\zeta)\ge n_0$; if $N_\boldz(\zeta)\ge n_1$ the last term is at least $1$, and if not, the term $k=N_\boldz(\zeta)$ of the sum is at least $1$.
\end{proof}

\begin{proof}[Proof of {\rm Proposition~\ref{ap-P:onecount}}]
We follow the proof of Proposition~\ref{ap-P:one} for a middle atom $x=(u,\zeta/(1-u))$, with $Q(\boldz_t)$ in the place of $\Xi(\boldz_t)$ and with the function $h$ and the number $r$ of the kind. In Lemma~\ref{ap-L:mecke} the function $F(x,\cdot)$ may depend on point $x$ in any measurable way, so $Q$ may be taken at point $x$. In the second kind the function $h'_\zeta$ is bounded and integrable as well, $\int_0^\infty|h'_\zeta|\le\zeta+\int_0^\infty g=\zeta+2$, and the density of the rescaled scores is bounded, so Lemma~\ref{ap-L:tilt} applies. In the place of $\ind\{U\ge r\}\le e^{\theta(U-r)}$ we use Lemma~\ref{ap-L:count} for the configuration $\boldz_u$: with $\ind_B=\ind\{\Pi(B_1)=0\}\ind\{\Pi(B_2)=0\}$ and $U=\sum_{z\in\boldz_u}h(z)$,
\begin{align*}
\E\bigl[F(x,\Pi+\delta_x)\bigr]&\le\sum_{k=n_0}^{n_1-1}e^{-\theta_kr}\,\E\Bigl[\ind_B\,e^{\theta_kU}\,\ind\{N_{\boldz_u}(\zeta)=k\}\,Q(\boldz_t+\delta_z)\Bigr]\\
&\quad+e^{-\theta r}\,\E\Bigl[\ind_B\,e^{\theta U}\,\ind\{N_{\boldz_u}(\zeta)\ge n_1\}\,Q(\boldz_t+\delta_z)\Bigr].
\end{align*}
Fix an exponent $\theta'$ and $k$. Let $A_\zeta$ be the set of the points of $A$ whose rescaled score at time $u$ is below $\zeta$. On the event of $\ind_B$, $N_{\boldz_u}(\zeta)$ is the number of the atoms in $A_\zeta$. Under the changed law of Lemma~\ref{ap-L:tilt} the atoms in $A_\zeta$ and those in $(A\setminus A_\zeta)\cup A'$ are independent Poisson processes; their configurations at time $t$ have the densities $\mu_1$ and $\mathring\mu$ for the exponent $\theta'$, and the first has $k$ points if and only if $A_\zeta$ contains $k$ atoms. Hence
\[
\E\Bigl[\ind_B\,e^{\theta'U}\,\ind\{N_{\boldz_u}(\zeta)=k\}\,Q(\boldz_t+\delta_z)\Bigr]=e^{-A_{\ell_1}(0,u)-A_{\ell_2}(u,t)+c^{\ell_1}_{\theta'}(u,\zeta)}\ \mathsf X_k(\theta').
\]
This gives the terms of the sum. For the last term, $\ind\{\mathcal N\ge n_1\}=1-\sum_{k<n_1}\ind\{\mathcal N=k\}$; the mean without the indicator is $e^{-A_{\ell_1}(0,u)-A_{\ell_2}(u,t)+c^{\ell_1}_\theta}\,\bar Q^{+z}[\mu]$, as in the proof of Proposition~\ref{ap-P:one}; it is finite, and the subtracted means are given by the last display. The low atoms are treated in the same way.

Since $\beta'+\beta''$ is a Poisson process with the density $\mu$, $\sum_{k\ge0}\mathsf X_k(\theta)=\bar Q^{+z}[\mu]$, so the bracket of~\eqref{ap-E:Y} is $\sum_{k\ge n_1}\mathsf X_k(\theta)\ge0$. Every $\mathsf X_k$ is the integral of $Q$ against a nonnegative measure which does not depend on $Q$, and all the coefficients are positive; so $\mathsf Y$ does not decrease when $Q$ is replaced by a larger function.
\end{proof}

\subsubsection{The two brackets}

\begin{proof}[Proof of {\rm Theorem~\ref{ap-T:first}}]
The inequality before the theorem is Lemma~\ref{ap-L:kept} for the events $D_k$ of the second kind, because $\{\sigma_c>t\}$ is contained in every $D_k$ with $t_k<t$. Its first integral is ${\rm R}^*_1$ for $t\le t_1$ and at most ${\rm R}_2$ for $t>t_1$ (Propositions~\ref{ap-P:reg} and~\ref{ap-P:R2}; no event is involved). In the second integral the kept atoms with $t_k<t_0$ give at most ${\rm K}'_1$ for $t\le t_1$ (Proposition~\ref{ap-P:onecount} with $Q=\Xi$, divided by $1-t$ and integrated) and at most ${\rm K}'_2$ for $t>t_1$ (Proposition~\ref{ap-P:K2}, second kind); the kept atoms with $t_k\ge t_0$ give at most $e^{c}{\rm D}'_3$ (Proposition~\ref{ap-P:D3}, second kind).
\end{proof}

\begin{proof}[Proof of {\rm Lemma~\ref{ap-L:twosides}}]
By Lemma~\ref{ap-L:decomp}, $\Xi^c(\boldz)=(P+P'-2c)^+$, with $P$ and $P'$ nonnegative and finite. The margin $d_\boldz(w)=1+N_\boldz(w)+w-\frac73-\sum g-g(w)$ does not decrease in $w$. If $P>0$, then $d_\boldz+c>0$ at some $w<2$, hence at every larger $w$, and $P'=0$. So $P\,P'=0$, and $(P+P'-2c)^+=(P-2c)^++(P'-2c)^+$. Since $2c\int_0^2\varpi_1\le2c$ and $x^+-a\le(x-a)^+$ for $a\ge0$,
\[
P-2c\le\int_0^2\Bigl(\bigl(d_\boldz(w)+c\bigr)^+-2c\,\varpi_1(w)\Bigr)\dd w\le\int_0^2\bigl(d_\boldz(w)+c-2c\,\varpi_1(w)\bigr)^+\dd w,
\]
and the right side is nonnegative. In the same way
\[
P'-2c\le\int_2^\infty((d_\boldz+c)^--2c\varpi_2)\le\int_2^\infty(-d_\boldz-c-2c\varpi_2)^+ ,
\]
and $(-x)^+=x^-$. For the last statement, $(d_\boldz+c-2c\varpi_1)^+\le(d_\boldz+c)^+$ and $(d_\boldz+c+2c\varpi_2)^-\le(d_\boldz+c)^-$.
\end{proof}

\begin{proof}[Proof of {\rm Theorem~\ref{ap-T:second}}]
By Lemma~\ref{ap-L:kept} for the events of the first kind, and since $\Xi^c\ge0$,
\[
\int_0^1\E\bigl[\Xi^c_t;\rho_L>t\bigr]\dd t\le\int_0^1\E\Bigl[\Xi^c_t\Bigl(a_0(t)+\sum_{k:\,t_k<t}\bigl(a^{\rm mid}_k(t)+a^{\rm low}_k(t)\bigr)\ind_{D_k}\Bigr)\Bigr]\dd t .
\]
\emph{The times $t\le t_1$.} By Lemma~\ref{ap-L:twosides}, $\Xi^c(\boldz_t)\le Q_0(\boldz_t)$ with $Q_0$ at time $t$, and, for every kept atom $k$, $\Xi^c(\boldz_t)\le Q(\boldz_t)$ with $Q$ at time $t$ and at point $(t_k,\zeta_k)$. Both functions are jointly measurable, each being one of countably many measurable functions on each set of a measurable partition. For $a_0$, the proof of Proposition~\ref{ap-P:reg} uses of $\Xi$ only that it is a nonnegative measurable function of the configuration, and with $Q_0$ it gives the integrand of ${\rm R}^c_1$. For the kept atoms with $t_k<t_0$ the inequality is used under the mean, term by term, and Proposition~\ref{ap-P:onecount} applies to $Q$, whose means are finite because $Q\le\Xi+2c$; this gives ${\rm K}^c_1$.

\emph{All the other parts.} Here $\Xi^c\le\Xi$, and each part is at most the same part for $\Xi$, which the proof of Theorem~\ref{T:five} bounds by $\tilde{\rm R}_2$, ${\rm K}^*_2$ and ${\rm D}_3$.
\end{proof}

\subsection{The terms with the count as integrals}\label{ap-count}

The terms $\mathsf X_k$ of~\eqref{ap-E:Y} are computed by the formula of Proposition~\ref{ap-P:mean}, with one factor changed. We state it for a function $Q$ of the kind of $\Xi$ with shifted constants,
\[
Q(\boldz)=\int_0^2\bigl(d_\boldz(w)+\mathsf v(w)\bigr)^+\dd w+\int_2^\infty\bigl(d_\boldz(w)+\mathsf v(w)\bigr)^-\dd w,
\]
where $\mathsf v$ is a bounded measurable function: $\mathsf v=0$ for $\Xi$, and $\mathsf v=c-2c\varpi_1$ on $(0,2)$, $\mathsf v=c+2c\varpi_2$ on $(2,\infty)$ for the function of Lemma~\ref{ap-L:twosides}.

\begin{lemma}[the count in the characteristic function]\label{ap-L:countchar}
Let $\mu^{\rm o},\mu^{\rm n}\ge0$ be bounded densities on $(0,\infty)$, $0<{\mathsf s}\le1$, $0<\zeta\le2$, $z=\zeta{\mathsf s}$ and $\theta\ge0$; let $h$ be the function of one of the two kinds at $\zeta$; let $\beta^{\rm o}$ and $\beta^{\rm n}$ be independent Poisson processes with these densities, $\boldz$ the configuration which consists of the points ${\mathsf s} y$, $y\in\beta^{\rm o}$, of the points of $\beta^{\rm n}$ and of $z$. Let $\mathcal N$ be the number of the points of $\beta^{\rm o}$ below $\zeta$, $m_0=\int_0^\zeta\mu^{\rm o}$, $k\ge0$ an integer, and
\[
W=\exp\Bigl(\theta\sum_{y\in\beta^{\rm o}}h(y)\Bigr)\ind\{\mathcal N=k\},\qquad Z_w=d_\boldz(w)+\mathsf v(w),\qquad\mathfrak k(w)=c(w)+\mathsf v(w)+f_w(z).
\]
Here $c(w)$ is the constant of {\rm Proposition~\ref{ap-P:mean}}. Then, for $w>0$ and real $\alpha$, with $0^0=1$,
\begin{multline*}
\varphi_k(\alpha):=\E\bigl[W\,e^{i\alpha Z_w}\bigr]=e^{i\alpha\,\mathfrak k(w)}\,\frac{e^{-m_0}}{k!}\Bigl(\int_0^\zeta e^{\theta h(y)+i\alpha f_w({\mathsf s} y)}\mu^{\rm o}(y)\,\dd y\Bigr)^k\\
\times\exp\Bigl(\int_\zeta^\infty\bigl(e^{\theta h(y)+i\alpha f_w({\mathsf s} y)}-1\bigr)\mu^{\rm o}(y)\,\dd y+\int_0^\infty\bigl(e^{i\alpha f_w}-1\bigr)\mu^{\rm n}\Bigr),
\end{multline*}
$\E[W(1+|Z_w|)]<\infty$, and
\[
\E\bigl[W\,(Z_w)_\pm\bigr]=\pm\frac12\,\E[WZ_w]+\frac1\pi\int_0^\infty\frac{\varphi_k(0)-\frac12\bigl(\varphi_k(\alpha)+\varphi_k(-\alpha)\bigr)}{\alpha^2}\,\dd\alpha,\qquad\E[WZ_w]=-i\,\varphi_k'(0).
\]
With $\mu^{\rm o}=\varrho^{\ell}_{0,u;\,u}$ and $\mu^{\rm n}=\varrho^{\ell'}_{u,t;\,t}$, where $(\ell,\ell')$ is $(\ell_1,\ell_2)$ for a middle atom and $(0,\ell_1)$ for a low one, and with ${\mathsf s}=(1-t)/(1-u)$,
\[
e^{c^{\ell}_\theta(u,\zeta)}\,\mathsf X_k(\theta)=\int_0^2\E\bigl[WZ_w^+\bigr]\dd w+\int_2^\infty\E\bigl[WZ_w^-\bigr]\dd w .
\]
\end{lemma}
\begin{proof}
The restrictions of $\beta^{\rm o}$ to $(0,\zeta)$ and to $[\zeta,\infty)$ and the process $\beta^{\rm n}$ are independent Poisson processes; the exponent of $W$ and $Z_w-\mathfrak k(w)$ are sums over their points, so $We^{i\alpha Z_w}$ is $e^{i\alpha\mathfrak k}$ times a product of three independent factors. For the third, Lemma~\ref{ap-L:campbell} with $\omega=i\alpha$ gives the last integral. For the second, Lemma~\ref{ap-L:tilt} with the real function $\theta h$ on $[\zeta,\infty)$, applied to the positive and the negative parts of the real and of the imaginary part of the bounded factor $\exp(i\alpha\sum f_w({\mathsf s} y))$, and then Lemma~\ref{ap-L:campbell} with $\omega=i\alpha$ under the density $e^{\theta h}\mu^{\rm o}$, give the exponential of $\int_\zeta^\infty(e^{\theta h}-1)\mu^{\rm o}+\int_\zeta^\infty(e^{i\alpha f_w({\mathsf s}\,\cdot)}-1)\,e^{\theta h}\mu^{\rm o}$, which is the first integral in the exponent. The integrals converge absolutely because the functions in the exponents have real parts at most $0$ on $[\zeta,\infty)$ and are bounded by $(\theta+|\alpha|)$ times $g({\mathsf s} y)+\ind\{{\mathsf s} y<w\}$, resp.\ $|\alpha|(g+\ind\{\cdot<w\})$, which are integrable against bounded densities. For the first: $\mathcal N$ is a Poisson variable with the mean $m_0$, and for $m_0>0$, given $\mathcal N=k$ the points are $k$ independent points with the density $\mu^{\rm o}/m_0$ on $(0,\zeta)$ (for $m_0=0$, $\mathcal N=0$ almost surely); so the mean of the product of $e^{\theta h(y)+i\alpha f_w({\mathsf s} y)}$ over them, on $\{\mathcal N=k\}$, is $\frac{e^{-m_0}}{k!}(\int_0^\zeta e^{\theta h+i\alpha f_w({\mathsf s}\,\cdot)}\mu^{\rm o})^k$.

$0\le W\le e^{\theta k}$, because $h\le1$ below $\zeta$ and $h\le0$ elsewhere; $|Z_w|$ has a finite mean, the densities being bounded and $g$ integrable. So $\E[W(1+|Z_w|)]<\infty$. For real $x$, $|x|=\frac2\pi\int_0^\infty(1-\cos\alpha x)\,\alpha^{-2}\dd\alpha$; multiply by $W\ge0$, take the mean and use Tonelli's theorem: $\E[W|Z_w|]=\frac2\pi\int_0^\infty(\varphi_k(0)-{\rm Re}\,\varphi_k(\alpha))\,\alpha^{-2}\dd\alpha$, and ${\rm Re}\,\varphi_k(\alpha)=\frac12(\varphi_k(\alpha)+\varphi_k(-\alpha))$ because $W$ is real. Then $x_\pm=\frac12(|x|\pm x)$.

For the last statement, in the proof of Proposition~\ref{ap-P:onecount} the mean of $\ind_B\,e^{\theta U}\ind\{\mathcal N=k\}Q(\boldz_t+\delta_z)$, divided by the probability of the event of $\ind_B$, is the mean of $W\,Q(\boldz)$ in the present setting: the atoms before $u$ at or above the level have the rescaled scores $\beta^{\rm o}$ at time $u$ and ${\mathsf s}\,\beta^{\rm o}$ at time $t$, and the atoms between $u$ and $t$ give $\beta^{\rm n}$. That mean is also $e^{c^\ell_\theta}\mathsf X_k(\theta)$, and Tonelli's theorem in $w$ gives the formula.
\end{proof}

\subsection{The discrete-time version}\label{ap-disc}
The proof of Theorem~\ref{T:disc} follows the steps of the Poisson case with sums in the place of integrals: a lower bound for the loss of continuing (Lemma~\ref{ap-L:dcont}), stopping at the guard (Lemma~\ref{ap-L:dguard}), and the comparison with the reference rule step by step.

We use the notation of Theorem~\ref{T:disc}. Put $C_n=q_n(X_n)$, so that $d_n\equiv0$ and $\Xi_n=0$; with this convention \eqref{eq:rec} holds for $k=1,\dots,n$, and $C_0=A_0=J$. Write $\xi_k(x)=d_k(x)^+$ for $x\le a_k$ and $\xi_k(x)=d_k(x)^-$ for $x>a_k$, so that $\Xi_k=\int_0^1\xi_k(x)\,\dd x$; both are determined by $\mathcal F_{k-1}$. Let $\mathsf G_k\subset[0,a_k]$ be the set of scores $x$ for which $q_k(x)<L_{n-k}+\Gamma_{k-}+(1-x)^{n-k}$, $1\le k\le n-1$, and $\mathsf G_n=\emptyset$; it is determined by $\mathcal F_{k-1}$, and $\rho$ is the first $k$ with $X_k\in \mathsf G_k$. Given $\mathcal F_k$, the observations after $k$ are i.i.d.\ uniform and independent of $\mathcal F_k$; in particular the rank of $X_k$ among all $n$ values, $1+\#\{i<k:X_i<X_k\}+\#\{j>k:X_j<X_k\}$, has the conditional mean $q_k(X_k)$.

\begin{lemma}\label{ap-L:dcont}
Let $1\le k\le n-1$, let $\sigma$ be a rule and $A\in\mathcal F_k$ an event on which $\sigma>k$. Then $\E[R_\sigma;A]\ge\E[v_{n-k}+\Gamma_k;A]$, where $\Gamma_k=\sum_{i\le k}(1-X_i)^{n-k}$.
\end{lemma}
\begin{proof}
On $A$ the rank is $R_\sigma=R'+\#\{i\le k:X_i<X_\sigma\}$, with $R'$ the rank of $X_\sigma$ among $X_{k+1},\dots,X_n$. Given $\mathcal F_k$, the rule $\sigma$ restricted to $A$ is a stopping rule for the $n-k$ observations after $k$ which uses in addition the independent information $\mathcal F_k$; it is a mixture of stopping rules for these observations, so $\E[R';A]\ge v_{n-k}\P[A]$. An index $i\le k$ is counted whenever $X_i<\min_{j>k}X_j$, and the conditional probability of this event given $\mathcal F_k$ is $(1-X_i)^{n-k}$. Summing over $i\le k$ gives the second term.
\end{proof}

\begin{lemma}\label{ap-L:dguard}
For every rule $\sigma$, $\E[R_{\sigma\wedge\rho}]\le\E[R_\sigma]$.
\end{lemma}
\begin{proof}
The two rules select the same observation on $\{\sigma\le\rho\}$. On $\{\rho=k<\sigma\}\in\mathcal F_k$ we have $k\le n-1$, and Lemma~\ref{ap-L:dcont} gives $\E[R_\sigma;\rho=k<\sigma]\ge\E[L_{n-k}+\Gamma_k;\rho=k<\sigma]$. Since $X_k\in \mathsf G_k$ on this event, $L_{n-k}+\Gamma_{k-}+(1-X_k)^{n-k}=L_{n-k}+\Gamma_k>q_k(X_k)$. The rule $\sigma\wedge\rho$ stops at $k$ on this event, and its rank there has the conditional mean $q_k(X_k)$ given $\mathcal F_k$. Hence $\E[R_\sigma;\rho=k<\sigma]\ge\E[R_{\sigma\wedge\rho};\rho=k<\sigma]$. Summing over $k$ proves the lemma.
\end{proof}

\begin{proof}[Proof of {\rm Theorem~\ref{T:disc}}]
By Lemma~\ref{ap-L:dguard} it is enough to show $\E[R_\sigma]\ge J-\Delta_n(L)$ for every rule $\sigma\le\rho$. For $0\le k\le n$ let $M_k=C_k$ on $\{\sigma>k\}$ and $M_k=q_\sigma(X_\sigma)$ on $\{\sigma\le k\}$. Then $M_0=J$, and $\E[M_n]=\E[q_\sigma(X_\sigma)]=\E[R_\sigma]$. On $\{\sigma\ge k\}\in\mathcal F_{k-1}$, by the definition of the margin, $q_k(X_k)=C_k+d_k(X_k)$, so that
\[
M_k-M_{k-1}=C_k-C_{k-1}+\ind\{\sigma=k\}\,d_k(X_k).
\]
Since $\sigma\le\rho$, on $\{\sigma\ge k\}$ the rule stops at $k$ when $X_k\in \mathsf G_k$; outside $\mathsf G_k$ the term $\ind\{\sigma=k\}d_k(X_k)$ is at least $-d_k(X_k)^-$. With \eqref{eq:rec}, on $\{\sigma\ge k\}$,
\[
\E[M_k-M_{k-1}\mid\mathcal F_{k-1}]\ge-\int_0^{a_k}d_k+\int_{\mathsf G_k}d_k-\int_{[0,1]\setminus \mathsf G_k}d_k^-=-\int_{[0,1]\setminus \mathsf G_k}\xi_k\ \ge\ -\Xi_k .
\]
Summing over $k$, $\E[R_\sigma]\ge J-\E\bigl[\sum_{k\le n}\ind\{\sigma\ge k\}\Xi_k\bigr]\ge J-\E\bigl[\sum_{k\le\min(\rho,n-1)}\Xi_k\bigr]$, because $\sigma\le\rho$ and $\Xi_n=0$. Taking the infimum over $\sigma$ gives $v_n\ge J-\Delta_n(L)$. All the quantities are bounded by $n$, so the means exist.
\end{proof}
The proof gives the slightly smaller estimate $\sum_{k<n}\E[\xi_k(X_k);\rho>k]$ in place of $\Delta_n(L)$, since $\ind\{\rho\ge k\}\int_{[0,1]\setminus \mathsf G_k}\xi_k$ is the conditional mean of $\xi_k(X_k)\ind\{\rho>k\}$ given $\mathcal F_{k-1}$, for $k\le n-1$; this is the discrete form of $\int_0^1\E[\Xi_t;\rho_L>t]\,\dd t$.

\section{The computation}\label{ap-comp}
Every entry of Tables~\ref{Tab:five} and~\ref{Tab:brackets} is an integral, over at most three variables, of an elementary weight times a mean under a Poisson law, and the mean is itself a double integral: over the rescaled score $w$, and over the variable $\alpha$ of a characteristic function (Proposition~\ref{ap-P:mean} and Lemma~\ref{ap-L:countchar}). The late terms are closed expressions and one integral over the kept atom. This appendix states what was computed, on which grids, and how it was checked.

The variables of the integrals are the time of the kept atom, the time elapsed since then, and the rescaled score $\zeta$ of the kept atom; for the terms without a kept atom, the time alone. The times enter through $\eta_t=\log\frac1{1-t}$, in which the measure $\dd t/(1-t)$ is $\dd\eta$ and the area below a level $\ell/(1-t)$ is $\int\ell\,\dd\eta$; the times $1-e^{-4}$, $1-e^{-5}$, $1-e^{-5.7}$, $1-e^{-7}$, $1-e^{-7.7}$ used below are $\eta=4$, $5$, $5.7$, $7$, $7.7$. The programs work in this variable.

\subsection{The five terms}
The integrals were bounded from above cell by cell: on each cell the weight and the mean of the gain are replaced by upper bounds which hold at every point of the cell, and the bound of the integral is the sum of the products with the volumes. There are $220$ cells of $\eta$ on $[0,7.7]$ and $32$ cells of the rescaled score of the kept atom; where the integrand is large the cells of $\eta$ are divided into $32$, $32$, $4$ or $1$ parts, which gives $4\,876$ cells for ${\rm R}^*_1$ and $27\,986$ for ${\rm K}^*_1$. The mean of the gain on a cell is bounded through the characteristic function of the margin, after the rescaled scores have been placed on a lattice with the error on the safe side. The exponent of the estimate of Proposition~\ref{ap-P:one} is constant on blocks of the variables of the kept atom, with values between $0$ and $16$. The late terms are the expressions of Appendix~\ref{ap-late}; the integral over the kept atom in ${\rm K}^*_2$ is bounded over $4\times4$ cells in each block.

The cells were bounded for $L=2$, which gives the third column of Table~\ref{Tab:five}. For another $L$ the contribution of each cell is multiplied by $e^{-\theta(L-2)}$, $\theta$ being the exponent of the cell, and ${\rm D}_3$ by $e^{-(L-2)}$, so the other columns are obtained from the stored sums with upper bounds of these factors; for $L=1.4$ the factors lie between $1$ and $e^{9.6}$.

The following checks were made. The whole computation was run twice and gave the same numbers. A program written earlier for the same integrals, with values at points in the place of bounds over cells, gave $2.2055$ on coarser cells and the estimate $2.2093$ for the cells of the run. A simulation of the parts of $\Delta(2)$ without a kept atom gave, in each of three ranges of the time, values below the sums of the cells: $0.0318$, $0.0280$, $0.0030$ against $0.0324$, $0.0282$, $0.0032$. The identity on a path behind Proposition~\ref{P:cmp} was verified on simulated paths to $5\cdot10^{-15}$. The formula of ${\rm R}_2$ in Proposition~\ref{ap-P:R2}, computed again from the text of Appendix~\ref{ap-late}, gives $9.929978150\cdot10^{-5}$, which agrees with the program to twelve digits.

\subsection{The two brackets}
These entries are values of the integrals at Gauss nodes, in floating point; except for the late terms of the second bracket they are not bounds over cells. The parameters are $c=0.3$, the levels $0.8/(1-t)$ and $1.5/(1-t)$, the exponents $0$, $\frac12$, $1$, $2$, $4$, $8$, and the count with $n_1=4$: the numbers $0$ to $3$ of atoms below the kept atom are treated separately, and the rest together. One exponent is chosen for each block of the variables of the kept atom and each number of atoms; every choice gives a valid estimate, and the choice is made on the computed values. The computed means do not contain $L$; it enters when the entries with a kept atom are assembled, through the factor of the guard, the smallest number of atoms used and the ends of the cells of the rescaled score, and it enters the late terms. The entries were assembled at $L=1$, $2.2202$ and $2.2313$.

In the first bracket, the entry of the times without a kept atom is the integral of Proposition~\ref{ap-P:reg} with the upper level $1.5/(1-t)$ up to $\eta=7$ and $0.8/(1-t)$ from there to $7.7$, plus the same integral over $5<\eta\le5.7$ with level $0.8/(1-t)$. This counts the times $5<\eta\le7.7$ more than the theorem requires; the entry is larger than necessary by less than $0.0003$. The first of the two integrals has the value $0.04431$; it was computed again in a second implementation, written from the formulas of the text, and its integrand was compared with a simulation of $100\,000$ paths at three times, with differences within $3$ standard errors. The method of cells of the five terms gives the upper bound $0.04536$ for the same integral. The second integral is $0.00005$. The entry of one kept atom is $0.00371$ for the times up to $\eta=4$ and $0.00003$ for $4<\eta\le5.7$. The late times, with $t_0$ and $t_1$ at $\eta=5$ and $5.7$, give ${\rm R}_2=6.077\cdot10^{-4}$ by Proposition~\ref{ap-P:R2}, the term with a kept atom $1.41\cdot10^{-4}$ (midpoints of cells of $0.025$ in $\eta$ and $40$ cells of $\zeta$ in each band; with cells twice as large the value is the same to four decimals), and a third term below $10^{-50}$.

In the second bracket, the function which replaces $\Xi^c$ is the function with two ramps of Lemma~\ref{ap-L:twosides}; at each point of the grid the slopes are chosen from two lists of five, one for each side, on the values without exponent and count, and the same pair is used for all the terms at that point. The entry of the times without a kept atom up to $\eta=4$ is $0.00184$; with $\Xi$ in the place of the capped function the same integral is about $0.044$, which shows the effect of the cap. The late terms, with $t_0$ and $t_1$ at $\eta=7$ and $7.7$, are bounded over $16\times16$ cells in each block of the kept atom; at $L=2.2202$ the bound is $0.002068$, with $8\times8$ cells $0.002084$, with $4\times4$ cells $0.002116$, and the values at the midpoints give $0.002046$.

\subsection{Grids of the two brackets}
Up to $\eta=4$, the time of the kept atom has two Gauss nodes on each of $[0,\frac14]$, $[\frac14,\frac12]$, $[\frac12,1]$, $[1,\frac32]$, $[\frac32,2]$, $[2,3]$, $[3,4]$, and the time elapsed two Gauss nodes on each of $[0,0.3]$, $[0.3,1]$, $[1,2]$, $[2,4]$, cut so that the later time is at most $4$; in the first bracket the piece $[0.3,1]$ is cut at $0.65$. The rescaled score of the kept atom has $200$ midpoints in each cell between the scores where the first number of the count changes, with the values interpolated between computed levels (the logarithm of each value, by the cubic through the four nearest levels). For the second bracket these cells are $(0,0.4401)$, $(0.4401,0.5434)$, $(0.5434,0.7040)$, $(0.7040,0.8)$ below the lower level and $(0.8,0.9748)$, $(0.9748,1.4539)$, $(1.4539,1.5)$ between the levels; for the first bracket $(0.8,0.8714)$, $(0.8714,1.0167)$, $(1.0167,1.22)$, $(1.22,1.5)$, the part below the lower level being $4\cdot10^{-7}$. The inner integral over $w$ has break points at the zeros of the mean of the margin, at $2$ and $6$ standard deviations from them, and at the ends of the ramps; the number of nodes of the integral over $\alpha$ follows the mean and the spread of the margin.

After $\eta=4$ there are two more Gauss nodes for the time of the kept atom on $[4,5]$, and on $[5,5.25]$ for the second bracket, and two Gauss nodes for the later time on each of $(4,4.5)$, $(4.5,5)$, $(5,5.7)$ in the first bracket and $(4,4.5)$, $(4.5,5)$, $(5,5.25)$ in the second; the times from $\eta=5.25$ to $7.7$ of the second bracket are computed by a separate program with the same rule. The rescaled score of the kept atom has the same cells, with values interpolated between computed levels: the midpoints of four cells below the lower level and of four between the levels, and $0.6$, $0.795$, $0.805$, $0.93$, $0.975$, $1.495$ in the second bracket, $1.15$, $1.325$, $1.495$ in the first.

\subsection{Checks of the two brackets}
For the entries with one kept atom up to $\eta=4$ the grids of the two times were refined on samples, and the values changed by $0.0$ to $1.6$ per cent. In the first bracket the largest change was on the piece $[0.3,1]$ of the time elapsed; this piece was then cut at $0.65$, the entry rose by $0.000014$, and the table has the new value. The pieces $[1,2]$ and $[2,4]$ were sampled at two times of the kept atom: with four nodes in the place of two the values change by $-0.2$ to $+0.4$ per cent. Against values computed at other levels, the interpolation in the rescaled score differs by at most $0.44$ per cent in one cell, which holds $0.00027$, and by at most $0.1$ per cent elsewhere, an error of $4\cdot10^{-6}$ in all. The formulas with exponent and count were compared with simulations of the same means at three points of the grid ($30$ comparisons, within $1.5$ standard errors), and at one point with four million samples, where a difference above $0.4$ per cent is excluded. At $L=1$ and $L=2.2313$ the sums with $100$ and with $200$ points in each cell of the rescaled score differ by less than $2\cdot10^{-4}$ of their value.

For the times after $\eta=4$, four nodes in the place of two for the two times change the values of the second bracket by $0.00$ to $0.11$ per cent on samples. The sum over the rescaled score of the kept atom was first made at the midpoints of eight cells; on the fine grid with interpolated values the entry of one kept atom rose from $0.000025$ to $0.000028$ in the first bracket and from $0.000845$ to $0.000936$ in the second, and the table has the new values. Two more levels were then computed in the cell $(0.8,0.9748)$, where the term grows more than four times, at $0.93$ and $0.975$: the interpolation there had been off by at most $0.17$ per cent, and the entry changed by $7\cdot10^{-8}$.

The inequality of Theorem~\ref{T:cap} was also computed on simulated paths: the two means together are about $0.033$, against $0.058$ for the two brackets.

\subsection{Programs and use of AI}
The programs are in Python, with one notebook in Mathematica for the second implementation of the first entry of the first bracket.
The evaluation of the five terms and of the two brackets (Sections~\ref{S85} and~\ref{S86} and this appendix)
and the programs were prepared with the assistance of Claude (Anthropic), an AI system,
which wrote the programs from the formulas of the text under the direction of the second author;
the second author ran the programs and the checks described above.
The files are available from the authors.

\paragraph{Acknowledgement.} We are indebted to Thomas Prellberg for providing his note and to Andrey Sarychev for useful discussion of variational aspects.

\end{document}